\documentclass[11pt,reqno]{amsart}
\usepackage[T1]{fontenc}
\usepackage[a4paper,margin=1in]{geometry}
\usepackage{amsmath,amssymb,amsthm,mathtools}
\usepackage{microtype}
\usepackage{booktabs}
\usepackage[sort,compress]{cite}
\usepackage{tikz}
\usetikzlibrary{arrows.meta,decorations.pathreplacing}
\tikzset{
  ht diagram/.style={x=1cm,y=1cm,font=\small,inner sep=1.5pt,
    line cap=round,line join=round,line width=.52pt,
    >={Stealth[length=1.9mm,width=1.35mm]}},
  ht point/.style={circle,draw=black,fill=black,inner sep=0pt,
    outer sep=0pt,minimum size=3.3pt,line width=.45pt},
  ht open/.style={ht point,fill=white,minimum size=4.2pt,line width=.65pt},
  ht fine/.style={line width=.37pt},
  ht heavy/.style={line width=1.03pt},
  ht guide/.style={line width=.4pt,draw=black!62,dash pattern=on 2.2pt off 1.8pt},
  ht brace/.style={decorate,decoration={brace,amplitude=3.5pt},line width=.43pt}
}
\usepackage[colorlinks=true,allcolors=blue,bookmarksnumbered]{hyperref}
\newtheorem{theorem}{Theorem}[section]
\newtheorem{corollary}[theorem]{Corollary}
\newtheorem{proposition}[theorem]{Proposition}
\newtheorem{lemma}[theorem]{Lemma}

\numberwithin{equation}{section}

\allowdisplaybreaks[4]
\DeclareMathOperator{\Ric}{Ric}
\DeclareMathOperator{\Scal}{Scal}
\DeclareMathOperator{\Rm}{Rm}
\DeclareMathOperator{\Hess}{Hess}
\DeclareMathOperator{\tr}{tr}
\DeclareMathOperator{\divg}{div}
\DeclareMathOperator{\diag}{diag}
\DeclareMathOperator{\Isom}{Isom}
\DeclareMathOperator{\Vol}{Vol}
\DeclareMathOperator{\Id}{Id}

\newcommand{\R}{\mathbb R}
\newcommand{\Z}{\mathbb Z}
\newcommand{\C}{\mathbb C}
\newcommand{\CP}{\mathbb{CP}}
\newcommand{\ii}{\mathrm i}
\newcommand{\Lie}{\mathcal L}
\newcommand{\ip}[2]{\langle #1,#2\rangle}
\newcommand{\curv}{\mathcal R}
\newcommand{\Kerr}{\mathcal K}
\newcommand{\gK}{g_{\mathrm K}}
\newcommand{\bg}{\bar g}
\newcommand{\bn}{\bar\nabla}
\newcommand{\lin}{\mathcal P}
\newcommand{\neck}{\mathcal U}
\newcommand{\cX}{\mathcal X}
\newcommand{\cY}{\mathcal Y}
\newcommand{\eps}{\varepsilon}
\newcommand{\wh}{\widehat}

\newcommand{\gc}{g_{\mathrm C}}
\newcommand{\tc}{\tau_{\mathrm C}}
\newcommand{\Rmact}{\mathring R}
\newcommand{\bT}{\mathbb T}
\newcommand{\cJ}{\mathcal J}
\newcommand{\cA}{\mathcal A}
\newcommand{\normd}{\mathfrak d}
\newcommand{\trans}{\mathcal T}
\newcommand{\ocp}{\overline{\mathbb{CP}}^{\,2}}
\DeclareMathOperator{\Bl}{Bl}
\DeclareMathOperator{\sign}{sign}
\newcommand{\cB}{\mathcal B}
\newcommand{\cD}{\mathcal D}
\newcommand{\cF}{\mathcal E_{\rm aug}}
\newcommand{\cR}{\mathcal R_{\rm rad}}
\newcommand{\cE}{\mathcal E}
\newcommand{\cV}{\mathcal V}
\newcommand{\KL}[2]{\operatorname{Ent}(#1\mid #2)}
\newcommand{\KK}{r_{\mathrm K}}
\newcommand{\CC}{r_{\mathrm C}}
\newcommand{\Jpart}{\mathcal W}
\newcommand{\Fpart}{\mathcal F_{\mathbf r}}
\newcommand{\Rsum}{R_{\mathbf r}}
\newcommand{\src}{\mathcal S}
\newcommand{\Mass}{\mathfrak M}
\newcommand{\cH}{\mathcal H}

\title[Positive $S^1$ Einstein metrics on four-manifolds]
{Infinitely many positive $S^1$ Einstein metrics on four-manifolds}

\author[T.~Liu]{Tong Liu}
\address{School of Mathematical Sciences, Laboratory of Mathematics and Complex Systems,\newline
	Beijing Normal University, Beijing 100875, P.~R.~China.}
\email[Tong Liu]{tt@mail.bnu.edu.cn}

\author[H.~X.~Tan]{Huixin Tan}
\address{School of Mathematical Sciences, Laboratory of Mathematics and Complex Systems,\newline
	Beijing Normal University, Beijing 100875, P.~R.~China.}
\email[Huixin Tan]{hxtan@mail.bnu.edu.cn}

\author[W.~J.~Yan]{Wenjiao Yan}
\address{School of Mathematical Sciences, Laboratory of Mathematics and Complex Systems,\newline
	Beijing Normal University, Beijing 100875, P.~R.~China.}
\email[Wenjiao Yan]{wjyan@bnu.edu.cn}
\thanks{W.~J.~Yan is partially supported by NSFC (Nos.~12271038 and 12526205).}


\begin{document}

\begin{abstract}
We prove that the complex projective plane \(\CP^2\) admits infinitely many positive Einstein metrics up to isometry and scaling.

M.~Berger and A.~L.~Besse raised the question whether \(\CP^2\) admits an Einstein metric other than the Fubini--Study metric.
We give an affirmative answer by gluing in the Chen--Teo gravitational instanton to obtain metrics with connected isometry group \(S^1\).

Besse also asked whether, for a fixed nonzero Einstein constant, the volume takes only finitely many values on a given closed manifold.
Our metrics on \(\CP^2\) have Einstein constant \(3\) and volumes tending to zero.
In particular, the moduli space of positive Einstein metrics on \(\CP^2\) has infinitely many connected components.

We obtain the same results on \(\#_k(S^2\times S^2)\) for \(k\geq1\) and on \(p\CP^2\#q\ocp\) for \(1\leq p\leq q\leq2p+1\).
\end{abstract}

\maketitle

\section{Introduction}\label{sec:intro}

Nearly forty years ago, Besse \cite[\S0.32]{Besse} observed that no compact manifold was then known to admit exactly one Einstein structure.
He mentioned \(S^4\) and \(\CP^2\) in particular.

Recall that a Riemannian metric \(g\) is called \emph{Einstein} if \(\Ric(g)=\lambda g\) for some constant \(\lambda\).
If the Einstein constant \(\lambda\) is positive, we call \(g\) a \emph{positive Einstein metric}.
An \emph{Einstein structure} is an Einstein metric up to diffeomorphism and scaling.

Throughout this paper, \(\CP^2\) and \(S^4\) carry their standard differentiable structures.
Every positive Einstein metric on a four-manifold admits a unique rescaling satisfying \(\Ric(g)=3g\).
In this normalization the \emph{standard metric} on \(\CP^2\) is the Fubini--Study metric and that on \(S^4\) is the round metric of sectional curvature one.
For these two manifolds the uniqueness problem takes the following form.

\medskip
\noindent\textbf{Question 1.}
\emph{Let \(M\) be \(\CP^2\) or \(S^4\).
Is the standard metric on \(M\) the only Einstein metric up to diffeomorphism and scaling?}
\medskip

In this paper we show that \(\CP^2\) admits infinitely many inequivalent positive Einstein metrics.
The corresponding result for \(S^4\) was proved in our companion paper with Wenjin Zhang \cite[Theorem~1.2]{LTY} and in the work of Li and Sun \cite[Theorem~1.1 and Corollary~1.2]{LSKerr}.

For complex projective spaces the question goes back to Berger \cite[Remark~7.4]{Berger}.
Having proved the uniqueness of the K\"ahler--Einstein metric on \(\CP^n\) up to holomorphic automorphisms and scaling, he asked whether \(\CP^n\) admits a second Einstein metric.
For odd \(n\geq3\), Ziller obtained a second homogeneous Einstein metric by shrinking the twistor fibers (see \cite[p.~2]{CRV}).

Using actions of cohomogeneity one, B\"ohm \cite{Bohm} constructed infinitely many inhomogeneous Einstein metrics on certain spheres and products of spheres.
Recently, Cao-Labora and Rodr\'iguez-V\'azquez \cite{CRV} obtained inhomogeneous Einstein metrics of cohomogeneity one on \(\CP^n\) for \(3\leq n\leq7\).

On \(\CP^2\) no such construction is possible.
In fact, every Einstein metric on \(\CP^2\) admitting two linearly independent Killing fields is equivalent to the Fubini--Study metric \cite{Broder,BL,Donovan}.
Thus a second Einstein metric on \(\CP^2\) must have cohomogeneity at least three.
The metrics we construct have cohomogeneity exactly three.

In the normalization \(\Ric(g)=3g\), the Fubini--Study metric on \(\CP^2\) has volume \(2\pi^2\).
The volumes of our metrics tend to zero.
This brings us to a second question of Besse \cite[Question~12.62]{Besse}.

\medskip
\noindent\textbf{Question 2.}
\emph{On a given closed connected manifold, must the volumes of Einstein metrics with a prescribed nonzero Einstein constant form a finite set?}
\medskip

In dimensions two and three a prescribed positive Einstein constant determines the volume on a given closed connected manifold.
In dimension five, Wang and Ziller \cite{WZ} obtained infinitely many distinct volumes on \(S^2\times S^3\) (see also \cite[Addendum~A]{Besse}).
Our result on \(\CP^2\) shows that four is the least dimension in which infinitely many volumes occur for a prescribed positive Einstein constant.

How far does the result on \(\CP^2\) extend?
Write \(M_{p,q}=p\CP^2\#q\ocp\), so that \(M_{0,1}\) is \(\CP^2\) with the opposite orientation.
For \(k\geq2\), Ozuch \cite{Ozuch} constructed positive Einstein metrics on \(\#_k(S^2\times S^2)\) and \(M_{k,2k+1}\).
For the first family see also Broder and Lafuente \cite{BL} and Chu and Stern \cite{CS}.
In Ozuch's examples the metrics collapse as \(k\to\infty\) and the topology varies with \(k\).

Recall that an Einstein metric on a four-manifold is called \emph{toric} if it admits an effective isometric \(T^2\)-action.
Li and Sun \cite[Theorem~1.2]{LS} proved that a closed simply connected smooth four-manifold \(M\) admitting an effective \(T^2\)-action carries a toric Einstein metric if and only if
\[
	\chi(M)\geq 3|\sign(M)|.
\]
The isometric action may differ from the given one.
For \(M_{p,q}\) with \(p\leq q\), the inequality reads \(q\leq 2p+1\).

Now fix a closed simply connected four-manifold \(M\) with \(b_2(M)>0\) admitting a toric Einstein metric.
By the compactness theorem of Li and Sun \cite[Corollary~C.2]{LS}, the volumes of toric Einstein metrics on \(M\) with \(\Ric(g)=3g\) are bounded away from zero.
Does a positive lower bound persist if we require only an effective isometric circle action?

The following result answers this question and, for \(\CP^2\), both questions of Besse.

\begin{theorem}\label{thm:main}
	Let \(M\) be one of the manifolds
	\[
		\begin{gathered}
			\CP^2,\qquad \#_k(S^2\times S^2),\quad k\geq1,\\
			p\CP^2\#q\ocp,\qquad 1\leq p\leq q\leq 2p+1.
		\end{gathered}
	\]
	There are smooth metrics \(g_N\) on \(M\), indexed by all sufficiently large even integers \(N\), such that
	\begin{equation}\label{eq:metric}
		\Ric(g_N)=3g_N,\qquad \Isom_0(M,g_N)\cong S^1,\qquad
		\Vol(M,g_N)\longrightarrow 0\quad\text{as }N\to\infty .
	\end{equation}
	Each \(g_N\) is non-Hermitian with respect to every complex structure on \(M\).
	In particular, \(M\) admits infinitely many inequivalent positive Einstein metrics.
\end{theorem}

By the classification theorem of Li and Sun \cite[Theorem~1.2]{LS}, the manifolds in Theorem~\ref{thm:main} are, up to orientation, precisely the closed simply connected four-manifolds with \(b_2>0\) admitting a toric Einstein metric.
The metrics constructed there are \(T^2\)-invariant, whereas ours are \(S^1\)-invariant.
In fact, this circle is precisely \(\Isom_0(M,g_N)\).

The rate of decay in \eqref{eq:metric} is the same for all these manifolds.
For each fixed choice and order of the gravitational instantons, \(\Vol(M,g_N)\sim C N^{-4}\) for some \(C>0\).

\begin{corollary}\label{cor:volume}
	For the metrics in Theorem~\ref{thm:main}, the following table gives the values of
	\[
		\begin{gathered}
			C=\lim_{N\to\infty}(N^2+1)^2\Vol(M,g_N),
			\qquad N\ \text{even}.\\[8pt]
			\begin{array}{@{}l@{\qquad}l@{}}
				\toprule
				M & C\\
				\midrule
				\CP^2 & \displaystyle\frac{16(3+2\sqrt2)\pi^4}{9\cdot5^{5/3}}\\[10pt]
				S^2\times S^2\ \text{or}\ \CP^2\#\ocp
				& \displaystyle\frac{(2+\sqrt3)\pi^4}{36}
				\left(\frac{16}{13}\right)^{5/3}
				\left(\frac{4+\sqrt3}{4-\sqrt3}\right)^{2/\sqrt3}\\[12pt]
				\CP^2\#3\ocp
				& \displaystyle\frac{(3+2\sqrt2)\pi^4}{72}
				\left(\frac{16}{13}\right)^{5/3}
				\left(\frac{4+\sqrt3}{4-\sqrt3}\right)^{2/\sqrt3}\\[4pt]
				\bottomrule
			\end{array}
		\end{gathered}
	\]
\end{corollary}

The general formula for \(C\) is given in \eqref{eq:criticalvalue}.
For the construction on \(M_{p,q}\) with \(p+1\) fillings it takes the form of the product \eqref{eq:pq-volume}.
Even on a fixed manifold, \(C\) may depend on the order of the fillings.
On \(M_{2,3}\), for instance, placing the Chen--Teo instanton between the two Kerr instantons gives a smaller value of \(C\) than placing it at either end (see \eqref{eq:order}).

The convergence of the volumes to zero already has a consequence for the moduli space.
For a compact manifold \(M\), denote by \(\cE(M)\) the moduli space of Einstein metrics up to diffeomorphism and scaling, with the quotient \(C^\infty\) topology.
Let \(\cE^+(M)\) be its positive part.
With the Einstein constant fixed, the volume is constant on each connected component of \(\cE^+(M)\) \cite[Corollary~12.52]{Besse}.

In his 2000 survey, Yau \cite[pp.~249,~268]{Yau} pointed out the difficulty of deciding whether \(\cE(M)\) has infinitely many connected components for a given \(M\).
He drew particular attention to dimensions four and six.

For \(\CP^2\), Anderson \cite[Theorem~D]{Anderson89} proved in 1989 that each connected component of \(\cE^+(\CP^2)\) is compact.
Moreover, in the normalization \(\Ric(g)=3g\), only finitely many components have volume at least \(v\) for any given \(v>0\).

LeBrun \cite[Theorem~B and Corollary~1]{LeBrun} showed that the Fubini--Study metric represents an isolated point of \(\cE(\CP^2)\).
Broder \cite[p.~2]{BroderQ} asked how many connected components this space has.
The volume decay in \eqref{eq:metric} enables us to determine this number for every \(M\) in Theorem~\ref{thm:main}.

\begin{corollary}\label{cor:moduli}
	For each \(M\) in Theorem~\ref{thm:main}, zero is an accumulation point of
	\[
		\cV^+(M)=\{\,\Vol(M,g)\mid\Ric(g)=3g\,\}.
	\]
	Both \(\cE^+(M)\) and \(\cE(M)\) have countably infinitely many connected components.
\end{corollary}

Together with Anderson's theorem, Corollary~\ref{cor:moduli} shows that zero is the \emph{only} accumulation point of \(\cV^+(\CP^2)\).
For every \(M\) in Theorem~\ref{thm:main}, the asymptotic formula gives more information on the distribution of the volumes near zero.
Given \(A>1\), the number of distinct values of \(\Vol(M,g_N)\) in \([v,Av]\) tends to infinity as \(v\downarrow0\) (see the end of Section~\ref{sec:nonlin}).

For comparison we list five Hermitian Einstein metrics, all normalized by \(\Ric(g)=3g\).
In the last line we regard \(\CP^2\#3\ocp\) as the blow-up of \(\CP^2\) at three noncollinear points.

\begin{center}
	\begin{tabular}{@{}ll@{}}
		\toprule
		Manifold & Einstein metric\\
		\midrule
		\(\CP^2\) & Fubini--Study metric\\
		\(S^2\times S^2\) & Product of two round metrics of equal radii\\
		\(\CP^2\#\ocp\) & Page metric \cite{Page}\\
		\(\CP^2\#2\ocp\) & Chen--LeBrun--Weber metric \cite{CLW}\\
		\(\CP^2\#3\ocp\) & K\"ahler--Einstein metric \cite{Tian}\\
		\bottomrule
	\end{tabular}
\end{center}

By LeBrun's theorem, the class of each metric in the table is a connected component of \(\cE(M)\) by itself.
Corollary~\ref{cor:moduli} gives infinitely many other components even in \(\cE^+(M)\).

Anderson \cite[\S3]{Anderson} asked whether the K\"ahler--Einstein metrics on a given complex surface are its only Einstein metrics.
Theorem~\ref{thm:main} gives a negative answer for \(\CP^2\), \(\CP^1\times\CP^1\) and \(\CP^2\#3\ocp\).
The Page and Chen--LeBrun--Weber metrics exhaust the non-K\"ahler Einstein Hermitian metrics on compact complex surfaces, up to equivalence \cite[Theorem~A]{LeHE}.

The five manifolds also share a rigidity property.
On each of them, every Einstein metric admitting two linearly independent Killing fields is equivalent to the metric in the table \cite{Broder,Donovan,LS}.
For an Einstein metric inequivalent to the one in the table, the isometry group therefore has dimension at most one.
On each of the five manifolds our construction gives infinitely many inequivalent metrics attaining this bound.

In particular, the metrics \(g_N\) are inhomogeneous.
A related question of Besse \cite[Problem~16.56(i)]{Besse} concerns \(\cA\)-manifolds, i.e., Riemannian manifolds with cyclically parallel Ricci tensor.
He asked for examples with nonparallel Ricci tensor which are neither locally homogeneous nor locally isometric to a nontrivial Riemannian product.

Such examples arise among the focal submanifolds of isoparametric hypersurfaces in spheres with four distinct principal curvatures.
Tang and Yan \cite{TYWillmore} found many such focal submanifolds which are Willmore but not Einstein.
For the families then known, Qian, Tang and Yan \cite[Theorem~1.2]{QTY} showed that the induced metric is Einstein in just two cases.
Can the Ricci tensor be parallel in any of the other cases?
Tang and Yan \cite[Theorem~1.2]{TY} determined precisely when this occurs.
Among the focal submanifolds with nonparallel Ricci tensor, they found infinitely many simply connected examples answering Besse's question \cite{TY,TYcorr}.

Beyond the five manifolds in the table, uniqueness may fail even for toric Einstein metrics.
For instance, Li and Sun \cite[Remark~1.5]{LS} found at least two on \(M_{2,2}\).

For \(M\) as in Theorem~\ref{thm:main}, can the connected component of \(\cE^+(M)\) containing \([g_N]\) also contain a toric or a Hermitian metric?
The volume decay in \eqref{eq:metric}, together with the results of Li and Sun \cite[Corollary~C.2]{LS} and LeBrun \cite{LeBrun,LeHE}, gives the following answer.

\begin{corollary}\label{cor:nontoric}
	For each \(M\) in Theorem~\ref{thm:main}, only finitely many connected components of \(\cE^+(M)\) contain a toric metric or a metric Hermitian with respect to some complex structure on \(M\).
	For all sufficiently large even \(N\), the class \([g_N]\) lies outside their union.
	Infinitely many of the remaining components contain a metric \(g\) with \(\Isom_0(M,g)\cong S^1\).
\end{corollary}

\medskip
\noindent\textbf{Outline of the proof.}
How can we make the volume arbitrarily small while keeping the underlying manifold diffeomorphic to \(\CP^2\)?
We start with a family of flat three-tori over an interval.
At the two endpoints we collapse the circles generated by \((N,1)\) and \((-1,N)\), respectively, in the first two factors.
On the principal tori we take the quotient by the involution
\[
	(\zeta,y)\longmapsto(-\zeta,y+1/2),\qquad
	(\zeta,y)\in\bT^2\times\R/\Z .
\]
Over each of the four points \(2\zeta=0\), the \(y\)-orbit has half the principal period and its normal monodromy is a half-turn.
The complement of a tubular neighborhood of one such orbit is a mapping torus with vanishing Euler characteristic and signature.
To obtain \(\CP^2\) by a single filling, we look for a gravitational instanton with Euler characteristic three, signature of absolute value one and a half-turn at infinity.
The Chen--Teo instanton \cite{CT} has precisely these properties.

The determinant of the two meridians is \(d=N^2+1\).
For even \(N\), the oddness of \(d\) ensures that a single filling kills the fundamental group.
The resulting manifold is diffeomorphic to \(\CP^2\) up to orientation, independently of \(N\).

The same determinant enters the volume twice.
The meridians generate a sublattice of index \(d\), giving a factor \(d^{-1}\) in the area of the two-torus.
The matching equations give a second factor \(d^{-1}\) in the length of the \(y\)-circle.
This accounts for the decay of order \(d^{-2}\) in Corollary~\ref{cor:volume}.

How can one make the absolute value of the signature arbitrarily large?
A Kerr instanton contributes zero to the signature and a Chen--Teo instanton contributes \(\pm1\).
At any one level there are only four short orbits.
The point is that the fillings need not be made at the same level.
We use just one short orbit, the one over \(\zeta=0\), at each of several distinct levels (see Figure~\ref{fig:surgery}).

For \(M_{p,q}\) we use \(p+1\) levels, with \(q-p\) Chen--Teo instantons of signature \(-1\) and \(2p+1-q\) Kerr instantons, in any prescribed order.
Here the number of Kerr instantons equals
\[
	\frac12\bigl(\chi(M_{p,q})-3|\sign(M_{p,q})|\bigr).
\]
Thus the equality case in the inequality of Li and Sun corresponds to using only Chen--Teo instantons.
When \(p=q\geq1\), all the fillings are Kerr.
We obtain \(M_{p,p}\) if both signs of the rotation parameter occur, and \(\#_p(S^2\times S^2)\) if the signs agree.

The positions of the levels and the scales of the instantons must be determined simultaneously.
For the background metric we take as coordinate the fraction of the total volume swept out from the left endpoint.
The levels then lie at the midpoints of successive subintervals of \([0,1]\), whose lengths are the relative masses in the matching equations.
These equations are the critical point equations of a strictly convex function of the partition points.
Its minimum determines the leading term of the volume.
The positive definiteness of its Hessian gives the infinitesimal rigidity needed for the linear estimate.

The main difficulty in the linear analysis is to relate the limiting equations on adjacent intervals.
A periodic Green function relates the mass of an instanton to the jump in the second fundamental form at the intervening level.
Comparing the flux at infinity on the instanton with the flux through two nearby tori gives precisely the linearized matching equation at that level.
Of the translations at infinity only the axial one is preserved by the half-turn.
The separation of the levels allows us to test the contracted Bianchi identity against each axial translation separately and eliminate the remaining errors.
To rule out a second Killing field, we lift to a fixed strip in the first interval, where the periods tend to zero.
The half-turn symmetry and the limiting Killing equation leave only the given circle direction.

In Section~\ref{sec:models} we describe the two gravitational instantons.
In Section~\ref{sec:top} we determine the topology of the surgery and solve the matching problem.
We construct the approximate Einstein metric in Section~\ref{sec:approx}.
The infinitesimal rigidity of the instantons, proved in Section~\ref{sec:rigidity}, enters the uniform linear estimate in Section~\ref{sec:solve}.
In Section~\ref{sec:nonlin} we prove Theorem~\ref{thm:main} and Corollaries~\ref{cor:moduli} and~\ref{cor:nontoric}.
In Section~\ref{sec:actualvol} we prove Corollary~\ref{cor:volume} and study the dependence of the volume and the collapse on the fillings.

\section{The two gravitational instantons}\label{sec:models}

The Kerr and Chen--Teo instantons have different intersection forms but admit the same half-turn at infinity.
Write \(X=(X_0,X_1,X_2),Y\) for the end coordinates and put \(q=|X|\).
We write \(T=O_\infty(q^{-\alpha})\) if \(\partial^l T=O(q^{-\alpha-l})\) for every \(l\geq0\).
Write \(\delta\) for the flat product metric and put
\[
	D=\diag(1,1,1,-1),\qquad D_3=\diag(1,1,-1).
\]
The first matrix refers to the coordinates \((X_0,X_1,X_2,Y)\).
The second refers to \((X_1,X_2,Y)\).
Denote the mass by \(m_*\) and the principal period of \(\partial_Y\) by \(\ell_*\).
With \(c_{\rm C}=(1+\sqrt2)^2/(2\sqrt2)\), the data are
\begin{equation}\label{eq:models}
	\begin{array}{lcc}
		\toprule
		\text{Filling}&m_*&\ell_*\\
		\midrule
		\text{Kerr }(a=\pm1/\sqrt3)&1&4\pi(2+\sqrt3)\\
		\text{Chen--Teo}&1/\sqrt2&4\pi c_{\rm C}\\
		\bottomrule
	\end{array}
\end{equation}

\begin{proposition}\label{prop:models}
	Each entry of \eqref{eq:models} gives a complete simply connected Ricci-flat four-manifold \((X_*,g_*)\) with one end.
	The field \(K=\partial_Y\) extends to a Killing field of principal period \(\ell_*\).
	On the double cover of the end we have
	\begin{equation}\label{eq:end}
		g_*=\delta+\frac{2m_*}{q}D+O_\infty(q^{-2}),\qquad Y\in\R/\ell_*\Z .
	\end{equation}
	The deck transformation is
	\[
		(X_0,X_1,X_2,Y)\longmapsto (X_0,-X_1,-X_2,Y+\ell_*/2).
	\]
	The Kerr space is diffeomorphic to \(\R^2\times S^2\).
	The Chen--Teo space with its complex orientation is the blow-up of \(\C\times\CP^1\) at one point.
	For large \(Q\), truncation at \(q=Q\) gives \(D^2\times S^2\) in the Kerr case and \((D^2\times S^2)\#\ocp\) in the Chen--Teo case.

	Let \(\phi\) be the azimuth of \(X\) about the \(X_0\)-axis.
	For Kerr the smooth disk and sphere angles are \(\chi=\kappa Y\) and \(\varphi=\phi+\Omega Y\), respectively.
	Here \(\kappa\ell_*=4\pi\) and \(\Omega/\kappa=\pm1/2\) with the sign of \(a\).
	On either space there is a positive function \(f\) such that \(G=f^{-2}g_*\) is K\"ahler, \(K=J\nabla^{g_*}f\) and \(\Scal_G=12m_*/f\).
\end{proposition}

The mass and period enter the matching equations in Section~\ref{sec:average}, and \(G\) enters the rigidity argument in Section~\ref{sec:rigidity}.
We prove Proposition~\ref{prop:models} by a common scalar identity.

We use the conventions
\[
	R(X,Y)=[\nabla_X,\nabla_Y]-\nabla_{[X,Y]},\qquad
	R_{ij\,kl}=\ip{R(e_i,e_j)e_l}{e_k}.
\]
On functions we take \(\Delta=\divg\nabla\), and on tensors \(\nabla^*\nabla=-\tr\nabla^2\).
The curvature actions on a symmetric tensor \(h\) and a two-form \(\omega\) in an orthonormal frame are
\[
	(\Rmact h)_{ij}=\sum_{a,b} R_{ia\,jb}h_{ab},\qquad
	(\curv\omega)_{ij}=\frac12\sum_{a,b}R_{ij\,ab}\omega_{ab}.
\]

Suppose \(g=f^2 G\), where \(f>0\) and \(G\) is K\"ahler with complex structure \(J\).
Put \(x=f^{-1}\) and take the complex orientation.
In dimension four,
\begin{equation}\label{eq:confric}
	\Ric(g)=\Ric(G)+2x^{-1}\Hess_{G} x+
	\big(x^{-1}\Delta_{G} x-3x^{-2}|dx|_{G}^2\big)G .
\end{equation}
Indeed, in the Ricci formula for \(e^{2h}G\) the two corrections are \(-2(\Hess h-dh\otimes dh)\) and \(-(\Delta h+2|dh|^2)G\).
For \(h=-\log x\) the first difference is \(-x^{-1}\Hess x\), which gives \eqref{eq:confric}.
If \(K=J\nabla^g f=-J\nabla^{G}x\) is Killing for \(g\), it is Killing for \(G\), since \(Kf=0\).
Writing \(A_x\) for the endomorphism of the Hessian of \(x\) in \(G\), we have \(\nabla^G K=-JA_x\).
Its skew symmetry says \(A_xJ=JA_x\).
Thus all three terms of \eqref{eq:confric} are \(J\)-invariant.

Let \(\Pi\) be the orthogonal projection of \(\Lambda^+\) onto the line spanned by the K\"ahler form.
Its orthogonal complement consists of the real and imaginary parts of forms of type \((2,0)\).
The curvature operator of \(G\) annihilates this plane since the curvature has type \((1,1)\) in each pair of indices.
The self-dual block of the curvature operator is \(W^+(G)+\Scal_G I/12\).
Hence \(W^+(G)\) has eigenvalue \(-\Scal_G/12\) on the plane and, by tracelessness, \(\Scal_G/6\) on the line.
Under conformal change the splitting and the projection stay fixed and the Weyl endomorphism is multiplied by \(f^{-2}\).
Thus
\begin{equation}\label{eq:halfweyl}
	W^+(g)=\frac{\Scal_G}{12 f^2}(3\Pi-I).
\end{equation}
The following lemma reduces both \(\Ric(g)=0\) and the calculation of \(\Scal_G\) to one equation for \(f\).

\begin{lemma}\label{lem:scalar}
	Suppose that \(U+\ii Y,V+\ii\phi\) are local holomorphic coordinates, with \(K=\partial_Y=J\nabla^g f\) Killing.
	Put \(a_0=|K|_g^2\), and denote by \(\mathcal V\) the volume density of \(g\) in these coordinates.
	Suppose that every integral curve of \(\partial_U\) in the principal part extends to \(U=+\infty\).
	Assume that along each such curve \(q\to\infty\) as \(U\to\infty\) and
	\[
		a_0\longrightarrow1,\qquad \mathcal V=O(q^2),\qquad |\Ric(g)|_g=O(q^{-3}).
	\]
	If \(m\) is constant and
	\begin{equation}\label{eq:scalar}
		f^2\Delta_g f-2f a_0=2m ,
	\end{equation}
	then
	\begin{equation}\label{eq:modelcurv}
		\Ric(g)=0,\qquad \Scal_G=12mx,\qquad W^+(g)=mx^3(3\Pi-I),
	\end{equation}
	where \(\Pi\) is the projection onto the line of the K\"ahler form.
\end{lemma}

\begin{proof}
	Put \(X=\nabla^g f=\partial_U\).
	Since \(G=x^2g\), we have \(\nabla^G x=JK=-X\) and
	\begin{equation}\label{eq:lapx}
		|dx|_G^2=x^2a_0,\qquad
		\Delta_G x=-\Delta_g f+4a_0/f=2x(a_0-mx).
	\end{equation}
	Indeed \(\Delta_G x=f^2\Delta_g x-2f\ip{df}{dx}_g\).
	The first term is \(-\Delta_g f+2a_0/f\) and the second is \(2a_0/f\).
	The last equality now follows from \eqref{eq:scalar}.

	We first show that \(\Ric(g)\) annihilates \(X\).
	For a Killing field the rough Laplacian in \(G\) is \(\Ric_G^\sharp K\).
	Since \(J\) is parallel, this also holds for \(JK=\nabla^G x\).
	On the other hand, commuting derivatives on \(dx\) and identifying vectors with one-forms by \(G\) gives
	\[
		\nabla_G^*\nabla_Gdx=-d\Delta_G x-\Ric_G(\nabla^G x,\cdot).
	\]
	Comparison gives \(\Ric_G(\nabla^G x,\cdot)=-\tfrac12d\Delta_G x\).
	Contracting \eqref{eq:confric} with \(\nabla^G x\) and using \eqref{eq:lapx}, we obtain
	\[
		\Ric(g)(\nabla^G x,\cdot)
		=-d(xa_0-mx^2)+x^{-1}d(x^2a_0)-(a_0+2mx)dx=0.
	\]

	By \(J\)-invariance, \(\Ric(g)\) vanishes on the plane \(L\) spanned by \(X,K\), and equals \(\lambda g\) on \(L^\perp\) for some function \(\lambda\).
	Thus the Einstein tensor is \(-\lambda g_L\), where \(g_L\) is the restriction to \(L\) extended by zero.
	Contracting its divergence with \(X\) gives
	\[
		\divg_g(\lambda X)=\frac{\lambda}{2}\ip{g_L}{\Lie_Xg}_g
		=\lambda\,\partial_U\log a_0 .
	\]
	Indeed \(X,K\) commute, are orthogonal and both have squared length \(a_0\).
	The left hand side is \(\mathcal V^{-1}\partial_U(\lambda\mathcal V)\).
	Hence \(\partial_U(\lambda\mathcal V/a_0)=0\).
	The expression in parentheses tends to zero by hypothesis, proving Ricci-flatness.

	Finally, taking the \(G\)-trace in \eqref{eq:confric} gives
	\[
		\Scal_G=12x^{-2}|dx|_G^2-6x^{-1}\Delta_G x=12mx .
	\]
	Equation \eqref{eq:halfweyl} proves the last assertion.
\end{proof}

For both metrics the radial and angular blocks are orthogonal and have the same matrix in these coordinates.
Thus \(\mathcal V\) is the determinant of the angular block.
The curvature bound follows by differentiating \eqref{eq:end} twice.

\subsection{The Kerr fillings}\label{sec:kerr}
For the mass-one Kerr metric we take
\[
	a=\pm1/\sqrt3,\qquad c=\sqrt{1+a^2},\qquad R_+=1+c,\qquad
	\kappa=\frac{c}{2R_+},\qquad\Omega=\frac{a}{2R_+}.
\]
In the coordinates \(R>R_+\), \(0<\vartheta<\pi\), \(Y,\phi\), put \(\Delta_R=R^2-2R-a^2\) and \(\Sigma=R^2-a^2\cos^2\vartheta\).
The metric is given by
\begin{equation}\label{eq:kerr}
	\begin{aligned}
		\gK=\Sigma\left(\frac{dR^2}{\Delta_R}+d\vartheta^2\right)
		+\frac{\Delta_R}{\Sigma}(dY-a\sin^2\vartheta\,d\phi)^2
		+\frac{\sin^2\vartheta}{\Sigma}\big((R^2-a^2)d\phi+a\,dY\big)^2 .
	\end{aligned}
\end{equation}
For the general family see \cite{BG,Nilsson}.

The field \(\kappa^{-1}(\partial_Y-\Omega\partial_\phi)\) collapses at \(R=R_+\), while \(\partial_\phi\) collapses at the poles.
Accordingly we use the period generators
\[
	(0,2\pi),\qquad (2\pi/\kappa,-2\pi\Omega/\kappa)
\]
in \((Y,\phi)\).
For \(a=\pm1/\sqrt3\), \(\Omega/\kappa=\pm1/2\), so the least positive pure \(Y\)-period is \(4\pi/\kappa=4\pi(2+\sqrt3)\).
Both signs yield the same period lattice.
Indeed the two choices for the second generator differ by \((0,2\pi)\) up to sign.
The corresponding disk framings will distinguish the two parities of the intersection form in Section~\ref{sec:top}.
Set \(R=1+c\cosh u_0\), \(\chi=\kappa Y\) and \(\varphi=\phi+\Omega Y\).
The angles \(\chi,\varphi\) now have independent periods \(2\pi\).

The coordinates \((u_0,\chi)\) are polar coordinates in the plane, and \((\vartheta,\varphi)\) are spherical coordinates.
We verify smoothness at the centre of the disk and at the two poles.
Since \(\Delta_R=c^2\sinh^2u_0\) and \(dR=c\sinh u_0\,du_0\), we have \(g_{u_0u_0}=\Sigma\).
In the angular variables the two one-forms in \eqref{eq:kerr} become, with \(P=\sin^2\vartheta\) and \(B_R=R^2-a^2\),
\[
	\begin{aligned}
		dY-aP\,d\phi&=\kappa^{-1}(1+a\Omega P)\,d\chi-aP\,d\varphi,\\
		B_R\,d\phi+a\,dY&=\kappa^{-1}(a-\Omega B_R)\,d\chi+B_R\,d\varphi .
	\end{aligned}
\]
At \(u_0=0\) one has \(B_R=2R_+\), so \(a-\Omega B_R=O(u_0^2)\).
Only the first square contributes to the leading coefficient in the collapsing direction.
As \(1+a\Omega P=\Sigma(R_+,\vartheta)/(2R_+)\) and \(c/\kappa=2R_+\), we get
\[
	\left.\frac{g_{\chi\chi}}{u_0^2}\right|_{u_0=0}
	=\frac{c^2(1+a\Omega\sin^2\vartheta)^2}{\kappa^2\Sigma(R_+,\vartheta)}
	=\Sigma(R_+,\vartheta).
\]
At either pole, \(g_{\varphi\varphi}/\sin^2\vartheta\) and \(g_{\vartheta\vartheta}\) have the same limit \(R^2-a^2\).
In both angular squares the mixed coefficient has the factor \(u_0^2\sin^2\vartheta\), so \(g_{\chi\varphi}/(u_0^2\sin^2\vartheta)\) is smooth.
All the quotients just considered are even in the two polar radii.
These conditions give smoothness also at the corners, since \(u_0^2d\chi\) and \(\sin^2\vartheta\,d\varphi\) are smooth there.
The completion is \(\Kerr=\R^2\times S^2\).
We call the sphere \(u_0=0\) the bolt.
On this sphere \(K=\partial_Y=\kappa\partial_\chi+\Omega\partial_\varphi\) restricts to \(\Omega\partial_\varphi\).
It vanishes precisely at the two poles.
Every other orbit on the bolt has period
\[
	2\pi/|\Omega|=4\pi/\kappa=\ell_*.
\]
The bolt generates \(H_2(\Kerr;\Z)\) by the product description.
Truncation at a large constant value of \(R\) gives \(D^2\times S^2\).

On the double cover of the end take \(Y\) of its pure period, \(q=R-1\), and \(X=q(\cos\vartheta,\sin\vartheta\cos\phi,\sin\vartheta\sin\phi)\).
The second period generator acts by a half-turn in the \(X_1,X_2\) plane and a shift of \(\ell_*/2\) in \(Y\).
To check the coefficients put \(B_R=R^2-a^2\), so that \(\Delta_R=B_R-2R\) and \(\Sigma=B_R+a^2\sin^2\vartheta\).
The angular square in \eqref{eq:kerr} gives
\[
	g_{YY}=1-\frac{2R}{\Sigma},\qquad
	g_{Y\phi}=\frac{2aR\sin^2\vartheta}{\Sigma},\qquad
	\frac{g_{\phi\phi}}{\sin^2\vartheta}=B_R-\frac{2Ra^2\sin^2\vartheta}{\Sigma}.
\]
For the last identity the numerator is \(B_R^2+a^2\sin^2\vartheta\,\Delta_R=B_R\Sigma-2Ra^2\sin^2\vartheta\).
Now \(\Delta_R=q^2-c^2\), and both \(B_R\) and \(\Sigma\) are \(q^2+2q+O(1)\).
Thus the radial coefficient \(\Sigma/\Delta_R\) and the two angular coefficients relative to the Euclidean metric are \(1+2/q+O(q^{-2})\).
Since \(\sin^2\vartheta\,d\phi=(X_1dX_2-X_2dX_1)/q^2\), this one-form has Cartesian coefficients \(O(q^{-1})\).
Multiplication by \(2aR/\Sigma=O(q^{-1})\) gives the required order \(O(q^{-2})\) for the mixed term.
After subtraction of the leading terms, each coefficient is \(q^{-2}\) times a smooth function of \(1/q\) and \(X/q\).
Indeed the two angular coefficients agree at the poles, and their difference in the unit spherical frame is divisible by \(\sin^2\vartheta\).
This proves \eqref{eq:end} with \(m_*=1\) and gives completeness at infinity.

We next describe the complex structure for which \(\gK\) is conformally K\"ahler.
Write \(w=\cos\vartheta\), \(P=1-w^2\), \(B_R=R^2-a^2\) and put
\[
	\alpha=dY-aP\,d\phi,\qquad \beta=a\,dY+B_R\,d\phi .
\]
Then \eqref{eq:kerr} and a compatible fundamental form are
\[
	\gK=\frac{\Sigma}{\Delta_R}dR^2+\frac{\Delta_R}{\Sigma}\alpha^2
	+\frac{\Sigma}{P}dw^2+\frac P\Sigma\beta^2,\qquad
	\omega_g=dR\wedge\alpha-dw\wedge\beta .
\]
Set \(f=R-aw\).
We have \(\iota_K\omega_g=-df\), and
\[
	d\omega_g=-2(R+aw)\,dR\wedge dw\wedge d\phi,\qquad
	df\wedge\omega_g=-\Sigma\,dR\wedge dw\wedge d\phi.
\]
As \(\Sigma=f(R+aw)\), it follows that \(f^{-2}\omega_g\) is closed.

To see integrability, take the two forms of type \((1,0)\)
\[
	\theta_1=\frac{\Sigma}{\Delta_R}dR+\ii\alpha,\qquad
	\theta_2=-\frac{\Sigma}{P}dw+\ii\beta .
\]
The combinations which give \(dY,d\phi\) as imaginary parts are exact.
Indeed
\[
	\begin{aligned}
		\Sigma^{-1}(B_R\theta_1+aP\theta_2)
		&=(B_R/\Delta_R)dR-a\,dw+\ii\,dY,\\
		\Sigma^{-1}(\theta_2-a\theta_1)
		&=-(a/\Delta_R)dR-dw/P+\ii\,d\phi .
	\end{aligned}
\]
Consequently \(G=f^{-2}\gK\) is K\"ahler, with local holomorphic coordinates \(U+\ii Y,V+\ii\phi\), where
\begin{equation}\label{eq:UVK}
	U=U_*(R)-aw,\qquad V=V_*(R)+\log\tan(\vartheta/2),\qquad
	U_*'=\frac{B_R}{\Delta_R},\quad V_*'=-\frac a{\Delta_R}.
\end{equation}
The primitives in \eqref{eq:UVK} have a convenient common logarithm.
Indeed \(q=R-1\), \(\Delta_R=q^2-c^2\) and \(B_R=\Delta_R+2q+2\).
With \(L_c(q)=\log((q-c)/(q+c))\), so that \(L_c'=2c/(q^2-c^2)\), we can take
\[
	U_*=q+\log(q^2-c^2)+c^{-1}L_c(q),\qquad
	V_*=-\frac{a}{2c}L_c(q).
\]
In particular \(U_*=q+2\log q+O(q^{-1})\) and \(V_*=O(q^{-1})\) at infinity.

We shall also need the global complex surface.
The period generators give the single-valued functions
\[
	\xi=\exp\{\kappa(U+\ii Y)\},\qquad
	\zeta=\exp\{V+\ii\phi+\Omega(U+\ii Y)\}
\]
with independent arguments \(\chi,\varphi\).
For fixed \(w\), \(U_*\) increases from \(-\infty\) to \(\infty\).
On fixing \(U\) instead, we find
\[
	\left.\frac{dR}{dw}\right|_U=\frac{a\Delta_R}{B_R},\qquad
	\left.\frac{d\log|\zeta|}{dw}\right|_U=-\frac1P-\frac{a^2}{B_R}<0.
\]
The logarithm runs from \(+\infty\) to \(-\infty\) as \(w\) increases from \(-1\) to \(1\).
Thus \((\xi,\zeta)\) gives a diffeomorphism of the principal part onto \((\C^*)^2\).

Near the bolt we have \(q=c\cosh u_0\).
The identities
\[
	q^2-c^2=c^2\sinh^2u_0,\qquad
	\frac{q-c}{q+c}=\tanh^2(u_0/2)
\]
show that each of the two logarithms in \(U_*\) is \(2\log u_0\) plus a smooth function of \(u_0^2\).
As \(2+2/c=\kappa^{-1}\) and \(a/c=\Omega/\kappa\), we find
\[
	U_*=\kappa^{-1}\log u_0+b_1(u_0^2),\qquad
	V_*=-(\Omega/\kappa)\log u_0+b_2(u_0^2)
\]
with smooth \(b_1,b_2\).
Hence \(\xi\) is \(u_0 e^{\ii\chi}\) times a positive smooth factor, and on the bolt \(\zeta\) is a positive constant times \(e^{-a\Omega w}\tan(\vartheta/2)e^{\ii\varphi}\).
Its radial logarithmic derivative in \(w\) is \(-1/P-a\Omega<0\).
At the poles use \(\zeta\) or \(1/\zeta\), each a stereographic coordinate times a positive smooth factor in its own chart.
These formulas have nonsingular differential also at the corners, since each vanishing coordinate is its polar variable times a nonzero smooth factor.
They extend the complex structure and identify the completed surface with \(\C\times\CP^1\).

It remains to verify the scalar identity of Lemma~\ref{lem:scalar}.
The volume density in \(R,w,Y,\phi\) is \(\Sigma\).
As \(f_R=1\), \(f_w=-a\), we obtain
\[
	\Delta_{\gK}f=\frac{\Delta_R'-aP'}{\Sigma}
	=\frac2f-\frac2{\Sigma},\qquad
	a_0=1-\frac{2R}{\Sigma}.
\]
Thus \(f^2\Delta_{\gK}f-2fa_0=2f(2R-f)/\Sigma=2\).
In the coordinates of Lemma~\ref{lem:scalar}, \(\mathcal V=\Delta_R P=O(q^2)\).
The two functions \(\log|\xi|=\kappa U\) and \(\log|\zeta|=V+\Omega U\) range independently over \(\R\).
Thus every line of constant \(V\) extends to \(U=+\infty\).
Since \(U=U_*(R)-aw\) and \(|w|<1\), we have \(q\to\infty\) along each such line.
The lemma proves \eqref{eq:modelcurv} with \(m=1\).

\subsection{The Chen--Teo filling}\label{sec:coregeometry}
For the Chen--Teo metric \cite{CT} take \(m=1/\sqrt2\), \(c=c_{\rm C}\) and \(\ell=4\pi c\).
The complex coordinates below give the gradient lines of Lemma~\ref{lem:scalar} and the compact curves used in Section~\ref{sec:rigidity}.
For \(0<u,v<1\), put
\[
	S=u+v,\qquad \nu=v-u,\qquad p=uv,\qquad h=1+mS,\qquad
	P=u(1-u^2),\qquad R_v=v(1-v^2).
\]
It will be useful to express the coefficients in terms of \(S,\nu,p\).
The required algebra uses
\[
	2m^2=1,\qquad \nu^2=S^2-4p,\qquad u^3+v^3=S^3-3pS.
\]
Define \(A,\mathcal D,B\) by the first expressions below.
\[
	\begin{aligned}
		A&=1-S^2+3p=(P+R_v)/S,\\
		\mathcal D&=h(A+mSh)=h(h-S^2/2+3p),\\
		B&=\frac{m\nu p}{S}(A+2h^2)=\frac{m\nu p}{S}(3+3p+4mS).
	\end{aligned}
\]
For the middle line, \(A+mSh=1+mS-S^2/2+3p\).
For the last, \(A+2h^2=3+3p+4mS\).
Write \(a=A/\mathcal D\), \(b=B/\mathcal D\) and \(\Omega=B/A\).
Both \(A\) and \(\mathcal D\) are positive in the open square.
The metric is
\begin{equation}\label{eq:ct}
	\gc=\frac{\mathcal D}{S^3}\left(\frac{du^2}{P}+\frac{dv^2}{R_v}\right)
	+a(dY+\Omega\,d\phi)^2+\frac{4PR_v}{S^4a}d\phi^2,
\end{equation}
where the period lattice in the \((Y,\phi)\)-plane is
\begin{equation}\label{eq:periods}
	\Z(0,2\pi)+\Z(2\pi c,-\pi).
\end{equation}
In particular, \(K=\partial_Y\) has least period \(\ell\) on the principal orbits and \(P_\phi=\partial_\phi\) has period \(2\pi\).
Since \(B\) is skew-symmetric in \(u,v\) and the lattice is invariant under \(Y\mapsto-Y\), the map
\begin{equation}\label{eq:cttau}
	\tc(u,v,Y,\phi)=(v,u,-Y,\phi+\pi/2)
\end{equation}
is an isometry.
Its square is translation by \(\ell/2\) in \(Y\).

Let \(q=S^{-1}\), \(f_C=q+m\), \(x=f_C^{-1}\) and \(G=x^2\gc\).
We look for real coordinates \(U,V\) in which the radial block of the metric equals its angular block.
The angular one-forms are \(dY+\Omega\,d\phi\) and \(d\phi\).
Their radial counterparts will be \(dU+\Omega\,dV\) and \(dV\).
To arrange in addition that \(\partial_U=\nabla^{\gc} f_C\), the metric dual of \(\partial_U\) must be \(a(dU+\Omega\,dV)=df_C\).
These requirements lead to the following functions.
\[
	\begin{aligned}
		U&=q-2m\log S+\frac c2\log((1-u)(1-v))+\frac{c-2}{2}\log((1+u)(1+v)),\\
		V&=\frac12\log\frac vu+\frac14\log\frac{1-u^2}{1-v^2}.
	\end{aligned}
\]
Their differentials satisfy
\begin{equation}\label{eq:dUV}
	dV=\frac{dv}{2R_v}-\frac{du}{2P},\qquad
	dU+\Omega\,dV=\frac{df_C}{a}.
\end{equation}
The first identity follows by differentiating the two logarithms of \(V\).
For instance \(2V_u=-1/u-u/(1-u^2)=-1/P\).
For the second identity we compare the \(du\)-coefficients and use the symmetry in \(u,v\).
Set \(T_1(u)=u+(c-1)u^2\), where \(c-1=3m/2\).
The \(u\)-derivatives of the last two logarithms in \(U\), with their coefficients and with sign reversed, give
\[
	\frac{c}{2(1-u)}-\frac{c-2}{2(1+u)}
	=\frac{1+(c-1)u}{1-u^2}=\frac{T_1(u)}{P}.
\]
Consequently
\[
	-U_u=\frac{1+2mS}{S^2}+\frac{T_1(u)}{P},\qquad
	-U_v=\frac{1+2mS}{S^2}+\frac{T_1(v)}{R_v}.
\]
The sum and difference needed here are
\begin{equation}\label{eq:ctpair}
	\begin{aligned}
		\mathcal D-A(1+2mS)
		&=mS(h^2-A)=S\big(T_1(u)+T_1(v)\big),\\
		P T_1(v)-R_vT_1(u)
		&=p\nu\big(S+(c-1)(1+p)\big)=SB/2 .
	\end{aligned}
\end{equation}
Indeed \(h^2-A=2mS+\tfrac32(u^2+v^2)\), and factoring out \(p\) in the second line leaves the difference of \((1-u^2)(1+(c-1)v)\) and its interchange.
Using \(SA=P+R_v\), we obtain
\[
	A T_1(u)+B/2=\frac{P}{S}\big(T_1(u)+T_1(v)\big).
\]
Thus \(-A U_u-B V_u=A(1+2mS)/S^2+(T_1(u)+T_1(v))/S=\mathcal D/S^2\) by \eqref{eq:ctpair}.
Interchanging \(u,v\) changes the signs of both \(B\) and \(V\), and proves the other coefficient of \eqref{eq:dUV}.

We next check that the radial and angular parts of \(\gc\) have the same matrix in the coframes \((dU,dV)\) and \((dY,d\phi)\).
Here \(df_C=-S^{-2}dS\), and
\[
	\begin{aligned}
		dS^2+4PR_v(dV)^2
		&=(du+dv)^2+PR_v\left(\frac{dv}{R_v}-\frac{du}{P}\right)^2\\
		&=SA\left(\frac{du^2}{P}+\frac{dv^2}{R_v}\right).
	\end{aligned}
\]
Dividing by \(S^4a\) and using \eqref{eq:dUV} changes this radial block into \(a(dU+\Omega\,dV)^2+4PR_v(S^4a)^{-1}(dV)^2\).
The common matrix is
\[
	\mathcal M=\begin{pmatrix}a&b\\ b&a\Omega^2+4PR_v/(S^4a)\end{pmatrix}.
\]

Let \(J\) be the complex structure with local holomorphic coordinates \(U+\ii Y,V+\ii\phi\).
Since the two blocks coincide, \(G=x^2\gc\) is Hermitian.
To prove that it is K\"ahler it suffices to show that the two entries of the column \(x^2\mathcal M(dU,dV)^\top\) are exact.
We claim that they are \(-dx,dy_0\), respectively, where \(y_0=\nu(h+p)/(Sh)\).
This will give
\begin{equation}\label{eq:moment}
	\omega=G(J\,\cdot,\cdot)=-dx\wedge dY+dy_0\wedge d\phi.
\end{equation}
For the first entry, \eqref{eq:dUV} gives \(x^2a(dU+\Omega\,dV)=x^2df_C=-dx\).
The second row, multiplied by \(h^2\), is
\[
	-\Omega\,dS+\frac{2}{S^2a}(-R_v\,du+P\,dv)
	=\frac{\mathcal D}{S}\,d\nu+
	\left(\frac{P-R_v}{S^2a}-\Omega\right)dS .
\]
It remains to identify this form with \(h^2dy_0\).
Keep \(S\) fixed first, so \(p_\nu=-\nu/2\).
Then \(S h^2(y_0)_\nu=h(h+p-\nu^2/2)=\mathcal D\).
At fixed \(\nu\) we have \(p_S=S/2\), whence
\[
	S^2h^2(y_0)_S=\nu\big(-h^2+S^2h/2-(1+2mS)p\big).
\]
In the coefficient of \(dS\) use \(P-R_v=-\nu(A-2p)\).
After multiplication by \(S^2\) it becomes
\[
	\begin{aligned}
		\frac{\mathcal D(P-R_v)-S^2B}{A}
		&=-\nu\mathcal D+\frac{\nu p}{A}\{2\mathcal D-mS(A+2h^2)\}\\
		&=-\nu\mathcal D+\nu p(2+mS).
	\end{aligned}
\]
The last equality follows by inserting \(\mathcal D=hA+mSh^2\).
Using instead \(\mathcal D=h(h-S^2/2+3p)\), we recover precisely \(S^2h^2(y_0)_S\) above.
It follows that \(G\) is K\"ahler, \(\iota_K\omega=dx\), and
\begin{equation}\label{eq:K}
	K=-J\nabla^G x=J\nabla^{\gc} f_C,\qquad
	\nabla^G x=-\partial_U.
\end{equation}

Although the angles in the two holomorphic coordinates have coupled periods, \eqref{eq:periods} gives their character lattice explicitly.
To obtain single-valued coordinates put
\[
	z_1=\exp\left(\frac{U+\ii Y}{2c}-(V+\ii\phi)\right),\qquad
	z_2=\exp\left(\frac{U+\ii Y}{2c}+(V+\ii\phi)\right).
\]
The changes of arguments along the two generators of the lattice, divided by \(2\pi\), are \((-1,1)\) and \((1,0)\).
They form a basis of \(\Z^2\).
For fixed \(S\in(0,2)\), the derivative of \(V\) along \(v=S-u\) is \(-1/(2P)-1/(2R_v)\), and the limiting values are \(+\infty\) and \(-\infty\).
Along a level set of \(V\), \(dU/dS=-1/(S^2a)\), and \(U\) decreases from \(+\infty\) to \(-\infty\) as \(S\) increases from \(0\) to \(2\).
Thus \((z_1,z_2)\) identifies the open set of principal orbits with \((\C^*)^2\).

\begin{figure}[htbp]
\centering
\begin{tikzpicture}[ht diagram]
  \begin{scope}[shift={(1.00,0)}]
    \draw (0,2.80) -- (0,0) -- (2.80,0);
    \draw[ht heavy] (0,2.80) -- node[above=2pt] {$E$}
      (2.80,2.80) -- node[right=3pt] {$F$} (2.80,0);
    \node[ht point,label={above left:$(0,1)$}] at (0,2.80) {};
    \node[ht point,label={above right:$(1,1)$}] at (2.80,2.80) {};
    \node[ht point,label={below right:$(1,0)$}] at (2.80,0) {};
    \node[ht open,label={below left:$(0,0)$}] at (0,0) {};
    \draw[ht fine,->] (-.38,.88) -- node[left=1pt] {$v$} (-.38,1.92);
    \draw[ht fine,->] (.88,-.36) -- node[below=1pt] {$u$} (1.92,-.36);
    \draw[ht fine,->] (1.10,1.10) -- (.19,.19);
    \node at (1.45,1.40) {$S\to0$};
  \end{scope}
  \draw[->,line width=.65pt] (5.60,1.52) -- node[above=3pt] {blow-down}
    node[below=4pt] {$(z_1,z_2)\longmapsto(z_1z_2,z_1)$} (9.00,1.52);
  \begin{scope}[shift={(12.88,0)}]
    \draw[->] (0,2.80) -- node[above=2pt] {$\zeta=0$} (-2.97,2.80);
    \draw[->] (0,0) -- node[below=2pt] {$\zeta=\infty$} (-2.97,0);
    \draw[ht heavy] (0,2.80) -- node[right=3pt] {$\xi=0$} (0,0);
    \draw[ht fine,->] (-.72,1.40) -- node[above=2pt] {$|\xi|$} (-2.44,1.40);
    \node[ht point,label={above right:$(0,0)$}] at (0,2.80) {};
    \draw (0,2.80) circle[radius=3.8pt];
    \node[ht point,label={below right:$(0,\infty)$}] at (0,0) {};
  \end{scope}
\end{tikzpicture}
\caption{The Chen--Teo blow-down on torus orbit spaces.}
\label{fig:chen-teo}
\end{figure}
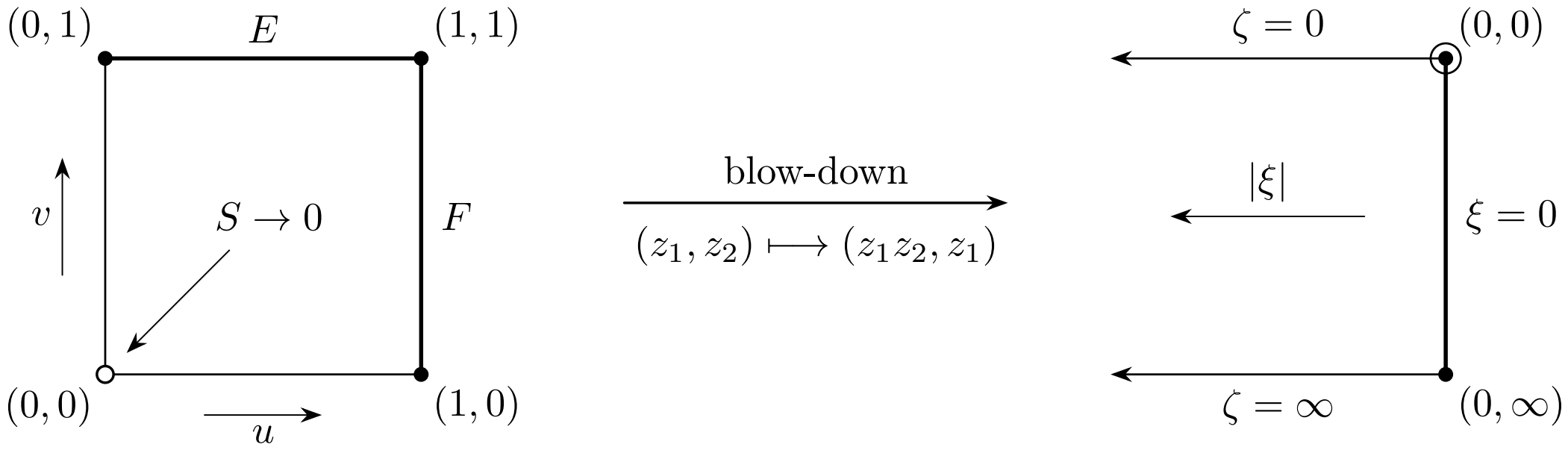

We show that adjoining the axes gives the complex surface
\begin{equation}\label{eq:blow}
	X=\Bl_{(0,0)}(\C_\xi\times\CP^1_\zeta),\qquad
	(\xi,\zeta)=(z_1z_2,z_1).
\end{equation}
The coordinates on the right describe the blow-down on the principal orbits.
In Figure~\ref{fig:chen-teo}, \(E\) is the exceptional curve and \(F\) is the proper transform of the fibre \(\xi=0\).
For the verification, write \(F_1\sim_{\rm sm}F_2\) when their quotient extends as a smooth strictly positive function across the indicated edges.
Away from \(S=0\), the logarithmic terms of \(U,V\) give
\[
	|z_1|^2\sim_{\rm sm}\frac{u(1-v)}{v},\qquad
	|z_2|^2\sim_{\rm sm}\frac{v(1-u)}{u},\qquad
	|\xi|^2\sim_{\rm sm}(1-u)(1-v).
\]
The variables \(\xi=z_1z_2\) and \(\zeta=z_1\) give \(\xi/\zeta=z_2\) and \(\zeta/\xi=1/z_2\).
The first two charts in the following table are therefore the two blow-up charts and the last is the chart at \(\zeta=\infty\).
The last column lists the squared moduli up to smooth positive factors.
\begin{center}
	\begin{tabular}{@{}ccc@{}}
		\toprule
		Vertex \((u,v)\)& Holomorphic coordinates & Squared moduli\\
		\midrule
		\((1,1)\)&\((z_1,z_2)\)&\((1-v,1-u)\)\\
		\((0,1)\)&\((\xi,1/z_2)\)&\((1-v,u)\)\\
		\((1,0)\)&\((\xi,1/z_1)\)&\((1-u,v)\)\\
		\bottomrule
	\end{tabular}
\end{center}
At each vertex the two squared moduli are the distances to the two incident edges multiplied by smooth positive factors, in some order.
Hence their Jacobian is nonsingular.

On the interior of \(u=1\) we have \(A=v(1-v)\) and \(B/A=-m(A+2h^2)/S\).
Here \(A+2h^2=3+3v+4m(1+v)=(3+4m)S\), so that \(\Omega=-m(3+4m)=-2c\).
It follows from \eqref{eq:dUV} that
\[
	\partial_v\log|z_1|=\frac1{2c}(U_v-2cV_v)=-\frac1{2cS^2a}<0 .
\]
The endpoint limits of \(\log|z_1|\) are \(+\infty\) and \(-\infty\) by the formulas for the squared moduli.
The edge \(v=1\) follows by interchanging \(u,v\) and \(z_1,z_2\).
On \(u=0\) or \(v=0\) use \(\log|\xi|=U/c\) and \(\Omega=0\) in the same equation.
This proves the assertion about the charts, including the smooth dependence of \(u,v\) on the squared moduli up to the edges.

We check that the metric extends in these charts.
For the circles collapsing at \(u=0,v=0\) one has \(y_0=1,-1\), respectively.
At \(u=1\) the primitive collapsing vector is \(cK+P_\phi/2\), and at \(v=1\) it is \(cK-P_\phi/2\), with angular period \(2\pi\).
On \(u=1\) one has \(S=1+v\) and \(h+p=(1+m)S\).
Thus \(y_0=(v-1)(1+m)/h\) and \(x-x(1,1)=(v-1)/(h(1+2m))\).
Since \(2c=(1+m)(1+2m)\), we have \(cx-y_0/2=c\,x(1,1)\).
The corresponding identity at \(v=1\) is \(cx+y_0/2=c\,x(1,1)\).
These are the Hamiltonians of the two collapsing circles by \eqref{eq:moment}.

To see why these constants give smoothness, let \(r_0e^{\ii\theta_0}\) be one of the chart coordinates, and write \(H_0\) for the Hamiltonian of its angular vector.
The preceding identities say that \(H_0\) is constant on the edge \(r_0=0\).
By smooth dependence on the squared moduli we may therefore write \(H_0=H_0|_{r_0=0}+r_0^2 b_0\) with \(b_0\) smooth.
The corresponding term of \(\omega\) is
\[
	-dH_0\wedge d\theta_0=-d(b_0r_0^2\,d\theta_0).
\]
It is smooth since \(r_0^2d\theta_0\) is the ordinary Cartesian form \(x_1dx_2-x_2dx_1\) in this complex coordinate.
The same argument applies to both coordinates at a vertex.

For nondegeneracy, the absolute density of \(\omega^2/2\) in \((u,v,Y,\phi)\) is
\[
	\left|\frac{\partial(x,y_0)}{\partial(u,v)}\right|
	=2 x_S(y_0)_\nu
	=\frac{2\mathcal D}{S h^4},
\]
since \(dS\wedge d\nu=2du\wedge dv\) and \(x_S=h^{-2}\).
The Jacobian calculation for the squared moduli shows that the density stays nonzero in Cartesian coordinates, using \(d(r_0^2)\wedge d\theta_0=2dx_1\wedge dx_2\).
Consequently \(G\) and \(\gc\) extend as smooth positive definite metrics.
In the first chart the isometry \eqref{eq:cttau} is \((z_1,z_2)\mapsto(-\ii\bar z_2,\ii\bar z_1)\).
This formula interchanges the other two charts and extends smoothly across their axes.

We now determine the marking at infinity.
Put \(u=S\cos^2(\theta/2)\), \(v=S\sin^2(\theta/2)\), and set
\[
	(X_0,X_1,X_2)=q(\cos\theta,\sin\theta\cos\phi,\sin\theta\sin\phi).
\]
On the double cover \(Y\) has period \(\ell\), and we use the order \(X_0,X_1,X_2,Y\) as in \eqref{eq:end}.
The metric, the deck transformation and the interchange are given by
\[
	\begin{aligned}
		\gc&=\delta+\frac{2m}{q}D+O_\infty(q^{-2}),\\
		\iota_C(X_0,X_1,X_2,Y)&=(X_0,-X_1,-X_2,Y+\ell/2),\\
		\tc(X_0,X_1,X_2,Y)&=(-X_0,-X_2,X_1,-Y).
	\end{aligned}
\]

To verify the order of the error, \(uv=S^2\sin^2\theta/4\) gives \(A=1+O(S^2)\), \(\mathcal D=1+2mS+O(S^2)\) and \(B=O(S^2\sin^2\theta)\).
Write \(u=S t_1\), \(v=S(1-t_1)\), with \(t_1=\cos^2(\theta/2)\).
Adding the two squares gives
\[
	\frac{du^2}{u}+\frac{dv^2}{v}
	=\frac{dS^2}{S}+\frac{S\,dt_1^2}{t_1(1-t_1)}
	=\frac{dS^2}{S}+S\,d\theta^2 .
\]
The factors \(u/P\) and \(v/R_v\) equal \(1+O(S^2)\), so after multiplication by \(\mathcal D/S^3\) the leading block is \((1+2mS)(dq^2+q^2d\theta^2)\).

The coefficient \(4PR_v/(S^4a)\) is \(q^2\sin^2\theta\,(1+2mS+O(S^2))\), whereas \(a=1-2mS+O(S^2)\).
The coefficients of \(d\theta^2\) and \(\sin^2\theta\,d\phi^2\), after division by \(q^2\), are smooth functions of \(S,\cos\theta\) and agree at both poles.
Their difference is therefore divisible by \(\sin^2\theta\) in these variables.
The mixed terms involve only the smooth spherical forms \(d(\cos\theta)\) and \(\sin^2\theta\,d\phi\).
This proves the derivative estimates up to the axes by differentiation on annuli.
In particular, \(\gc\) is complete and \(\Vol_G\{q>Q_0\}=O(Q_0^{-1})\).

This description also determines the diffeomorphism type of the truncation at \(q=Q\).
In fact \(\log|\xi|=U/c\) and
\[
	U=q+2m\log q-q^{-1}+O(q^{-2}),\qquad
	\partial_q U=1+2m/q+O(q^{-2})
\]
at fixed angle, uniformly up to the two axes.
The two logarithms with arguments tending to one have combined linear term \(-S\), which gives the first expansion.
Thus a large level of \(U\) is a smooth graph over an end cross section and is isotopic to \(q=\mathrm{const.}\) in the collar.
By \eqref{eq:blow} cutting at this level restricts \(\xi\) to a disk containing the centre of the blow-up.
This proves the assertion about \(D^2\times S^2\) blown up at an interior point, including its orientation.

To apply Lemma~\ref{lem:scalar} we compute \(\Delta_{\gc} f_C\).
The volume density of \(\gc\) in \(u,v,Y,\phi\) is \(2\mathcal D/S^5\), by multiplication of the determinants of the two blocks in \eqref{eq:ct}.
For any function \(b_0\) of \(u,v\) this gives
\begin{equation}\label{eq:lapct}
	\Delta_{\gc} b_0=\frac{S^5}{\mathcal D}
	\left\{\partial_u\left(\frac{P}{S^2}\partial_u b_0\right)
	+\partial_v\left(\frac{R_v}{S^2}\partial_v b_0\right)\right\}.
\end{equation}
Since \(f_C=1/S+m\), both first derivatives are \(-1/S^2\).
Using \(P+R_v=SA\) and \(P'+R_v'=2-3(u^2+v^2)=2A-S^2\), we get
\[
	\Delta_{\gc} f_C=\frac{4(P+R_v)-S(P'+R_v')}{\mathcal D}
	=\frac{S(2A+S^2)}{\mathcal D}.
\]
Now \(a_0=a=A/\mathcal D\), so
\[
	f_C^2\Delta_{\gc} f_C-2f_Ca
	=\frac{h\{2(h-1)A+hS^2\}}{S\mathcal D}
	=\frac{2mh(A+mSh)}{\mathcal D}=2m,
\]
where we used \(h-1=mS\) and \(2m^2=1\).
The volume density in \(U,V,Y,\phi\) is \(\mathcal V=\det\mathcal M=4PR_v/S^4=O(q^2)\).
At fixed \(V\) we have seen that \(U\to\infty\) implies \(S\to0\).
Together with \eqref{eq:K} and the end estimates this verifies all the hypotheses of Lemma~\ref{lem:scalar}.
We have proved \eqref{eq:modelcurv} also for \(\gc\).

We now describe the compact curves on \(X\).
It follows from \eqref{eq:blow} that \(X\) is simply connected and \(\chi(X)=3\).
Let \(E\) and \(F\) be the closures of \(z_1=0\) and \(z_2=0\) in the first blow-up chart.
They are the exceptional curve and the proper transform of the fibre \(\xi=0\), respectively.
Since the full transform of the fibre is \(E+F\), these two spheres form a basis of \(H_2(X;\Z)\).
The intersection numbers are \(E^2=-1\), \(E\cdot F=1\) and \(F^2=-1\).
Indeed \(E\) is exceptional, \(F\) meets it transversely in the first chart and \((E+F)^2=0\).
In the basis \(E,E+F\) the intersection form is \(\diag(-1,0)\).
The action \(Y\mapsto Y+2c\theta_1\) has weights \((1,1)\) in the first chart and \((2,-1)\) in each of the two other charts.
It has precisely three fixed points, and is nontrivial on both \(E\) and \(F\).
In the first chart the two spheres are the coordinate axes.
On each punctured axis the remaining coordinate is multiplied by \(e^{\ii\theta_1}\).
Each sphere therefore has two fixed points, and every other orbit has period \(4\pi c=\ell_*\).
This completes the proof of Proposition~\ref{prop:models}.

\section{The surgery and the matching problem}\label{sec:top}

The diffeomorphism type is independent of the order of the fillings.
Their positions and scales may depend on this order.

Let \(N\) be a positive even integer and set
\[
	d=N^2+1,\qquad s=d^{-1},\qquad r=\sqrt s,\qquad v_-=(N,1),\quad v_+=(-1,N).
\]
In \([0,L]\times\bT^2\), where \(\bT^2=\R^2/\Z^2\), collapse the circles generated by \(v_-\) at \(0\) and by \(v_+\) at \(L\).
The two primitive meridians have coordinates \((1,0),(N,d)\) in the basis \(v_-,(-1,0)\).
We obtain a lens space \(B_N\).
The inversion \(\zeta\mapsto-\zeta\) extends smoothly to either solid torus as \((w,\theta)\mapsto(\bar w,-\theta)\) in disk and circle coordinates.
It preserves orientation.
Take the quotient of \(B_N\times\R/\Z\) by the free involution
\[
	\iota(t,\zeta,y)=(t,-\zeta,y+1/2).
\]
The \(y\)-translations give an effective circle action on the quotient.

\begin{figure}[htbp]
\centering
\begin{tikzpicture}[ht diagram]
  \begin{scope}[shift={(.10,0)}]
    \draw (0,0) rectangle (2.48,2.48);
    \foreach \y in {0,2.48}
      \draw[->,ht fine] (.95,\y) -- (1.36,\y);
    \foreach \x in {0,2.48}
      \draw[-{Stealth[scale=.86] Stealth[scale=.86]},ht fine] (\x,.87) -- (\x,1.45);
    \foreach \x in {.62,1.86}{
      \foreach \y in {.62,1.86}{\node[ht point] at (\x,\y) {};}
    }
    \draw (.62,.62) circle[radius=4pt];
    \node[below=4pt] at (.62,.57) {$0$};
    \node at (1.24,2.89) {$\mathbb T^2$};
    \node at (1.24,-.52) {$2\zeta=0$};
  \end{scope}
  \begin{scope}[shift={(4.37,0)}]
    \foreach \y in {1.20,1.78,2.36}
      \draw[ht guide] (0,\y) -- (6.45,\y);
    \draw (.00,.38) -- (6.45,.38);
    \node[left=1.8pt] at (0,.38) {$\zeta=0$};
    \foreach \x/\j in {1.10/1,2.21/2,3.225/3,4.24/4,5.35/5}{
      \node[ht open,minimum size=6.4pt] at (\x,.38) {};
      \node[above=4pt] at (\x,.38) {$t_{\j}$};
      \draw[ht fine,->] (\x,-.32) -- (\x,.185);
      \node at (\x,-.52) {$\mathrm C$};
    }
    \draw[ht fine,->] (0,2.89) -- node[fill=white,inner xsep=4pt] {$t$} (6.45,2.89);
    \node[left=2pt] at (0,2.89) {$0$};
    \node[right=2pt] at (6.45,2.89) {$L$};
  \end{scope}
  \begin{scope}[shift={(13.43,1.24)}]
    \draw (0,0) circle[radius=1.09];
    \draw[ht guide] (1.09,0) arc[start angle=0,end angle=180,x radius=1.09,y radius=.35];
    \draw[ht guide] (0,-1.09) -- (0,1.09);
    \draw[ht fine,->] (0,1.09) -- (0,1.69) node[right=1pt] {$X_0$};
    \draw[ht fine] (0,-1.09) -- (0,-1.32);
    \draw[line width=.75pt] (-1.09,0) arc[start angle=180,end angle=360,x radius=1.09,y radius=.35];
    \draw[->,line width=.75pt] (-1.09,0) arc[start angle=180,end angle=318,x radius=1.09,y radius=.35];
    \node[ht point] at (-1.09,0) {};
    \node[ht point] at (1.09,0) {};
    \node[fill=white,inner sep=.8pt] at (0,-.64) {$\pi$};
    \node at (0,-1.76) {$y\longmapsto y+1/2$};
  \end{scope}
\end{tikzpicture}
\caption{Five Chen--Teo fillings of signature \(-1\) give \(M_{4,9}\).}
\label{fig:surgery}
\end{figure}
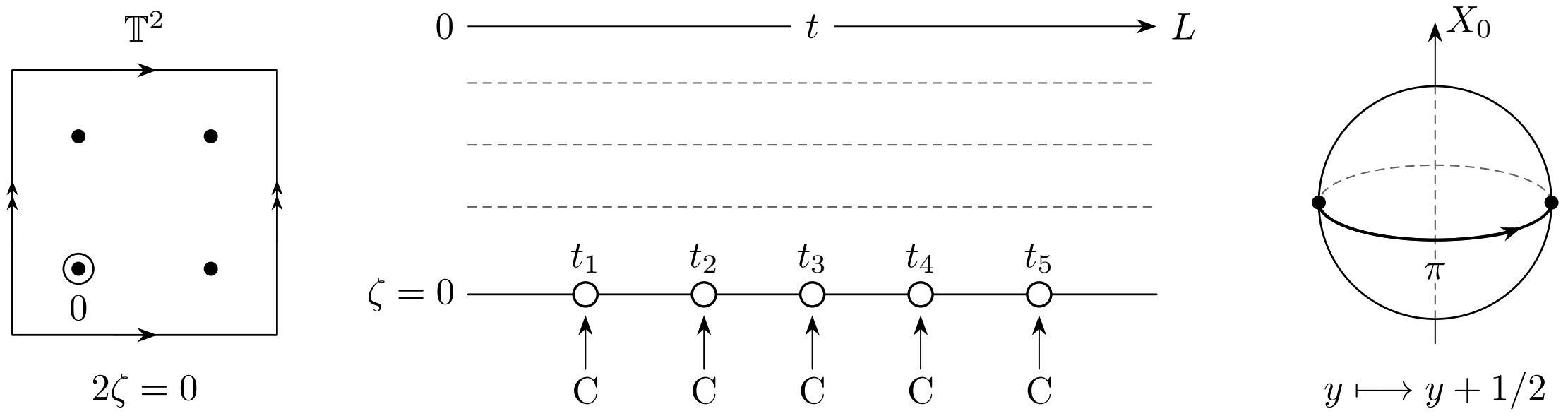

Fix an ordered list of \(m\geq1\) half-turn instantons and choose \(0<t_1<\cdots<t_m<L\).
If \(m=1\), we take the Chen--Teo instanton.
For \(m\geq2\) we allow both types of instantons in any order.
The length \(L\) and the levels \(t_i\) will be determined below.
Remove disjoint open tubes about the orbits over \((t_i,0)\) as in Figure~\ref{fig:surgery}.
The normal monodromy is the half-turn about the \(X_0\)-axis, directed by increasing \(t\).
Each boundary is the mapping torus of a rotation of \(S^2\), hence is diffeomorphic to \(S^2\times S^1\).
With \(Y=\ell_*y\), Proposition~\ref{prop:models} identifies it equivariantly with the boundary of the truncated instanton.
The radial coordinate is given in \eqref{eq:mark}.
For Kerr we use the same marking for both signs of \(a\).
For Chen--Teo we may reverse orientation by reflecting \(X_1\), which preserves \eqref{eq:end} and commutes with the half-turn.
Denote the resulting closed four-manifold by \(M_N\), and its exterior before filling by \(E_N\).
The action is still effective, since the generic orbit in \(E_N\) has period one.

Let \(a_{\rm K}\) count the Kerr spaces and \(c_+,c_-\) the Chen--Teo spaces according to their contribution to the signature.
Thus \(m=a_{\rm K}+c_++c_-\).
A single filling suffices to kill the fundamental group.
Indeed, the two meridians give
\[
	A_N:=\pi_1(B_N)=\Z^2/\langle(N,1),(-1,N)\rangle=\Z/d\Z .
\]
Indeed one generator is \(-N\) times the other and the remaining relation has order \(d\).
Deleting the lifted balls does not change this group, by van Kampen's theorem.

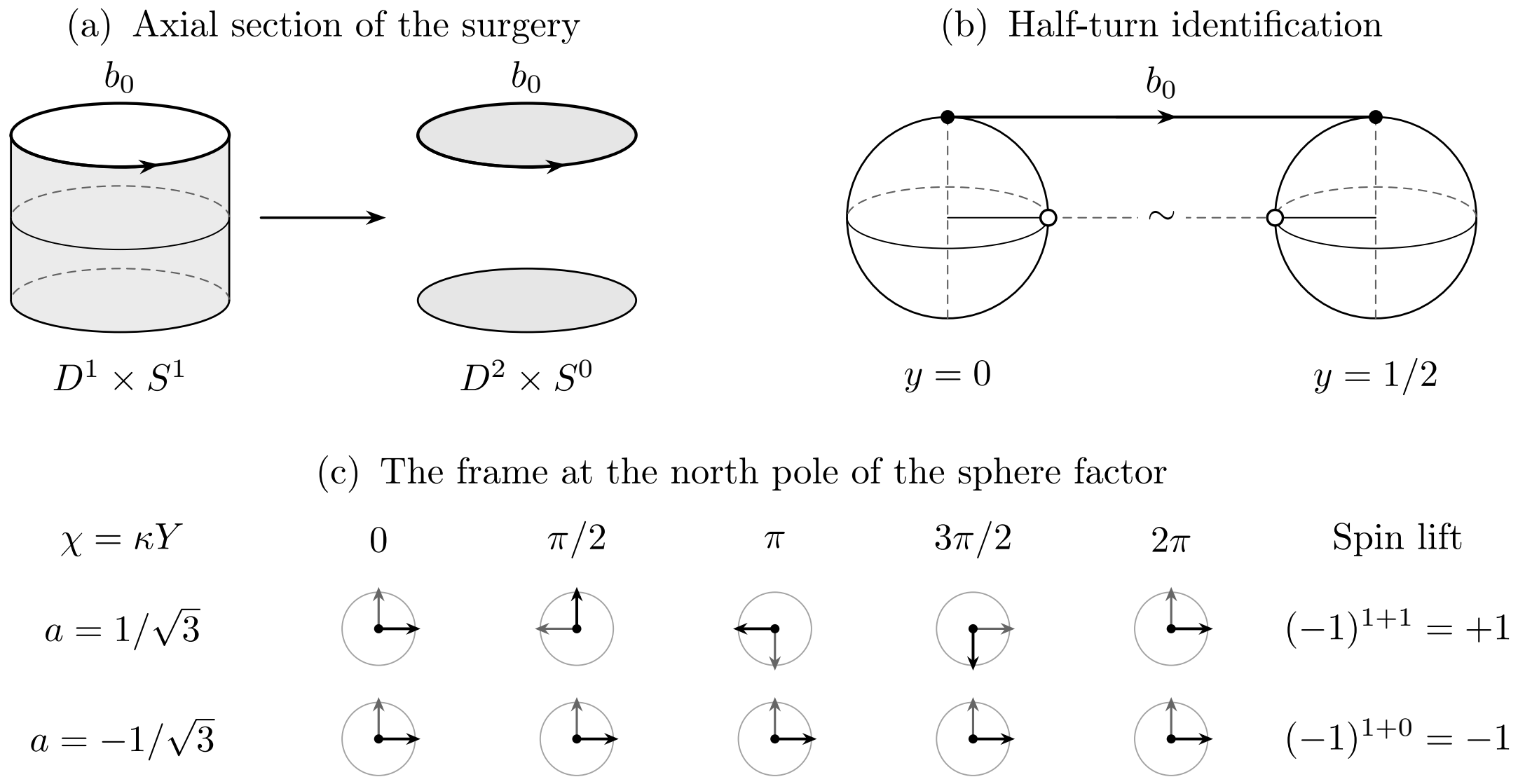
\begin{figure}[htbp]
\centering
\begin{tikzpicture}[ht diagram,
    kerr heading/.style={font=\small},
    kerr rim/.style={line width=.80pt},
    kerr axis/.style={-{Stealth[length=1.35mm,width=1.1mm]},line width=.74pt},
    kerr second/.style={kerr axis,draw=black!60,line width=.59pt}]
  \begin{scope}[shift={(3.48,0)}]
    \node[kerr heading] at (0,1.80) {(a)\enspace Axial section of the surgery};
    \begin{scope}[shift={(-1.92,0)}]
      \fill[black!8] (-1.03,.78) -- (-1.03,-.78)
        arc[start angle=180,end angle=360,x radius=1.03,y radius=.30]
        -- (1.03,.78) arc[start angle=0,end angle=-180,x radius=1.03,y radius=.30];
      \foreach \x in {-1.03,1.03} \draw (\x,-.78) -- (\x,.78);
      \draw[ht guide] (1.03,-.78) arc[start angle=0,end angle=180,x radius=1.03,y radius=.30];
      \draw (-1.03,-.78) arc[start angle=180,end angle=360,x radius=1.03,y radius=.30];
      \draw[ht guide] (1.03,0) arc[start angle=0,end angle=180,x radius=1.03,y radius=.30];
      \draw[ht fine] (-1.03,0) arc[start angle=180,end angle=360,x radius=1.03,y radius=.30];
      \draw[kerr rim,fill=white] (0,.78) ellipse[x radius=1.03,y radius=.30];
      \draw[kerr rim,->] (-1.03,.78) arc[start angle=180,end angle=291,x radius=1.03,y radius=.30];
      \node at (0,1.33) {$b_0$};
      \node at (0,-1.50) {$D^1\times S^1$};
    \end{scope}
    \draw[->,line width=.68pt] (-.59,0) -- (.59,0);
    \begin{scope}[shift={(1.92,0)}]
      \draw[fill=black!10] (0,-.78) ellipse[x radius=1.03,y radius=.30];
      \draw[kerr rim,fill=black!10] (0,.78) ellipse[x radius=1.03,y radius=.30];
      \draw[kerr rim,->] (-1.03,.78) arc[start angle=180,end angle=291,x radius=1.03,y radius=.30];
      \node at (0,1.33) {$b_0$};
      \node at (0,-1.50) {$D^2\times S^0$};
    \end{scope}
  \end{scope}
  \begin{scope}[shift={(11.39,0)}]
    \node[kerr heading] at (0,1.80) {(b)\enspace Half-turn identification};
    \foreach \x in {-2.02,2.02}{
      \draw (\x,0) circle[radius=.95];
      \draw[ht guide] (\x+.95,0) arc[start angle=0,end angle=180,x radius=.95,y radius=.29];
      \draw[ht fine] (\x-.95,0) arc[start angle=180,end angle=360,x radius=.95,y radius=.29];
      \draw[ht guide] (\x,-.95) -- (\x,.95);
      \node[ht point] at (\x,.95) {};
    }
    \draw[kerr rim] (-2.02,.95) -- (2.02,.95);
    \draw[kerr rim,->] (-.43,.95) -- (.15,.95);
    \node at (0,1.28) {$b_0$};
    \draw[ht guide] (-1.07,0) -- node[fill=white,inner xsep=2.5pt] {$\sim$} (1.07,0);
    \draw[ht fine] (-2.02,0) -- (-1.07,0);
    \draw[ht fine] (2.02,0) -- (1.07,0);
    \node[ht open] at (-1.07,0) {};
    \node[ht open] at (1.07,0) {};
    \node at (-2.02,-1.50) {$y=0$};
    \node at (2.02,-1.50) {$y=1/2$};
  \end{scope}
  \begin{scope}[shift={(0,-2.42)}]
    \node[kerr heading] at (7.43,0) {(c)\enspace The frame at the north pole of the sphere factor};
    \node at (1.58,-.62) {$\chi=\kappa Y$};
    \node at (1.58,-1.46) {$a=1/\sqrt3$};
    \node at (1.58,-2.50) {$a=-1/\sqrt3$};
    \node at (13.62,-.62) {Spin lift};
    \node at (13.62,-1.46) {$(-1)^{1+1}=+1$};
    \node at (13.62,-2.50) {$(-1)^{1+0}=-1$};
    \foreach \x/\turn/\lbl in {4.00/0/0,5.87/90/{\pi/2},7.74/180/{\pi},9.61/270/{3\pi/2},11.48/360/{2\pi}}{
      \node at (\x,-.62) {$\lbl$};
      \foreach \y/\ang in {-1.46/\turn,-2.50/0}{
        \begin{scope}[shift={(\x,\y)},rotate=\ang]
          \draw[line width=.36pt,black!36] (0,0) circle[radius=.345];
          \draw[kerr second] (0,0) -- (0,.395);
          \draw[kerr axis] (0,0) -- (.395,0);
          \node[ht point,minimum size=2pt] at (0,0) {};
        \end{scope}
      }
    }
  \end{scope}
\end{tikzpicture}
\caption{The surgery and the two Kerr framings.}
\label{fig:kerr-framings}
\end{figure}

The exterior \(E_N\) is the mapping torus of the punctured \(B_N\) with monodromy induced by inversion.
Its projection to the base circle is \(y\bmod 1/2\).
At the north pole of a boundary sphere the half-turn fixes the point.
Following this pole through half a period in \(y\) gives a section of the projection.
It represents a generator of the fundamental group of the boundary component.
The section splits the fundamental group sequence of the mapping torus.
Thus
\[
	\pi_1(E_N)=A_N\rtimes_{-1}\langle b_0\rangle
\]
where \(b_0\) is such a generator (see Figure~\ref{fig:kerr-framings}(a) and (b)).
Its action on \(A_N\) follows from inversion on the common boundary torus of the two solid tori.

All the fillings are simply connected by Proposition~\ref{prop:models}.
By van Kampen's theorem a single half-turn filling imposes \(b_0=1\).
The conjugacy relation \(b_0xb_0^{-1}=x^{-1}\) then gives \(x^2=1\) for \(x\in A_N\).
As \(N\) is even, \(d\) is odd and \(A_N/2A_N=0\).
All further fillings preserve simple connectivity.

As a mapping torus over a circle the exterior has Euler characteristic zero.
It has signature zero as well, since \(y\mapsto-y\) defines an orientation reversing diffeomorphism on it.
The boundary components are copies of \(S^2\times S^1\), using the isotopy of a rotation to the identity for the half-turn boundaries.
We use the signature of the possibly degenerate intersection form of a compact piece modulo its radical.
It is zero on \(D^2\times S^2\).
For the Chen--Teo filling the form in the basis \(E,E+F\) of Section~\ref{sec:coregeometry} is \(\diag(-1,0)\).
Its signature in the complex orientation is \(-1\).
Changing the marking by reflection in \(X_1\) reverses the induced orientation.
Euler characteristic and Novikov additivity now give, for \(M=M_N\),
\begin{equation}\label{eq:topnumbers}
	\begin{aligned}
		\chi(M)&=2m+c_++c_-,& \sign(M)&=c_+-c_-,\\
		b_2^+(M)&=m-1+c_+,& b_2^-(M)&=m-1+c_- .
	\end{aligned}
\end{equation}
Indeed each boundary has Euler characteristic zero, and \(2b_2^\pm=\chi-2\pm\sign\) by simple connectivity.
The form is odd if a Chen--Teo space occurs, since its exceptional sphere still has self-intersection \(1\) or \(-1\) in \(M_N\).

When all the fillings are Kerr spaces, we determine the parity of the form by examining which spin structures on \(E_N\) extend over the fillings.
The oriented three-manifold \(B_N\) is spin and \(H^1(B_N;\Z/2)=0\), since \(d\) is odd.
Consequently inversion preserves the unique spin structure.
Its two lifts give two spin structures on the mapping torus and hence on \(E_N\).
They differ by the nonzero class pulled back from the base circle and exhaust the possibilities, as \(H^1(E_N;\Z/2)=\Z/2\).

At the north pole of a boundary sphere take \(y\) through half a period while rotating an oriented transverse frame through \(+\pi\).
This gives a closed frame, completed by the axial and circle vectors.
Its base loop generates the fundamental group of the boundary.
For either fixed exterior spin structure the sign of the lift of this frame is the same at all the levels.
Indeed, before the balls are deleted these loops of frames are homotopic by moving their base points along \(\zeta=0\).
The positive changes of lengths in the markings are homotopic to the identity.
We may use a common normal when comparing the frames on the two sides, as a fixed change of frame does not change the sign.

On the Kerr side the disk angle \(\chi\) runs through one full turn.
In the sphere factor the rotation at the pole is \(\pi+\Omega\ell_*/2\), or \(1/2+\Omega/\kappa\) turns (see Figure~\ref{fig:kerr-framings}(c)).
In the product framing along the disk each full rotation of an oriented two-plane contributes \(-1\) to the spin lift.
Thus the sign is \((-1)^{1+1} =+1\) for \(a=1/\sqrt3\) and \((-1)^{1+0}=-1\) for \(a=-1/\sqrt3\).
Each Kerr truncation is simply connected and spin.
The sign on the boundary generator distinguishes the two boundary spin structures, and changing the exterior lift changes every sign simultaneously.
It follows that \(M_N\) is spin exactly when all the parameters have the same sign.

By \eqref{eq:topnumbers}, \(b_2=2(m-1)+c_++c_->0\).
The classification of simply connected closed four-manifolds with an effective circle action gives a connected sum of copies of \(S^2\times S^2,\CP^2,\ocp\).
We use Fintushel \cite[Theorem~13.2]{Fintushel} and Pao \cite{Pao} together with the three-dimensional Poincar\'e theorem, as in Fine and Panov \cite[Theorem~2.1]{FP}.
An even form excludes all projective summands.
In the odd case any \(S^2\times S^2\) summand can be absorbed using
\[
	(S^2\times S^2)\#\ocp\cong\CP^2\#2\ocp
\]
or its orientation reverse.

For the displayed diffeomorphism, the two pencils of lines through two distinct points of \(\CP^2\) give a map from the two-point blow-up to \(\CP^1\times\CP^1\).
It contracts the proper transform of the line through the two points.
In homogeneous coordinates with the points \([1:0:0],[0:1:0]\), the map is \(([y:z],[x:z])\).
Its inverse \(([u:v],[w:l])\mapsto[vw:ul:vl]\) has just one simple base point \(v=l=0\).
The closure of the graph is therefore also the one-point blow-up of the product.
This proves the identity.

For simply connected oriented closed four-manifolds, being spin is equivalent to evenness by the Wu formula and reduction of integral degree-two classes modulo two.
The table gives the choices for Theorem~\ref{thm:main}.
The fillings may be placed in any order.
The identification of \(M_N\) uses only their numbers and orientations and, in the all-Kerr case, the signs of the rotation parameters.
\begin{center}
	\begin{tabular}{@{}lclcc@{}}
		\toprule
		Manifold & \(m\) & Kerr spaces & \(c_+\) & \(c_-\)\\
		\midrule
		\(\#_k(S^2\times S^2)\)& \(k+1\)& \(k+1\), all signs equal & \(0\)& \(0\)\\
		\(M_{p,p},\ p\geq1\)&\(p+1\)& \(p+1\), both signs present & \(0\)& \(0\)\\
		\(M_{p,q},\ p<q\leq 2p+1\)&\(p+1\)& \(2p+1-q\)& \(0\)& \(q-p\)\\
		\bottomrule
	\end{tabular}
\end{center}
For \(p<q\), setting \(c_+=0\) in \eqref{eq:topnumbers} gives \(p=m-1\) and \(c_-=q-p\).
This leaves \(p+1-(q-p)=2p+1-q\) levels for Kerr.
The lower endpoint \(p=0\) gives \(q=1\), hence a single Chen--Teo filling.
For \(p=q\geq1\), the two choices of parity are available since \(m=p+1\geq2\).
All these data are independent of \(N\).

For the volume formula write \(\omega=(\omega_1,\ldots,\omega_{p+1})\) for the ordered types \(\mathrm K,\mathrm C\), irrespective of the Kerr signs.

The same manifold can arise from different numbers of levels.
Indeed, in the odd case, put \(p=b_2^+\leq b_2^-=q\) and \(h=c_+\).
Solving \eqref{eq:topnumbers} and \(m=a_{\rm K}+c_++c_-\) gives
\begin{equation}\label{eq:alternative}
	c_+=h,\quad c_-=q-p+h,\quad
	a_{\rm K}=2p+1-q-3h,\quad m=p+1-h .
\end{equation}
Each integer \(0\leq h\leq\lfloor(2p+1-q)/3\rfloor\) occurs.
If there is no Chen--Teo filling we use both signs of the Kerr parameter.
In particular \(q=2p+1\) forces all the fillings to be Chen--Teo spaces with their complex orientation.
For \(M_{2,2}\), one may take either three Kerr spaces with both signs present or two Chen--Teo spaces with opposite orientations.
We compare the two sequences in Section~\ref{sec:actualvol}.

\subsection{The Einstein equation in the volume coordinate}\label{sec:average}
Fix the order of the \(m\) fillings.
In the volume coordinate the levels are determined by a partition of \([0,1]\).
We seek a partition for which all levels give the same total mass.

We seek a continuous metric \(g_0=dt^2+G(t)\) on the double cover before surgery.
Its restriction to each of the \(m+1\) open intervals is Einstein.
We require that the vectors \(v_-,v_+,\partial_y\), each of period one, be mutually orthogonal, of lengths \(l_1=l_-,l_2=l_+,l_3=\ell\), respectively.
Write
\[
	S=\frac12G^{-1}G'=\diag(S_1,S_2,S_3),\qquad
	S_j=(\log l_j)',\qquad \rho=\frac{l_-l_+\ell}{d},\qquad H=\tr S=\rho'/\rho .
\]
Here \(\rho\) is the volume of a principal torus on the cover, since the three indicated vectors generate a sublattice of index \(d\).
Let \([u]_i=u(t_i+)-u(t_i-)\).
Denote the mass and period of the \(i\)-th instanton by \(\mathfrak m_i=m_{*i}\) and \(\ell_{*i}\), and write \(\rho_i=\rho(t_i)\), \(\ell_i=\ell(t_i)\).
The mass \(\mathfrak m_i\) is a parameter of the complete metric.
The quantity \(m_i\) below measures the jump of \(\rho S\) after rescaling the instanton to fit the circle at \(t_i\).

Complete \(e_0=\partial_t\) by parallel unit vectors \(e_j\) tangent to the tori.
The connection in this frame is given by
\[
	\nabla_{e_j}e_0=S_je_j,\qquad \nabla_{e_j}e_k=-\delta_{jk}S_je_0
	\quad (1\leq j,k\leq3).
\]
Using \([e_0,e_j]=-S_je_j\), the sectional curvatures are \(K_{0j}=-S_j'-S_j^2\) and \(K_{jk}=-S_jS_k\) for \(j\ne k\) tangential.
The curvature operator is diagonal on the coordinate two-planes.
Consequently
\[
	\Ric_{jj}=-S_j'-HS_j,\qquad \Ric_{00}=-H'-|S|^2 .
\]
The tangential sum is \(-H'-H^2=9\) and the normal equation is \(-H'-|S|^2=3\).
Subtracting and using \(\rho'=\rho H\) yields
\begin{equation}\label{eq:ode}
	(\rho S)'=-3\rho I,\qquad H^2-|S|^2=-6 .
\end{equation}
Together these are equivalent to \(\Ric(g_0)=3g_0\) there.

The conditions at the levels are
\begin{equation}\label{eq:mass}
	[S]_i=-\mu_iD_3,\qquad m_i:=\rho_i\mu_i=r_i\ell_i^2,\qquad r_i=\frac{4\pi\mathfrak m_i}{\ell_{*i}} .
\end{equation}
Let us explain the dependence on \(\ell_i\) in this formula.
An instanton with period \(\ell_{*i}\) is rescaled by the length factor \(s_i=\ell_i/\ell_{*i}\).
Its leading coefficient in physical coordinates is then \(2\mathfrak m_i s_i\).
The transverse area of the torus on the cover is \(A_i=\rho_i/\ell_i\).
In \eqref{eq:greenmatch} the average of the Green function gives the slope \(4\pi\mathfrak m_i s_i/A_i\) in absolute value.
Hence
\[
	\mu_i=\frac{4\pi\mathfrak m_i s_i}{A_i}
	=\frac{4\pi\mathfrak m_i}{\ell_{*i}}\frac{\ell_i^2}{\rho_i}.
\]
This accounts for both powers of \(\ell_i\) in \(m_i\).
In particular, \eqref{eq:models} gives just two possible values of \(r_i\),
\begin{equation}\label{eq:weights}
	\KK=\frac{1}{2+\sqrt3}=2-\sqrt3,\qquad
	\CC=\frac{1}{\sqrt2\,c_{\rm C}}=\frac{2}{(1+\sqrt2)^2}=6-4\sqrt2 .
\end{equation}
Neither a change of the Kerr parameter from \(a\) to \(-a\) nor a reversal of orientation affects these numbers.

At \(0\) the function \(l_-\) must be smooth and odd with derivative \(2\pi\), while \(l_+,\ell\) are positive and even.
At \(L\) the analogous conditions hold in the variable \(L-t\), interchanging \(l_-\) and \(l_+\).
These are the polar smoothness conditions since the meridians have period one.
Indeed, in a unimodular basis completing either meridian the angular differential is changed by a constant multiple of the other circle differential, which preserves smoothness of the disk metric.

\begin{figure}[htbp]
\centering
\begin{tikzpicture}[ht diagram]
  \draw (0,2.15) -- (13.60,2.15);
  \foreach \x/\z in {0/{z_0=0},4.1/{z_1},10.1/{z_2},13.6/{z_3=1}}{
    \draw (\x,2.045) -- (\x,2.255);
    \node[below=3pt] at (\x,2.15) {$\z$};
  }
  \foreach \l/\r/\j in {0/4.1/1,4.1/10.1/2,10.1/13.6/3}{
    \draw[ht brace] (\l,2.39) -- node[above=4.7pt] {$a_{\j}$} (\r,2.39);
  }
  \foreach \x/\j in {2.05/1,7.1/2,11.85/3}{
    \node[ht point] at (\x,2.15) {};
    \node[below=2pt] at (\x,2.15) {$x_{\j}$};
    \draw[ht guide] (\x,1.60) -- (\x,-1.43);
  }
  \draw[ht fine,->] (-.20,0) -- (14.14,0) node[right] {$x$};
  \draw[ht fine,->] (0,-1.25) -- (0,1.35);
  \node[anchor=west] at (.12,1.13) {$z(x)-x$};
  \foreach \x in {4.1,10.1,13.6}{\draw[ht fine] (\x,-.067) -- (\x,.067);}
  \begin{scope}[yscale=.38]
    \draw[ht heavy] (0,0) -- (2.05,-2.05);
    \draw[ht heavy] (2.05,2.05) -- (7.1,-3);
    \draw[ht heavy] (7.1,3) -- (11.85,-1.75);
    \draw[ht heavy] (11.85,1.75) -- (13.6,0);
    \foreach \x/\a in {2.05/2.05,7.1/3,11.85/1.75}{
      \node[ht open] at (\x,\a) {};
      \node[ht open] at (\x,-\a) {};
    }
    \node[anchor=east] at (6.94,3) {$+a_2/2$};
    \node[anchor=west] at (7.26,-3) {$-a_2/2$};
  \end{scope}
  \draw[ht brace] (7.07,-1.46) -- node[below=5pt] {$z(x)=z_1$} (2.08,-1.46);
  \draw[ht brace] (11.82,-1.46) -- node[below=5pt] {$z(x)=z_2$} (7.13,-1.46);
\end{tikzpicture}
\caption{The jumps of \(z(x)-x\) at the midpoints \(x_i\).}
\label{fig:partition}
\end{figure}
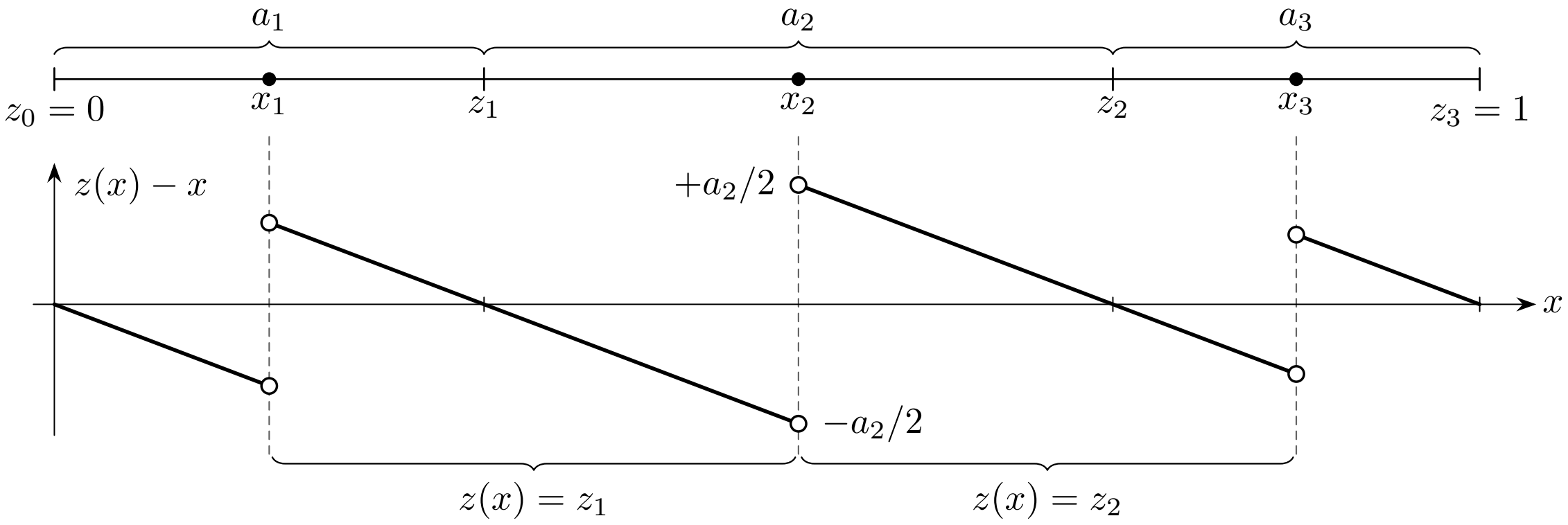

To relate the volume to the jumps, let \(\Mass=\sum_i m_i\) and \(W=3\int_0^L\rho\,dt\).
The two limits of \(\rho S\) are \(\diag(c_0,0,0)\) and \(\diag(0,-c_L,0)\).
Integration of \eqref{eq:ode} with the jumps in \eqref{eq:mass} gives
\[
	\diag(c_0,c_L,0)=WI+\Mass D_3=\diag(W+\Mass,W+\Mass,W-\Mass).
\]
The last entry gives \(W=\Mass\), and hence \(c_0=c_L=2\Mass\).
Put \(a_i=m_i/\Mass\), \(z_0=0\), \(z_i=\sum_{j\leq i}a_j\), so that \(z_m=1\).
Use the independent variable \(x(t)=3\Mass^{-1}\int_0^t\rho\,du\), and put \(x_i=x(t_i)\), \(x_0=0\), \(x_{m+1}=1\).
On \(x_i<x<x_{i+1}\) let \(z=z_i\).
Integrating from the left endpoint and then using the constraint we obtain
\begin{equation}\label{eq:diag}
	\frac{\rho S}{\Mass}=\diag(2-z-x,-z-x,z-x),\qquad
	\frac{3\rho^2}{\Mass^2}=\cD(x,z):=4x(1-x)+(z-x)^2 .
\end{equation}
In fact, on putting \(A=z+x\) and \(B=z-x\), the sum of the pairwise products is
\[
	(2-A)(-A)+(2-2A)B=(A-B)^2-2(A-B)-B^2=-\cD .
\]
Continuity of \(\rho\) gives \(a_i(z_i+z_{i-1}-2x_i)=0\).
Consequently
\begin{equation}\label{eq:mid}
	x_i=\frac12(z_{i-1}+z_i),\qquad S_3(t_i\pm)=\pm\mu_i/2 .
\end{equation}
Figure~\ref{fig:partition} shows the levels \(x_i\) and the division points \(z_i\) for \(m=3\).

Conversely, given any positive partition of unity \((a_1,\ldots,a_m)\), define the levels in the volume variable by \eqref{eq:mid} and integrate
\begin{equation}\label{eq:lengths}
	\frac{dt}{dx}=\frac1{\sqrt{3\cD}},\qquad
	\frac{d}{dx}(\log l_-,\log l_+,\log\ell)=\frac1{\cD}(2-z-x,-z-x,z-x).
\end{equation}
Near \(x=0\) we have \(\cD=x(4-3x)\) and \(t=\sqrt{x/3}(1+O(x))\), with an analytic factor in \(x\).
Indeed, with \(z=0\), the three logarithmic derivatives in \eqref{eq:lengths} are
\[
	\frac{2-x}{x(4-3x)}=\frac1{2x}+\frac1{2(4-3x)},\qquad
	-\frac1{4-3x},\qquad -\frac1{4-3x}.
\]
Thus \(l_-/\sqrt{x},l_+,\ell\) are positive analytic functions of \(x\) at zero.
Since \(x\) is analytic in \(t^2\) there, the required parity follows.
The condition \(l_-'(0)=2\pi\) amounts to \(\lim_{x\to0} l_-/\sqrt x=2\pi/\sqrt3\).
The same assertion holds at \(1\) on replacing \((x,z)\) by \((1-x,1-z)\) and interchanging the first two lengths.
Thus \(L\) is finite, and smoothness at the two ends fixes the integration constants in \(l_-\) and \(l_+\).

Write \(z(x)=z_i\) on \((x_i,x_{i+1})\) and put
\[
	\cD_0(x)=4x(1-x),\qquad
	\cD_a(x)=\cD_0(x)+(z(x)-x)^2 .
\]
At a level either choice of \(z\) gives the same value of \(\cD_a\).
For \(0<x<1\) define
\begin{equation}\label{eq:shape}
	u_a(x)=\frac{\sqrt{\cD_a(x)/3}}{l_-(x)l_+(x)},\qquad
	f(x,z)=\frac{z-x}{\cD(x,z)} .
\end{equation}
The polar conditions show that \(u_a\) extends continuously to both endpoints, with
\[
	u_a(0)=\frac1{\pi l_+(0)},\qquad
	u_a(1)=\frac1{\pi l_-(1)}.
\]
Indeed, at \(0\) we have \(\cD_a/x\to4\) and \(l_-/\sqrt x\to2\pi/\sqrt3\).
On each open interval, \(\cD_x=4-8x-2(z-x)\).
Subtracting the first two logarithmic derivatives in \eqref{eq:lengths} from \(\cD_x/(2\cD)\) gives
\begin{equation}\label{eq:logshape}
	\frac{d}{dx}\log u_a
	=\frac{2-z-3x-(2-z-x)-(-z-x)}{\cD}
	=f(x,z).
\end{equation}
Thus \(u_a\) already solves the equation for the third length, up to multiplication by a constant.

Put \(\Mass_0=d^2\Mass\).
Since \(\rho=l_-l_+\ell/d=\Mass\sqrt{\cD_a/3}\), we obtain
\begin{equation}\label{eq:scale}
	\ell=\frac{\Mass_0}{d}u_a,\qquad
	\Mass_0=\frac{a_i}{r_i u_a(x_i)^2},\quad 1\leq i\leq m .
\end{equation}
For the second equality we used \(a_i\Mass=r_i\ell_i^2\).
Multiplying by \(d^2\) and substituting for \(\ell_i\), we have \(a_i\Mass_0=r_i\Mass_0^2u_a(x_i)^2\).
All the factors are positive.

\subsection{The partition and its infinitesimal rigidity}\label{sec:masses}
By \eqref{eq:logshape}, equality of the expressions for \(\Mass_0\) at two consecutive levels is equivalent to
\begin{equation}\label{eq:system}
	\begin{aligned}
		\Phi_i(z)&=\log(r_i/r_{i+1}),\qquad 1\leq i<m,\\
		\Phi_i(z)&=\log(a_i/a_{i+1})+
		2\int_{x_i}^{x_{i+1}} f(x,z_i)\,dx ,
	\end{aligned}
\end{equation}
where \(a_i=z_i-z_{i-1}\) and \eqref{eq:mid} determines the endpoints.
For the lists \(\omega\) in the table above, \(m=p+1\).
We take \(r_i=\KK\) or \(\CC\) according as \(\omega_i=\mathrm K\) or \(\mathrm C\).
All choices of signs in the all-Kerr case give the same system.

Let \(\mathbf r=(r_1,\ldots,r_m)\) be any list of positive numbers.
On the open simplex \(a_i>0,\ \sum_i a_i=1\), consider the function
\begin{equation}\label{eq:functional}
	\Fpart(a)=\sum_{i=1}^m a_i\log\frac{a_i}{r_i}+\Jpart(a),\qquad
	\Jpart(a)=\int_0^1\log\frac{\cD_a(x)}{\cD_0(x)}\,dx .
\end{equation}
The midpoint condition \eqref{eq:mid} says that \(z(x)\) is a nearest division point to \(x\).
In particular \(|z(x)-x|\leq\min(x,1-x)\), and \(\cD_a/\cD_0\) tends to one at both ends.
The integrands on the two end intervals are independent of the partition.
Splitting at the moving levels thus gives a smooth function of the interior division points.

Take a straight line in the open simplex and denote differentiation along it by a dot.
Write \(v_i=\dot z_i\), \(w_i=\dot x_i=(v_{i-1}+v_i)/2\), so that \(v_0=v_m=0\) and \(\dot a_i=v_i-v_{i-1}\).
In differentiating \(\Jpart\), the two boundary terms at each \(x_i\) cancel by continuity.
By \eqref{eq:logshape} we have
\begin{equation}\label{eq:firstpart}
	\begin{aligned}
		\dot{\Jpart}
		&=2\sum_{i=1}^{m-1}v_i\int_{x_i}^{x_{i+1}} f(x,z_i)\,dx\\
		&=2\sum_{i=1}^{m-1}v_i\big(\log u_a(x_{i+1})-\log u_a(x_i)\big)
		=-2\sum_{i=1}^m\dot a_i\log u_a(x_i).
	\end{aligned}
\end{equation}
The last equality follows by summation by parts.
Since \(\sum_i\dot a_i=0\), the first variation of \(\Fpart\) is
\[
	\dot{\mathcal F}_{\mathbf r}=\sum_{i=1}^m\dot a_i\log\frac{a_i}{r_i u_a(x_i)^2}.
\]
Equivalently,
\begin{equation}\label{eq:gradientpart}
	\frac{\partial\Fpart}{\partial z_i}
	=\log\frac{a_i r_{i+1}}{a_{i+1}r_i}
	+2\int_{x_i}^{x_{i+1}} f(x,z_i)\,dx
	=\Phi_i(z)-\log\frac{r_i}{r_{i+1}} .
\end{equation}

The lower bound in the following lemma gives infinitesimal rigidity.
The upper bound will be used in Section~\ref{sec:additional} to estimate the volume.

\begin{lemma}\label{lem:diffeo}
	The map \(\Phi\) in \eqref{eq:system} is a diffeomorphism onto \(\R^{m-1}\).
	The solution is the unique minimum point of \(\Fpart\).
	For \(v_0=v_m=0\) we have
	\begin{equation}\label{eq:partitionbound}
		E\leq\ip{D\Phi(z)v}{v}\leq\frac32 E,\qquad
		E=\sum_{i=1}^m\frac{(v_i-v_{i-1})^2}{a_i}.
	\end{equation}
\end{lemma}

\begin{proof}
	For \(m=1\) the simplex consists of a single point.
	Let \(m\geq2\).
	The second derivative of \(\sum_i a_i\log(a_i/r_i)\) along the line is \(\sum_i\dot a_i^2/a_i=E\).
	By \eqref{eq:gradientpart} we have \(\ip{D\Phi(z)v}{v}=E+\ddot{\Jpart}\).
	We estimate the last term by splitting its integral in two ways.

	For the lower bound split at the division points \(z_i\).
	On \([z_{i-1},z_i]\) put \(x=(1-\lambda)z_{i-1}+\lambda z_i\).
	For fixed \(0<\lambda<1\) set \(h=\min(\lambda,1-\lambda)\), \(u=a_i\) and \(t=2\sqrt{x(1-x)}\).
	The distance from \(x\) to the nearest division point is \(hu\).
	Including the Jacobian, the integrand with respect to \(\lambda\) is
	\[
		u\log(1+h^2u^2/t^2)=t\phi(u/t),\qquad
		\phi(y)=y\log(1+h^2y^2).
	\]
	Two differentiations give
	\[
		\phi''(y)=\frac{2h^2y(3+h^2y^2)}{(1+h^2y^2)^2},
		\qquad
		\phi(y)-y\phi'(y)=-\frac{2h^2y^3}{1+h^2y^2}.
	\]
	Along the given line \(u,x\) are affine and \(t\) is concave.
	Writing \(y=u/t\), we have \(t\dot y=\dot u-y\dot t\) and hence
	\[
		\frac{d^2}{d\tau^2}\big(t\phi(u/t)\big)
		=\frac{\phi''(y)}{t}(\dot u-y\dot t)^2+
		\big(\phi(y)-y\phi'(y)\big)\ddot t\geq0,
	\]
	where \(\tau\) is the parameter along the line.
	Integrating in \(\lambda\) and summing preserves convexity.
	Hence \(\ddot{\Jpart}\geq0\).

	For the upper bound split instead at the levels \(x_i\).
	Put \(G_0(x)=x(1-x)\).
	In the first expression in \eqref{eq:firstpart}, differentiation of the integrand gives \(f_z=(4G_0-(z-x)^2)/\cD^2\).
	The contribution from the motion of \(x_i\) is
	\[
		2w_i\big(v_{i-1}f(x_i,z_{i-1})-v_i f(x_i,z_i)\big)
		=-2a_i w_i^2/\cD_a(x_i),
	\]
	since \(z_{i-1}-x_i=-a_i/2\) and \(z_i-x_i=a_i/2\).
	Consequently
	\[
		\ddot{\Jpart}
		=2\sum_{i=1}^{m-1}v_i^2\int_{x_i}^{x_{i+1}}
		\frac{4G_0(x)-(z_i-x)^2}{\cD_a(x)^2}\,dx
		-\sum_{i=1}^m\frac{2a_iw_i^2}{\cD_a(x_i)} .
	\]
	Apply the Schwarz inequality to the two sums \(v_i=\sum_{j\leq i}\dot a_j=-\sum_{j>i}\dot a_j\).
	For \(0<i<m\) this gives
	\[
		E\geq\frac{v_i^2}{z_i}+\frac{v_i^2}{1-z_i}
		=\frac{v_i^2}{G_0(z_i)} .
	\]
	Dropping the nonpositive boundary terms and using \(\cD_a\geq4G_0\), we obtain
	\[
		\ddot{\Jpart}\leq\frac E2
		\int_0^1\frac{G_0(z(x))}{G_0(x)}\,dx .
	\]
	To estimate the last integral, pair \(u=z_{i-1}+h\) with \(v=z_i-h\) for \(0<h<a_i/2\).
	The tangent lines to \(G_0\) at \(u,v\) give
	\[
		\frac{G_0(z_{i-1})}{G_0(u)}+\frac{G_0(z_i)}{G_0(v)}
		\leq 2+h\big((\log G_0)'(v)-(\log G_0)'(u)\big)\leq 2 ,
	\]
	as \(u<v\) and \(\log G_0\) is concave.
	Integration in \(h\) gives at most \(a_i\) on this interval.
	Summing in \(i\) bounds the integral by \(\sum_i a_i=1\).
	Thus \(\ddot{\Jpart}\leq E/2\), as required.

	It follows from \eqref{eq:partitionbound} that \(D\Phi\) is nonsingular.
	For distinct \(z,\widetilde z\), integrate the inequality along the segment joining them with \(v=z-\widetilde z\).
	This gives \(\ip{\Phi(z)-\Phi(\widetilde z)}{v}>0\), hence injectivity.
	Since \(0,1\) are division points, \(|z(x)-x|\leq\min(x,1-x)\) and
	\[
		|f(x,z(x))|\leq\frac1{4\max(x,1-x)}\leq\frac12 .
	\]
	Thus boundedness of \(\Phi\) bounds all adjacent ratios \(a_i/a_{i+1}\) from above and away from zero.
	Since \(\sum_i a_i=1\), the partitions stay in a compact subset of the open simplex.
	The image of \(\Phi\) is therefore closed as well as open.
	This proves surjectivity, and strict convexity together with \eqref{eq:gradientpart} proves the assertion about the minimum.
\end{proof}

Let \(a\) be this minimum point.
When \(m=1\) we simply take \(a_1=1\).
In either case \eqref{eq:scale} fixes \(\Mass_0\) and \(\ell\) uniquely.
For the reconstructed functions,
\[
	\rho=\Mass\sqrt{\cD/3},\qquad
	\frac{dx}{dt}=\sqrt{3\cD}=\frac{3\rho}{\Mass}.
\]
Multiplying the second equation of \eqref{eq:lengths} by \(\rho\,dx/dt=\Mass\cD\) gives the first equation of \eqref{eq:diag}.
The derivative of \(\rho S/\Mass\) with respect to \(x\) is \(-I\) on every interval.
Its jump at \(x_i\) is \(-a_i D_3\).
This recovers \eqref{eq:ode} and \eqref{eq:mass}.
The partition, the levels \(t_i\), the interval length \(L\) and the two functions \(l_\pm\) are independent of \(N\).
Since \(d^{-1}=s\), equations \eqref{eq:shape} and \eqref{eq:scale} give
\begin{equation}\label{eq:scaled}
	\ell=s k,\qquad \rho=s^2\wh\rho,\qquad \Mass=s^2\Mass_0,\qquad
	s_i:=\ell_i/\ell_{*i}=s\gamma_i ,
\end{equation}
where
\[
	k=\Mass_0 u_a,\qquad \wh\rho=\Mass_0\sqrt{\cD_a/3},\qquad
	\gamma_i=k(t_i)/\ell_{*i}.
\]
In particular \(k,\wh\rho,\Mass_0,\gamma_i\) are independent of \(N\).
We have \(k,\gamma_i,\Mass_0>0\), and \(\wh\rho>0\) in the interior.
We regard a function of \(x\) also as a function of \(t\) by composition with \(x(t)\).
The constants in all subsequent estimates may depend on the fixed ordered list of instantons.

The limiting equation in Section~\ref{sec:solve} allows the length of each interval to vary.
For the linearization we therefore fix the labels \(t_i\) and vary the lapse.

\begin{proposition}\label{prop:rigid}
	Keep the labels \(t_i\) fixed and consider a variation with lapse \(n_\eps=1+\eps U/2\) and lengths \(l_{j,\eps}=l_j(1+\eps P_j/2)\).
	Suppose \(U,P_j\) are continuous and piecewise smooth, with the variation smooth at the two singular orbits.
	If \eqref{eq:ode}, \eqref{eq:mass} and the endpoint conditions hold to first order in arclength \(dt_\eps=n_\eps dt\), with \(d,r_i\) fixed, then \(A(t)=\tfrac12\int_0^t U\,du\) satisfies
	\begin{equation}\label{eq:pureg}
		A(0)=A(t_i)=A(L)=0,\qquad U=2A',\qquad P_j=2AS_j .
	\end{equation}
	Thus on each interval the variation is \(\Lie_{A\partial_t}g_0\).
\end{proposition}

\begin{proof}
	Perform the preceding integrations modulo \(\eps^2\), with \(\mathfrak t_\eps(t)=t+\eps A(t)\) the arclength from the left endpoint.
	In the original parameter they read
	\[
		\partial_t(\rho_\eps S_\eps)=-3n_\eps\rho_\eps I,\qquad
		x_\eps(t)=\frac3{\Mass_\eps}\int_0^t n_\eps\rho_\eps\,du ,
	\]
	where \(\rho_\eps=d^{-1}\prod_j l_{j,\eps}\) and \(S_{j,\eps}=n_\eps^{-1}\partial_t\log l_{j,\eps}\).
	Thus the arclength changes of all the integration intervals are included in the integrands.
	The endpoint limits, the identity \(W_\eps=\Mass_\eps\) and \eqref{eq:diag} follow as before.
	Since every \(a_i\) is positive we may divide by \(a_{i,\eps}\), obtaining \eqref{eq:mid} to first order.

	In the interior we may pass to \(x_\eps\) as independent variable.
	Both endpoints of each integral in \eqref{eq:system} now have their varied values.
	It follows that \(D\Phi\,\dot z=0\).
	In particular, differentiating the integral from \(x_i\) to \(x_{i+1}\) gives
	\[
		f(x_{i+1},z_i)\dot x_{i+1}-f(x_i,z_i)\dot x_i
		+\dot z_i\int_{x_i}^{x_{i+1}} f_z(x,z_i)\,dx .
	\]
	These are exactly the endpoint and interior terms in the derivative of \eqref{eq:system}.
	By Lemma~\ref{lem:diffeo}, \(\dot z_i=\dot a_i=\dot x_i=0\).
	For a single level this follows from \(a_1=1\) and \(x_1=1/2\).
	At fixed \(x\) the right hand sides of \eqref{eq:lengths} and all the break points therefore have zero variation.
	The arclength integrals are regular in \(\sqrt{x}\) and \(\sqrt{1-x}\) at the two ends.
	The logarithmic equations are regular after subtraction of the polar terms.
	It follows first that \(\mathfrak t_\eps(x_\eps^{-1}(x))\) is stationary.
	Using \(\dot x_i=0\) we obtain \(A(t_i)=A(L)=0\).
	The prescribed leading coefficients of the two vanishing lengths next give stationarity of \(l_\pm\) at fixed \(x\).
	Equation \eqref{eq:shape} now gives stationarity of \(u_a\) on every interval and of its values at the levels.
	In fact at a level the two expressions for \(\cD_a(x_i)\) agree throughout the variation.
	By \eqref{eq:scale}, \(\dot{\Mass}_0=0\) and \(\ell\) is stationary at fixed \(x\).
	Returning to fixed \(t\) gives \(\dot l_j=A l_j'\), which proves \eqref{eq:pureg}.
	In particular no integrability of the infinitesimal variation has been assumed.
\end{proof}

A principal torus has volume \(\rho\) on the double cover.
Hence the quotient has volume
\begin{equation}\label{eq:Vzero}
	V_0=\frac12\int_0^L\rho\,dt=\frac{\Mass}{6}
	=\frac{C(\mathbf r)}{d^2},\qquad C(\mathbf r)=\frac{\Mass_0}{6}>0 .
\end{equation}
We estimate the change in \eqref{eq:Vzero} under surgery in Section~\ref{sec:nonlin} and compute \(C(\mathbf r)\) in Section~\ref{sec:actualvol}.

\section{The approximate Einstein metric}\label{sec:approx}

At each level the first derivative of \(g_0\) jumps.
In harmonic coordinates we replace the resulting absolute value by a periodic Green function.
Its average recovers both slopes, and its pole gives the leading term in \eqref{eq:end}.

Write \(\zeta=v_-u_1+v_+u_2\), \(u_3=sy\) on the covering space.
By \eqref{eq:scaled}, in the coordinates \((t,u_1,u_2,u_3)\) the metric
\[
	g_0=dt^2+l_-^2\,du_1^2+l_+^2\,du_2^2+k^2\,du_3^2
\]
is independent of \(N\).
Here \(\wh\rho=l_-l_+k\), and \(\Mass_0=\sum_i r_i k(t_i)^2\).
For relative variations of the components of this metric Proposition~\ref{prop:rigid} applies with lengths \(l_-,l_+,k\), density \(\wh\rho\) and \(d=1\).
The change of periods has no effect on the ordinary differential equations.

Introduce physical coordinates at the \(i\)-th level.
First choose \(\tau\) to be harmonic on both sides.
In fact for a function \(b(t)\) one has \(\Delta_{g_0} b=\rho^{-1}(\rho b')'\), so \(\rho\,\partial_t\tau\) must be constant.
We want \(\tau=0\) and \(\partial_t\tau=1\) at \(t_i\).
Normalizing the three tangential coordinates to have unit coordinate vectors there gives
\[
	\tau=\int_{t_i}^t\frac{\rho_i}{\rho(u)}\,du,\qquad
	Z=(l_-(t_i)u_1,l_+(t_i)u_2),\qquad y_i=\ell_i y .
\]
On either side \(\tau\) is harmonic, and \(dt/d\tau=\rho/\rho_i\) tends to one at the level.
The lattice of \(Z\) is
\begin{equation}\label{eq:lattice}
	\Lambda_{i,N}=r\,\diag(l_-(t_i),l_+(t_i))O_N^\top\Z^2,\qquad
	O_N=\frac1{\sqrt d}\begin{pmatrix}N&-1\\1&N\end{pmatrix}.
\end{equation}
Its area is \(A_i=s l_-(t_i)l_+(t_i)\), so \(\rho_i=A_i\ell_i\).
After division by \(r\) the lattice bases converge to a nonsingular basis.
In particular the length of a shortest vector and the diameter of the transverse torus are both comparable to \(r\).

The marking at the \(i\)-th orbit is
\begin{equation}\label{eq:mark}
	(\tau,Z)=s_i X,\qquad y_i=s_iY .
\end{equation}
We use the marked components also when \(X_1\) is reflected.
The identification on the end is precisely the involution \(\iota\).
The circle field with a common normalization on the whole manifold is \(K_N=s^{-1}\partial_y\).
It equals \(\partial_{u_3}\) in the exterior and \(k(t_i)\partial_{y_i}\) in these coordinates.

The change from \(t\) to \(\tau\) is in general only \(C^1\) across the level.
We take \(\tau\) as the smooth coordinate on a full collar and use \(t\) on its two sides, with overlaps away from the level.
This gives the same equivariant diffeomorphism type.
Indeed, smooth the positive derivative of \(t(\tau)\) near zero and correct its integral separately on each side by a small smooth function supported away from zero.
The primitive with value \(t_i\) at zero is then a smooth increasing function agreeing with \(t(\tau)\) at the ends of the collar.
All the interpolations below are made in the \(\tau\) coordinate.

We first isolate the term in \(g_0\) responsible for the jump at \(\tau=0\).
A bar denotes the mean of the two one-sided values.
Since \(g_{0,\tau\tau}=(\rho/\rho_i)^2\), the Taylor expansions from the two sides give
\begin{equation}\label{eq:outer}
	g_0=\delta+\tau M_i-\mu_i|\tau|D+O(\tau^2),\qquad
	M_i=2\diag(\overline H_i,\overline S_{1i},\overline S_{2i},\overline S_{3i}).
\end{equation}
Indeed the four one-sided derivatives are \(2H,2S_1,2S_2,2S_3\) at \(t_i\).
The first comes from differentiating \((\rho/\rho_i)^2\) and using \(dt/d\tau=1\) there.
As \([H]_i=-\mu_i\), \eqref{eq:mass} gives
\[
	[\partial_\tau g_0]_i=-2\mu_i D .
\]
A continuous function with one-sided slopes \(a_-,a_+\) has linear part \(\tfrac12(a_++a_-)\tau+\tfrac12(a_+-a_-)|\tau|\).
Applied to each component this proves \eqref{eq:outer}.
Finally \(2(M_i)_{00}=\tr M_i\) by the definition of \(H\), and \(\overline S_{3i}=0\) by \eqref{eq:mid}.

Consider the cylinder \(\R_\tau\times(\R^2/\Lambda_{i,N})\) and normalize its Green function by \(\Delta_0\mathcal G_i=-4\pi\delta_0\).
For a dual vector \(\xi\) pairing integrally with the lattice the required Fourier coefficient \(u_\xi\) satisfies
\[
	u_\xi''-4\pi^2|\xi|^2u_\xi=-\frac{4\pi}{A_i}\delta_0.
\]
Choose the even solution decaying at both ends for \(\xi\ne0\), and the even solution vanishing at zero for \(\xi=0\).
The derivative jump \(-4\pi/A_i\) fixes the coefficients and gives
\[
	\mathcal G_i(\tau,Z)=-\frac{2\pi}{A_i}|\tau|
	+\frac1{A_i}\sum_{0\ne\xi\in\Lambda_{i,N}^*}
	\frac{\exp(-2\pi|\xi|\,|\tau|+2\pi\ii\,\xi\cdot Z)}{|\xi|},
	\qquad F_i=2\mathfrak m_i s_i\mathcal G_i .
\]
The series is understood in distributions on the central torus and converges smoothly away from it.
Elliptic regularity gives smoothness everywhere off the pole.
Let \(\varrho\) be the distance from \((\tau,Z)\) to the pole, using the nearest lift.
Since \(\mathcal G_i-1/\varrho\) is smooth and harmonic near the pole, \eqref{eq:mass} gives
\begin{equation}\label{eq:greenmatch}
	(F_i)_0=-\frac{4\pi\mathfrak m_i s_i}{A_i}|\tau|=-\mu_i|\tau|,\qquad
	F_i=\frac{2\mathfrak m_i s_i}{\varrho}+O(r)\quad(\varrho\leq c r).
\end{equation}
Here the subscript \(0\) denotes the average on the transverse torus on the double cover.
In particular there is one pole and no multiplicity factor.
Indeed,
\[
	\frac{4\pi\mathfrak m_i s_i}{A_i}
	=\frac{4\pi\mathfrak m_i}{\ell_{*i}}\frac{\ell_i^2}{A_i\ell_i}
	=\frac{r_i\ell_i^2}{\rho_i}=\mu_i .
\]

For uniformity of the error, rescale the lattice by \(r^{-1}\) and the Green function by \(r\).
Subtract a cutoff of the Euclidean fundamental solution in a fixed embedded ball.
On a cylinder of fixed length the difference satisfies a Poisson equation with uniformly bounded right hand side in every \(C^j\) norm.
Its boundary values are bounded by the Fourier series.
Comparison with quadratic functions of the axial variable, followed by interior estimates, bounds all derivatives on a smaller cylinder.
Since \(s_i/r=O(r)\), the error in \eqref{eq:greenmatch} can thus be differentiated in units of \(r\).
For \(|\tau|\geq r\), write the dual vectors as \(r^{-1}B n\) with \(|Bn|\asymp|n|\) by \eqref{eq:lattice}.
The derivatives of order \(j\) of the nonconstant part of \(F_i\) in these units are bounded by
\[
	C_jr\sum_{n\in\Z^2\setminus\{0\}} |n|^{j-1}e^{-c|n||\tau|/r}
	\leq C'_jr e^{-c'|\tau|/r}.
\]

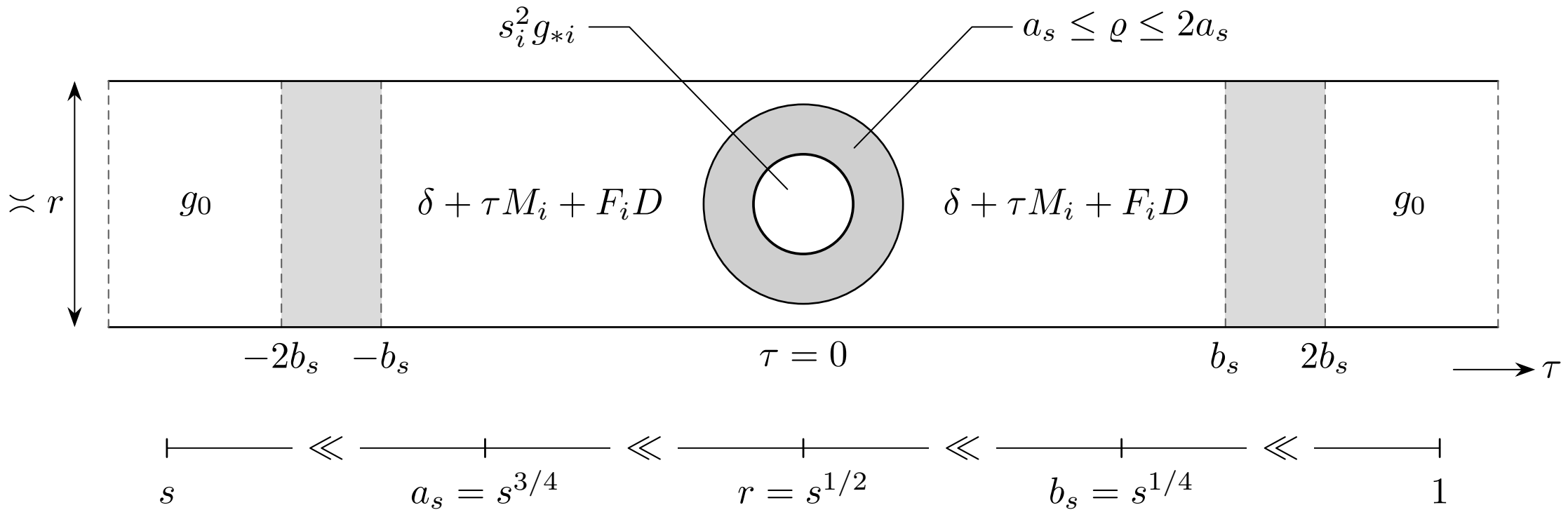
\begin{figure}[htbp]
\centering
\begin{tikzpicture}[ht diagram]
  \begin{scope}[shift={(7.0,0)}]
    \foreach \x in {-4.92,3.98}{
      \fill[black!14] (\x,-1.16) rectangle ++(.94,2.32);
    }
    \foreach \x in {-4.92,-3.98,3.98,4.92}{
      \draw[ht guide] (\x,-1.16) -- (\x,1.16);
    }
    \foreach \x/\lab in {-4.92/{-2b_s},-3.98/{-b_s},3.98/{b_s},4.92/{2b_s}}{
      \node[below=2.2pt] at (\x,-1.16) {$\lab$};
    }
    \draw (-6.55,1.16) -- (6.55,1.16);
    \draw (-6.55,-1.16) -- (6.55,-1.16);
    \foreach \x in {-6.55,6.55}{
      \draw[ht guide] (\x,1.16) -- (\x,-1.16);
    }
    \draw[ht fine,<->] (-6.87,-1.16) -- node[left=1pt] {$\asymp r$} (-6.87,1.16);
    \node at (-5.72,0) {$g_0$};
    \node at (5.72,0) {$g_0$};
    \node at (-2.48,0) {$\delta+\tau M_i+F_iD$};
    \node at (2.48,0) {$\delta+\tau M_i+F_iD$};
    \filldraw[fill=black!19,draw=black,line width=.5pt] (0,0) circle[radius=.94];
    \filldraw[fill=white,draw=black,line width=.7pt] (0,0) circle[radius=.47];
    \draw[ht fine] (-.15,.14) -- (-1.64,1.67) -- (-2.02,1.67)
      node[left=1.5pt] {$s_i^2g_{*i}$};
    \draw[ht fine] (.48,.53) -- (1.59,1.67) -- (1.97,1.67)
      node[right=1pt] {$a_s\leq\varrho\leq2a_s$};
    \node[below=2.2pt] at (0,-1.16) {$\tau=0$};
    \draw[->,ht fine] (6.13,-1.56) -- (6.90,-1.56) node[right] {$\tau$};
  \end{scope}
  \draw[ht fine] (1,-2.30) -- (13,-2.30);
  \foreach \x/\lab in {1/{s},4/{a_s=s^{3/4}},7/{r=s^{1/2}},10/{b_s=s^{1/4}},13/{1}}{
    \draw (\x,-2.215) -- (\x,-2.385);
    \node[anchor=base] at (\x,-2.82) {$\lab$};
  }
  \node[fill=white,inner xsep=4pt] at (5.50,-2.30) {$\ll$};
  \node[fill=white,inner xsep=4pt] at (8.50,-2.30) {$\ll$};
  \node[fill=white,inner xsep=4pt] at (2.50,-2.30) {$\ll$};
  \node[fill=white,inner xsep=4pt] at (11.50,-2.30) {$\ll$};
\end{tikzpicture}
\caption{Radial and axial cutoffs on the double cover.}
\label{fig:gluing}
\end{figure}

We now join the two metrics.
On the collar put \(k_0=\tau M_i+F_iD\).
For the interpolation take \(b_s=s^{1/4}\) and \(a_s=s^{3/4}\).
The choice can be read from the two remainders.
At the inner cutoff we want \((s/a_s)^2=r\), the size of the regular part in \eqref{eq:greenmatch}.
At the outer cutoff we want \(b_s^2=r\), the size of the quadratic Taylor remainder there.
Thus the two differences of metrics have the same order.
Remove the tube \(\varrho<a_s\) and make the identification \eqref{eq:mark} at each level.
Define \(\bg\) by
\[
	\bg=\begin{cases}
		s_i^2g_{*i} &\text{on the filling up to }\varrho=a_s,\\
		\delta+k_0 &\text{for }\varrho\geq2a_s,\ |\tau|\leq b_s,\\
		g_0 &\text{outside the collars }|\tau|<2b_s .
	\end{cases}
\]
On the two intervening regions use convex combinations with fixed smooth cutoffs in \(\varrho/a_s\) and \(|\tau|/b_s\), respectively, constant near the ends.
Since \(s\ll a_s\ll r\ll b_s\ll1\) and the levels have fixed positive separation, the small tubes are embedded and the collars are disjoint.
Figure~\ref{fig:gluing} shows the inner annulus and the two outer strips.
All the metrics agree with the half-turn identification and \(|k_0|\leq C b_s\) where it is used.
We obtain a smooth circle-invariant metric on \(M_N\).

To estimate \(\Ric(\bg)-3\bg\) we first verify the cancellation of the linear terms on the middle region.

For a symmetric two-tensor \(h\) and a one-form \(\beta\), put \(B_g h=-\divg_g h+\frac12d\tr_g h\) and \(\delta_g^*\beta=\frac12\Lie_{\beta^{\sharp_g}}g\).
With the conventions of Section~\ref{sec:models},
\begin{equation}\label{eq:linop}
	2\big(\Ric'_g(h)+\delta_g^*B_g h\big)
	=\nabla^*\nabla h+\Ric_g\circ h+h\circ\Ric_g-2\Rmact_g h,
\end{equation}
where \(\circ\) denotes contraction of one pair of indices with \(g^{-1}\).
Indeed, \(2(\Gamma^k_{ij})'=\nabla_i h_j{}^k+\nabla_j h_i{}^k-\nabla^k h_{ij}\).
In a normal frame the two contractions in \(\Ric'_{ij}=\nabla_k(\Gamma^k_{ij})'-\nabla_j(\Gamma^k_{ik})'\) give
\[
	2\Ric'_{ij}=(\nabla^*\nabla h)_{ij}
	+\nabla^k\nabla_i h_{jk}+\nabla^k\nabla_j h_{ik}-\nabla_j\nabla_i\tr h .
\]
Adding \(2\delta_g^*B_g h\) cancels the Hessian and leaves two commutators.
For example,
\[
	\nabla^k\nabla_i h_{jk}-\nabla_i\nabla^k h_{jk}
	=\Ric_i{}^a h_{aj}-\sum_{a,k}R_{ik\,ja}h_{ka}.
\]
Interchanging \(i,j\) gives the other term in \eqref{eq:linop}.
For a one-form the same contraction is \(\nabla^k\nabla_i\beta_k-\nabla_i\nabla^k\beta_k=\Ric_i{}^a\beta_a\).
It follows that \(2B_g\delta_g^*\beta=\nabla^*\nabla\beta-\Ric_g^\sharp\beta\).
We denote the last operator by \(\cJ_g\).
For \(E(g)=\Ric_g-3g\), write \(\lin_g=E'_g+\delta_g^*B_g\).
If \(\Ric(g)=3g\), the two Ricci terms in \eqref{eq:linop} cancel the variation of \(-6g\), giving
\[
	2\lin_g h=\nabla^*\nabla h-2\Rmact_g h .
\]
For a Ricci-flat metric we use the same right hand side as the gauged linearization of \(2\Ric\).
A colon denotes the Euclidean inner product of matrices.
Repeated coordinate indices are summed in tensor contractions.
Write \(\cH_g h=h-\tfrac12(\tr_g h)g\), so that \(B_g=-\divg_g\cH_g\) and \(B_g E(g)=0\).

The two terms of \(k_0\) satisfy the flat Bianchi condition.
Indeed \(B_\delta(\tau M_i)=(\tfrac12\tr M_i-(M_i)_{00})\,d\tau=0\).
As the last derivative of \(F_i\) is zero and \(\tr D=2\), we have
\[
	\divg_0(F_iD)=D\nabla F_i=\nabla F_i,\qquad
	\frac12d\tr(F_iD)=dF_i .
\]
Both terms are harmonic away from the pole.
Thus \eqref{eq:linop} gives
\begin{equation}\label{eq:cancel}
	B_\delta k_0=0,\qquad \Delta_0 k_0=0,\qquad \Ric'_\delta(k_0)=0 .
\end{equation}

The error will be measured on the scale of the distance from the orbit, down to the scale of the filling.
Fix \(0<\theta<1/5\) and set \(\sigma=1-\theta\), \(\beta=1+\theta\).
On the collars put
\[
	R=(s^2+\varrho^2)^{1/2},\qquad w=(R+s/R)^{-1}.
\]
On compact subsets of the unscaled fillings take \(R\asymp s\), and away from the collars in the fixed exterior take \(R\asymp1\).
Here \(\asymp\) denotes comparison in both directions by constants independent of \(N\).
We use these functions only pointwise.
The weight \(w\) is largest at \(R=r\), where \(R\) and \(s/R\) are equal.
For reference the orders at the five relevant scales are as follows.
\[
	\begin{array}{lccccc}
		\toprule
		&\text{Filling}&\text{Inner cutoff}&\text{Torus}&\text{Outer cutoff}&\text{Exterior}\\
		\midrule
		R &s&a_s&r&b_s&1\\
		R\ \text{in powers of }b_s &b_s^4&b_s^3&b_s^2&b_s&1\\
		w^{-1}=R+s/R &1&b_s&b_s^2&b_s&1\\
		\bottomrule
	\end{array}
\]
A derivative on a ball of radius \(R\) costs \(R^{-1}\).
On a neck the metric differs from the Euclidean metric by \(O(w^{-1})\).

For a fixed large \(Q_0\) and small \(t_0>0\), let
\[
	\neck_i=\{\varrho\geq Q_0s_i,\ |\tau|\leq t_0\},\qquad
	\neck'_i=\{\varrho\geq Q_0s_i/2,\ |\tau|\leq 2t_0\}.
\]
We choose \(Q_0\) large and \(t_0\) small.
Even after three further enlargements the collars must remain disjoint, stay in the end charts and miss the supports of the sources chosen below.
When working near one level we omit the subscript on \(\neck_i\).

Three kinds of chart will be used.
At a point \(p\) use lengths in units of \(R(p)\) and concentric coordinate balls of two small fixed radii in these units.
On \(\neck'\) undo the half-turn and unwrap the three periods.
The larger ball can be chosen to miss all lifted poles, since \(\varrho\asymp R\) there.
These charts need only be local diffeomorphisms onto their images.
Use fixed charts in the compact part of the filling at scale \(s_i\).
In the regular exterior unwrap the three periods.
At the core circle of a solid torus unwrap the transverse translations, including the rotation accompanying a period, and keep the entire smooth meridian disk.
The two weights stay comparable to their central values on the larger balls.
These choices separate the length of an orbit from the scale on which the coefficients vary.
In particular a ball of radius comparable to \(R\) on a cover can project many times around the short circle.

Fix \(0<\gamma<1\).
For a tensor \(A\) with \(i\) upper and \(j\) lower indices, multiply its pullback by \(R(p)^{i-j}\).
Denote the \(C^{l,\gamma}\) norm of this tensor on the smaller ball by \(|A|_{l,\gamma;p}\).
In particular a metric is divided by \(R(p)^2\).
Write \(A=O_{l,R}(B)\) for \(|A|_{l,\gamma;p}\leq C_l B(p)\).
We apply the same estimates on slightly larger balls by decreasing the two radii once.
Indeed, a fixed number of smaller balls on the same cover suffices to cover a larger ball.
The comparability of the weights and the uniform bounds on the coordinate changes give the assertion.

The choice of cutoffs gives the following comparison of the three metrics on \(\neck'\).
For every fixed \(l\),
\begin{equation}\label{eq:precision}
	k_0=O_{l,R}(w^{-1}),\qquad \bg=\delta+k_0+O_{l,R}(w^{-2}).
\end{equation}
We check the estimate in order of increasing distance from the filling.

Near the inner cutoff, where \(\varrho\leq2a_s\) on the neck, we have \(\varrho\asymp R\).
By \eqref{eq:end}, \eqref{eq:mark} and \eqref{eq:greenmatch} the two expressions being compared are
\[
	\begin{aligned}
		s_i^2g_{*i}&=\delta+\frac{2\mathfrak m_i s_i}{\varrho}D+O_{l,R}((s/R)^2),\\
		\delta+k_0&=\delta+\frac{2\mathfrak m_i s_i}{\varrho}D+\tau M_i+O_{l,R}(r).
	\end{aligned}
\]
The first line is in physical coordinates, so the factor \(s_i^2\) cancels the two inverse factors of \(s_i\) from the differentials.
The regular part in the second line is bounded in units of \(r\), hence also in units of \(R\leq Cr\).
Here \(|\tau|\leq R\), \(R\leq C a_s\leq C r\), and \(r=(s/a_s)^2\leq C(s/R)^2\).
Thus the difference is \(O_{l,R}((s/R)^2)\), as required.

For \(2a_s\leq\varrho\leq c r\) the middle metric is used and \eqref{eq:greenmatch} bounds \(k_0\) in units of \(R\) by \(C_l(R+s/R+r)\).
This is bounded by \(C_l'w^{-1}\), since \(R+s/R\geq2r\).
For \(\varrho\asymp r\), the coordinates divided by \(r\) range over a compact part of a punctured cylinder, and the same bound follows from the rescaled Green function.

When \(\varrho\gg r\), the transverse diameter is \(O(r)\), and hence \(|\tau|\asymp R\).
Changing the derivative scale in the Fourier estimate from \(r\) to \(R\) costs a polynomial in \(R/r\), absorbed by decreasing the constant in the exponential.
Thus
\[
	k_0=\tau M_i-\mu_i|\tau|D+O_{l,R}(r e^{-cR/r}).
\]
At and beyond \(|\tau|=b_s\), \(R/r\geq b_s^{-1}\).
The exponential term is then smaller than any power of \(s\).
The difference from \(g_0\) is \(O_{l,R}(R^2)\) by \eqref{eq:outer}.
Both cutoffs have bounded derivatives in the relevant scaled coordinates, so convex interpolation preserves the estimates.
This proves \eqref{eq:precision}.
Together with the fixed charts these estimates bound \(\bg\) and \(\bg^{-1}\) uniformly in scaled coordinates.
In particular the interior Schauder estimates for \(\lin_{\bg}\) and \(\cJ_{\bg}\) are uniform.

We can now estimate the error in the Einstein equation.
Let \(\bn=\nabla^{\bg}\).
A constant matrix on the middle region should remain bounded in the norm of the correction, even when the weight is large.
We therefore put the weight only on the derivatives of the unknown.
The right hand side will have a slightly stronger weight, needed when we integrate the equation through the middle.
For invariant symmetric two-tensors put
\begin{equation}\label{eq:norm}
	\begin{aligned}
		\|v\|_{\cX}&=\|v\|_\infty+
		\sup_p w^\sigma\big(R|\bn v|_{0,\gamma;p}
		+R^2|\bn^2v|_{0,\gamma;p}\big),\\
		\|F\|_{\cY}&=\sup_p R^2w^\beta|F|_{0,\gamma;p}.
	\end{aligned}
\end{equation}
Invariance here and in the equation to be solved is only under \(K_N\).
The weights outside the local norms are evaluated at \(p\), and \(\|\cdot\|_\infty\) is taken with respect to \(\bg\).
For each \(N\) these are equivalent to the usual \(C^{2,\gamma}\) and \(C^{0,\gamma}\) norms on the invariant subspaces, which we denote by \(\cX,\cY\).

\begin{lemma}\label{lem:defect}
	The metric \(\bg\) satisfies
	\[
		\|E(\bg)\|_{\cY}\leq C b_s^{1-\theta}.
	\]
	On \(\neck'\) one also has \(E(\bg)=O_{0,R}(R^{-2}w^{-2})\).
\end{lemma}

\begin{proof}
	In a chart of size \(R\), dividing the metric by \(R^2\) leaves its covariant Ricci tensor unchanged and replaces the Einstein constant by \(3R^2\).
	Thus the unweighted quantity to estimate in that chart is \(R^2|E(\bg)|_{0,\gamma;p}\).

	On \(\neck'\), write \(\bg=\delta+k_0+k_1\) as in \eqref{eq:precision}.
	The term \(\Ric'_\delta(k_0)\) vanishes by \eqref{eq:cancel}.
	In the scaled chart the term linear in \(k_1\) is \(O(w^{-2})\), and the quadratic terms are bounded by \(C(|k_0|_{2,\gamma;p}+|k_1|_{2,\gamma;p})^2=O(w^{-2})\).
	Also \(R^2\leq w^{-2}\).
	This proves the estimate on \(\neck'\), including both cutoffs.

	For the weighted bound there are three regions.
	In the exact exterior the defect vanishes.
	On an exact filling it is \(-3\bg\), so \(R\leq Cb_s^3\) and \(w\leq R/s\leq Cb_s^{-1}\) give
	\[
		R^2w^\beta|E(\bg)|_{0,\gamma;p}\leq C b_s^{6-\beta}.
	\]
	Between the two cutoffs, including their fixed enlargements, \(w^{-1}\leq Cb_s\).
	The bound just proved gives \(Cw^{\beta-2}\leq C'b_s^{2-\beta}\) there.
	This is the asserted estimate since \(2-\beta=1-\theta\).
\end{proof}

For later use write \(\Omega_i(Q,b)=\{|\tau|<b,\ \varrho>Qs_i\}\), with fixed \(Q\geq Q_0\), \(0<b<t_0\).
On the double cover or its quotient and for any volume density comparable with the flat one,
\begin{equation}\label{eq:dyadic}
	s^{-2}\Vol\big(\Omega_i(Q,b)\cap\{T\leq R<2T\}\big)
	\leq C\min(T^3/s,T)\leq C'T^2w(T).
\end{equation}
Indeed on such an annulus the short circle has length of order \(s\).
The transverse part is covered by a three-ball of radius \(2T\) and is also contained in a slab of thickness \(4T\) with transverse torus of area \(A_i\asymp s\).
The two bounds for the volume are therefore \(CsT^3\) and \(Cs^2T\).
After division by \(s^2\) the smaller bound is of order \(T^2w(T)\), since
\[
	T^2w(T)=\frac{T^3}{s+T^2}\asymp
	\begin{cases}
		T^3/s & (T\leq r),\\
		T & (T\geq r).
	\end{cases}
\]

Consequently, for \(\lambda>1\),
\begin{equation}\label{eq:sum}
	s^{-2}\int_{\Omega_i(Q,b)}R^{-2}w^{-\lambda}\,dV
	\leq C_\lambda\big(Q^{1-\lambda}+b^{\lambda-1}\big).
\end{equation}
In fact the contribution of \(T\leq R<2T\) on the left is at most
\[
	C\,T^{-2}w(T)^{-\lambda} T^2w(T)\leq C'
	\begin{cases}
		(s/T)^{\lambda-1} & (T\leq r),\\
		T^{\lambda-1} & (T\geq r).
	\end{cases}
\]
In the first range sum over \(T\) doubling from \(T\asymp Qs\).
In the second sum over \(T\) halving from \(T\asymp b\), since \(R\leq C(b+r)\) and \(r<b\) for large \(N\).
Both series have ratio \(2^{1-\lambda}<1\).
Their respective first terms give the two terms on the right of \eqref{eq:sum}.
The same estimate holds with \(s^{-2}\) replaced by \(\rho_i^{-1}\), since \(\rho_i/s^2\) is fixed.

\section{Infinitesimal rigidity of the fillings}\label{sec:rigidity}

On a fixed truncation of the \(i\)-th instanton the approximate metric is \(s_i^2g_*\).
Since \(\Ric(g_*)=0\), \eqref{eq:linop} gives
\begin{equation}\label{eq:scalelin}
	2\lin_{s_i^2g_*}(s_i^2h)
	=(\nabla^*\nabla-2\Rmact)_{g_*}h-6s_i^2h .
\end{equation}
Constant rescaling preserves the connection.
Both the contraction in the rough Laplacian and the curvature endomorphism contribute a factor \(s_i^{-2}\).
As \(s_i\to0\), the last term in \eqref{eq:scalelin} disappears.

The half-turn fixes just one translation direction in \(\R^3\).
We show that this translation generates the decaying invariant kernel of the limiting operator.
For related rigidity and stability results, see \cite{Nilsson,AAD,BGL,AA}.

\begin{proposition}\label{prop:kernel}
	On either filling \((X_*,g_*)\) there is a smooth \(K\)-invariant harmonic function \(U_{\rm ax}\) such that, with \(e_0=\partial_{X_0}\),
	\begin{equation}\label{eq:translations}
		\begin{aligned}
			U_{\rm ax}&=X_0+O_\infty(q^{-1}),&
			W_{\rm ax}&=\nabla^{g_*}U_{\rm ax}=e_0+O_\infty(q^{-1}),\\
			h_{\rm ax}&=\Lie_{W_{\rm ax}}g_*=2\Hess_{g_*}U_{\rm ax},&
			h_{\rm ax}&=O_\infty(q^{-2}).
		\end{aligned}
	\end{equation}
	Let \(1<\alpha<2\).
	The space of \(K\)-invariant symmetric two-tensors satisfying
	\begin{equation}\label{eq:kernel}
		(\nabla^*\nabla-2\Rmact)h=0,\qquad B_{g_*}h=0,\qquad h=O_\infty(q^{-\alpha})
	\end{equation}
	is one-dimensional and is spanned by \(h_{\rm ax}\).
\end{proposition}

We construct the generator in the coordinates of Section~\ref{sec:models}, writing \(m=m_*\) for the mass.

For the Kerr metric \eqref{eq:kerr} put \(q=R-1\), \(n_0=X_0/q=\cos\vartheta\) and \(U_{\rm ax}=(R-1)n_0\).
This is smooth across the bolt, since \(R-1=c\cosh u_0\) and \(n_0\) is independent of the two angles.
The determinant of the angular block is \(\Delta_R\sin^2\vartheta\), since the two linear forms in \eqref{eq:kerr} have determinant \(\Sigma\).
Thus the volume density is \(\Sigma\sin\vartheta\).
Using \(g^{RR}=\Delta_R/\Sigma\), \(g^{\vartheta\vartheta}=1/\Sigma\) and \(\Delta_{S^2}n_0=-2n_0\), we find
\[
	\begin{aligned}
		\Sigma\Delta_{\gK} U_{\rm ax}
		&=\partial_R(\Delta_R\partial_R U_{\rm ax})
		+\frac{1}{\sin\vartheta}\partial_\vartheta(\sin\vartheta\,\partial_\vartheta U_{\rm ax})\\
		&=\Delta_R'n_0+(R-1)\Delta_{S^2}n_0=0.
	\end{aligned}
\]
On the end \(U_{\rm ax}=X_0\).
At the poles of the bolt its tangential derivative vanishes, as do its two normal derivatives by evenness in \(u_0\).
Thus the gradient vanishes there and has length tending to one at infinity.
In particular, its Hessian is nonzero somewhere.

For Chen--Teo recall that \(S=u+v\), \(P=u(1-u^2)\) and \(R_v=v(1-v^2)\).
Put
\[
	U_{\rm ax}=b_{\rm ax}=\frac{(u-v)(1+uv)}{(u+v)^2}.
\]
The formulas for the squared moduli give smoothness across the axes.
For \(b_{\rm ax}\) the divergence equation in \eqref{eq:lapct} admits the stream function \(PR_v/S^4\).
By skew symmetry in \(u,v\) it suffices to compute one derivative.
The quotient rule gives
\[
	\begin{aligned}
		S^3\partial_u b_{\rm ax}
		&= S(1+uv)+(u-v)(Sv-2-2uv)\\
		&= -u+3v+3uv^2-v^3=4R_v-SR_v'.
	\end{aligned}
\]
Here \(Sv-2-2uv=-2-v(u-v)\).
Multiplying by \(P/S^5\) and interchanging \(u,v\) gives
\[
	\frac{P}{S^2}\partial_u b_{\rm ax}=-\partial_v\left(\frac{PR_v}{S^4}\right),\qquad
	\frac{R_v}{S^2}\partial_v b_{\rm ax}=\partial_u\left(\frac{PR_v}{S^4}\right).
\]
The two terms in \eqref{eq:lapct} therefore cancel by equality of mixed derivatives.
In the marking at infinity,
\[
	b_{\rm ax}=q\cos\theta\,(1+uv)
	=X_0+\frac{\cos\theta\sin^2\theta}{4q}.
\]
This gives \(b_{\rm ax}=X_0+O_\infty(q^{-1})\) even at the poles.
The gradient vanishes at \((u,v)=(1,1)\), since \(u,v\) there are smooth functions of squared moduli.
Its length tends to one at infinity.
It cannot be parallel.
Thus \(h_{\rm ax}\ne0\), and \eqref{eq:cttau} gives \(\tc^*h_{\rm ax}=-h_{\rm ax}\).

Both functions are invariant under \(K\).
On either space, \eqref{eq:end} and the formula for \(U_{\rm ax}\) give
\[
	\nabla^{g_*}U_{\rm ax}=e_0+O_\infty(q^{-1}),\qquad
	\Hess_{g_*}U_{\rm ax}=O_\infty(q^{-2}).
\]
Indeed the connection coefficients are \(O_\infty(q^{-2})\) and the second coordinate derivatives of \(U_{\rm ax}-X_0\) are \(O_\infty(q^{-3})\).
By Ricci-flatness and harmonicity, \(\nabla^*\nabla W_{\rm ax}=0\) and \(\tr_{g_*} h_{\rm ax}=2\Delta_{g_*}U_{\rm ax}=0\).
As \(h_{\rm ax}=2\delta_{g_*}^*dU_{\rm ax}\), the identity \(2B_{g_*}\delta_{g_*}^*=\cJ_{g_*}\) gives \(B_{g_*}h_{\rm ax}=0\).
Naturality gives \(\Ric'_{g_*}(h_{\rm ax})=\Lie_{W_{\rm ax}}\Ric(g_*)=0\).
Equation \eqref{eq:linop} now yields \eqref{eq:kernel} for \(h_{\rm ax}\).

Conversely, let \(h\) be a \(K\)-invariant solution of \eqref{eq:kernel} and write \(g=g_*\).
By \eqref{eq:linop}, \(\Ric'_g(h)=0\).
We show that the conformally K\"ahler structure persists to first order with the same Killing field.
The vanishing of the periods then reduces the deformation, modulo a Lie derivative, to a single real potential.
An integral identity will show that the anti-Hermitian part of its Hessian vanishes.
It will remain to determine which Lie derivatives satisfy \eqref{eq:kernel}.

\subsection{The double eigenvalue and the Killing field}
Since \(g+\eps h\) is Ricci-flat only to first order, we need a curvature identity valid for arbitrary metrics.
Let \(g'\) be any oriented four-dimensional metric, \(f>0\), and \(\wh g=f^{-2}g'\).
In one half write \(W\) for the corresponding Weyl endomorphism and set \(\mathcal A=fW(\wh g)=f^3W(g')\).
Using \(\wh g\) to lower indices, regard \(\mathcal A\) as a \(\Lambda^e\)-valued two-form with the exterior indices first.
Denote by \(\wh{d}\) the exterior covariant derivative, by \(\wh\delta\) its formal adjoint and by \(\wh\Delta_H=\wh{d}\wh\delta+\wh\delta\wh{d}\) the Hodge Laplacian.
Then
\begin{equation}\label{eq:weit}
	\begin{aligned}
		\wh\delta\mathcal A&=f\delta_{g'}W(g'),\\
		\wh\Delta_H\mathcal A&=-\tr_{\wh g}\wh\nabla^2\mathcal A+
		\frac{\wh s}{2}\mathcal A-\frac6f\mathcal A^2+\frac2f\tr(\mathcal A^2)I_e,
	\end{aligned}
\end{equation}
where \(\wh s=\Scal(\wh g)\).
The first equality uses covariant tensors in the respective metrics and the second uses endomorphisms.
For the divergence-free case see \cite{LeBrun,BGL}. 

For the first equality in \eqref{eq:weit}, put \(\varrho_f=\log f\) and \(\wh W=W(\wh g)\).
In covariant notation \(W(g')=f^2\wh W\).
In the divergence \(\nabla_{g'}^a W(g')_{abcd}\) substitute the difference tensor
\[
	\Gamma(g')^k_{ij}-\Gamma(\wh g)^k_{ij}
	=\delta_i^k(\varrho_f)_j+\delta_j^k(\varrho_f)_i-\wh g_{ij}(\varrho_f)^k .
\]
Write \(C_{bcd}=(\varrho_f)^a\wh W_{abcd}\), raising indices with \(\wh g\).
The table gives the terms additional to \(\wh\nabla^a\wh W_{abcd}\).
The index \(j\) is summed and traces of \(\wh W\) have been dropped.
\[
	\begin{array}{c|l}
		\text{factor or index differentiated}&\text{additional term}\\
		\hline
		f^2 & 2C_{bcd}\\
		a & (4-1-1)C_{bcd}\\
		b & -2C_{bcd}\\
		c & -C_{bcd}+(\varrho_f)^j\wh W_{cbjd}\\
		d & -C_{bcd}+(\varrho_f)^j\wh W_{dbcj}
	\end{array}
\]
For instance the last summand in the \(b\)-row is \((\varrho_f)^j\wh W_{bjcd}=-C_{bcd}\).
In the last two rows pair symmetry gives \(\wh W_{cbjd}+\wh W_{dbcj}=\wh W_{jdcb}+\wh W_{cjdb}=\wh W_{jbcd}\) by the first Bianchi identity.
Thus the net correction to \(\wh\nabla^a\wh W_{abcd}\) is \(C_{bcd}\), proving the first equality of \eqref{eq:weit}.

For the second equality we compute the curvature action on the two pairs of indices of \(\mathcal A\).
The first pair is that of an ordinary two-form, and the second records its value in \(\Lambda^e\).
In a normal frame of \(\wh g\) the second derivatives in \(\wh{d}\wh\delta+\wh\delta\wh{d}\) which are not part of the rough Laplacian are
\[
	\sum_c\big([\wh\nabla_c,\wh\nabla_a]\mathcal A_{cb}
	-[\wh\nabla_c,\wh\nabla_b]\mathcal A_{ca}\big).
\]
On the exterior indices this is the sum of the two Ricci actions minus twice the curvature operator.
In fact the first commutator gives \(\Ric_a{}^p\mathcal A_{pb}-\sum_{c,p}R_{ca\,pb}\mathcal A_{cp}\) on these indices.
Subtracting the expression with \(a,b\) interchanged gives the Ricci actions and the contraction with \(-R_{ab\,cp}\) by the first Bianchi identity.
The restriction to \(\Lambda^e\) thus gives \(\wh s I_e/2-2(\wh W+\wh s I_e/12)=\wh s I_e/3-2\wh W\).
For this cancellation diagonalize the trace-free Ricci tensor with eigenvalues \(t_a\).
On \(\theta^a\wedge\theta^b\) its contribution to the two Ricci actions is \(t_a+t_b\).
Its contribution to the curvature operator is \((t_a+t_b)/2\) by the Ricci decomposition in dimension four.
These terms cancel before projection.

It remains to compute the action on the value indices.
Choose eigenforms \(\theta_i\) of \(\wh W\) of length \(\sqrt2\) ordered by the quaternionic convention, with eigenvalues \(w_i\).
Write \(J_i\) for their skew endomorphisms, so that \(J_jJ_k=-\delta_{jk}I+\sum_i\epsilon_{jki}J_i\).
Here \(\epsilon_{123}=1\) and the symbol is alternating.
The projection of \(R(e_c,e_a)\) onto their span is \(-\tfrac12\sum_j(\wh{\curv}\theta_j)_{ca}J_j\).
Indeed the two-form of \(R(e_c,e_a)\) has entries \(-R_{ca\,uv}\), and \(|\theta_j|^2=2\).
The endomorphisms belonging to the other half commute with all the \(J_k\).
The curvature acts on a skew endomorphism \(J_k\) by the commutator with \(R(e_c,e_a)\).
The factor \(1/2\) in the projection cancels the factor two in \([J_j,J_k]=2\sum_i\epsilon_{jki}J_i\), so
\[
	[R(e_c,e_a),J_k]=-\sum_{i,j}\epsilon_{jki}(\wh{\curv}\theta_j)_{ca}J_i .
\]
Inserting \(\mathcal A=(f/2)\sum_k w_k\theta_k\otimes\theta_k\), we use
\[
	\sum_c\theta_j(c,a)\theta_k(c,b)
	=\delta_{jk}\delta_{ab}+\sum_i\epsilon_{jki}\theta_i(a,b).
\]
Indeed the left hand side is \(\ip{J_j e_a}{J_k e_b}=\ip{-J_kJ_j e_a}{e_b}\).
The analogous contraction of forms from opposite halves is symmetric in \(a,b\), since their skew endomorphisms commute.
It drops out of the alternating sum.

For example take the coefficient of \(\theta_1\) in the value index.
The term \(j=2,k=3\) contains
\[
	\sum_c\{\theta_2(c,a)\theta_3(c,b)-\theta_2(c,b)\theta_3(c,a)\}
	=2\theta_1(a,b).
\]
For \(j=3,k=2\) the sign on the right is reversed, as is the sign of \(\epsilon_{jk1}\).
Thus the first ordered pair contributes \(-f(w_2+\wh s/12)w_3\) to the coefficient of \(\theta_1\otimes\theta_1\), and the second contributes the same expression with \(2,3\) interchanged.
To get the eigenvalue we multiply by \(|\theta_1|^2=2\).
For \(i,j,k\) cyclic the resulting contribution is
\[
	-2f\big((w_j+\wh s/12)w_k+(w_k+\wh s/12)w_j\big)
	=-4fw_jw_k+\wh s fw_i/6 .
\]
For the last simplification use \(w_j+w_k=-w_i\), so that \(2w_jw_k=2w_i^2-\sum_l w_l^2\).
Thus the two contributions to the \(i\)-th eigenvalue, divided by \(f\), add up as follows.
\[
	\begin{array}{lrrr}
		\toprule
		&\wh s w_i & w_i^2 & \sum_l w_l^2\\
		\midrule
		\text{Exterior indices}&1/3&-2&0\\
		\text{Value indices}&1/6&-4&2\\
		\midrule
		\text{Sum}&1/2&-6&2\\
		\bottomrule
	\end{array}
\]
This proves the second identity in \eqref{eq:weit}.

We apply \eqref{eq:weit} in the complex orientation of Section~\ref{sec:models} and put \(W=W^+\).
By Proposition~\ref{prop:models} and \eqref{eq:modelcurv}, on both surfaces
\begin{equation}\label{eq:oneside}
	W(g)=m f^{-3}(3\Pi-I),\qquad
	\nabla^{G}J=0,\qquad K=J\nabla^g f,\qquad G=f^{-2}g .
\end{equation}
Here \(f=R-a\cos\vartheta\) for \(\gK\) and \(f=f_C\) for \(\gc\).
Set \(g_\eps=g+\eps h\).
We write \(\equiv\) for equality modulo \(O(\eps^2)\) in every fixed \(C^j\) norm on compact sets.
On each compact set we may take the spectral projections for sufficiently small \(\eps\).
Their first variations agree on overlaps.
In the chosen half let \(2\lambda_\eps\) be the simple eigenvalue continuing \(2m f^{-3}\), with projection \(\Pi_\eps\).
Define
\begin{equation}\label{eq:split}
	f_\eps=(m/\lambda_\eps)^{1/3},\qquad \wh g_\eps=f_\eps^{-2}g_\eps,\qquad
	\mathcal A_\eps=f_\eps^3W(g_\eps)=m(3\Pi_\eps-I)+U_\eps .
\end{equation}
By \eqref{eq:linop} and \eqref{eq:kernel}, \(\Ric(g_\eps)\equiv0\).
The normalization in \eqref{eq:split} makes the simple eigenvalue of \(\mathcal A_\eps\) equal to \(2m\).
Since the full trace vanishes, the other two eigenvalues have sum \(-2m\).
The restriction of \(U_\eps\) to the orthogonal complement of the simple line is symmetric and trace free, and it vanishes on the line.
Since \(U_0=0\), its derivative \(\dot U\) is independent of the choice of identifications.

\begin{lemma}\label{lem:double}
	For the deformation \eqref{eq:split} we have
	\begin{equation}\label{eq:conformalvar}
		U_\eps\equiv0,\qquad \wh\nabla^\eps\Pi_\eps\equiv0,\qquad
		\Scal_{\wh g_\eps}\equiv12m/f_\eps .
	\end{equation}
\end{lemma}

\begin{proof}
	From \(\Ric(g_\eps)\equiv0\) and the differential Bianchi identity we obtain \(\delta_{g_\eps}W(g_\eps)\equiv0\).
	The first formula in \eqref{eq:weit} gives \(\wh\delta_\eps\mathcal A_\eps\equiv0\).
	The exterior indices have fixed duality, so \(\wh{d}_\eps\mathcal A_\eps\equiv0\) as well.
	Thus \(\wh\Delta_{H,\eps}\mathcal A_\eps\equiv0\).
	At \(\eps=0\), \(\mathcal A_0\) is parallel and \(\wh s=\Scal_G=12m/f\) by \eqref{eq:modelcurv}.

	The trace-free part on the two-dimensional eigenspace detects a splitting of the double eigenvalue.
	The variation of the eigenspace itself must also be taken into account.
	Use a moving \(\wh g_\eps\)-orthonormal frame \(n_1,n_2,n_3\) with \(n_1\) on the simple line.
	Let \(b=(\ip{\wh\nabla^\eps n_1}{n_j})_{j=2,3}\) and denote by \(\wh D^\eps\) the induced connection on the complementary plane and its endomorphisms.
	In this frame the connection acts on endomorphisms by commutation, giving
	\[
		\wh\nabla^\eps=
		\begin{pmatrix}d&-b^\top\\ b&\wh D^\eps\end{pmatrix},\quad
		\mathcal A_\eps=\begin{pmatrix}2m&0\\0&-mI+U_\eps\end{pmatrix},\quad
		\wh\nabla^\eps\mathcal A_\eps=
		\begin{pmatrix}0&B_1^\top\\ B_1&\wh D^\eps U_\eps\end{pmatrix},
	\]
	where \(B_1=2mb-(-mI+U_\eps)b=(3mI-U_\eps)b\).

	Commuting once more with the connection matrix, whose upper right block is \(-b^\top\), gives the plane block of the traced second derivative as
	\[
		\tr_{\wh g_\eps}(\wh D^\eps)^2 U_\eps+
		\sum_a\big(b_a(B_1)_a^\top+(B_1)_a b_a^\top\big).
	\]

	Both \(b\) and \(B_1\) vanish at \(\eps=0\) since the simple line is parallel.
	Thus the sum is of second order.
	Moreover \(U_0=0\), so differentiation of the induced connection in the first term gives no contribution either.

	It remains to linearize the algebraic terms.
	For a trace-free symmetric matrix of order two,
	\[
		\begin{pmatrix}a&b\\ b&-a\end{pmatrix}^{\!2}=(a^2+b^2)I .
	\]
	Hence the trace-free part of \((-mI+U_\eps)^2\) is \(-2mU_\eps\).
	The term \(2\tr(\mathcal A_\eps^2)I/f_\eps\) makes no contribution to the trace-free part.
	In the other two algebraic terms the variations of the scalar coefficients multiply scalar matrices on the plane.
	Thus the coefficients of \(\dot U\) are respectively \(6m/f\) and \(12m/f\).
	Taking the trace-free plane block in \eqref{eq:weit} and differentiating, we find
	\begin{equation}\label{eq:positive}
		\tr_{\wh g}(\wh D^0)^2\dot U
		=\left(\frac{\wh s}{2}+\frac{12m}{f}\right)\dot U
		=\frac{18m}{f}\dot U .
	\end{equation}

	Identify orthonormal frames by the positive symmetric change of metric.
	Since \(\dot\Gamma\) is linear in \(\nabla h\), variation of the curvature and of the frames gives \(|\dot W|\le C(|\nabla^2h|+|\Rm|\,|h|)\).
	By \eqref{eq:end} and the differentiated estimates we have \(\dot W=O_\infty(q^{-\alpha-2})\).
	At \(\eps=0\) the plane block is scalar, so a change of frame contributes nothing to its trace-free variation.
	Likewise the variation of the factor \(f_\eps^3\) multiplies a scalar block.
	Consequently \(|\dot U|=O(q^{1-\alpha})\to0\).
	At a positive maximum of \(|\dot U|^2\), \eqref{eq:positive} would give \(\frac12\wh\Delta|\dot U|^2=|\wh D^0\dot U|^2+(18m/f)|\dot U|^2>0\).
	Thus \(\dot U=0\).

	Now \(\wh\delta_\eps\mathcal A_\eps\equiv0\) implies \(\wh\delta_\eps\Pi_\eps\equiv0\).
	Pairing the value index of the divergence of \(n_1\otimes n_1\) with \(n_j\), \(j=2,3\), yields \(\iota_{b_j^\sharp}n_1\equiv0\).
	A unit self-dual or anti-self-dual form is nondegenerate.
	Thus \(b\equiv0\).
	Now \(\mathcal A_\eps\) is parallel to first order and \(\mathcal A_\eps^2\equiv m\mathcal A_\eps+2m^2 I\).
	Substitution in \eqref{eq:weit} gives the scalar curvature identity in \eqref{eq:conformalvar}.
\end{proof}

We show next that the Killing field is fixed to first order.
Let \(J_\eps\) be the orthogonal almost complex structure given by the form of length \(\sqrt2\) on the simple line, continuing the chosen sign.
This prescription is well defined to first order since the background line has a global unit section.
Put \(x_\eps=f_\eps^{-1}\).
By \eqref{eq:conformalvar}, \(\wh\nabla^\eps J_\eps\equiv0\).
In particular the fundamental form of \(\wh g_\eps\) is closed to first order and the Nijenhuis tensor is zero to first order.
Commuting derivatives of \(J_\eps\) and using pair symmetry of curvature shows that \(\Ric(\wh g_\eps)\) is Hermitian to first order.
In \eqref{eq:confric} with \(G=\wh g_\eps\) and \(x=x_\eps\), the left hand side vanishes to first order.
Consequently \(\Hess_{\wh g_\eps} x_\eps\) is also Hermitian to first order.
It follows that
\[
	K_\eps:=-J_\eps\nabla^{\wh g_\eps}x_\eps
	=J_\eps\nabla^{g_\eps} f_\eps
\]
is Killing to first order for \(\wh g_\eps\) and for \(g_\eps\), since \(K_\eps x_\eps=0\).

The gap in \eqref{eq:oneside} is \(3mf^{-3}\asymp q^{-3}\).
Differentiating the eigenvalue equation and projecting onto the complementary plane introduces the reciprocal of this gap.
In units of \(q\) the derivatives of the background projections are bounded in all orders by \eqref{eq:end} and \eqref{eq:oneside}.
More explicitly, for a unit eigenform \(n_1\) in an identified orthonormal frame, the differentiated equation has the two components
\[
	2\dot\lambda=\ip{\dot W n_1}{n_1},\qquad
	3mf^{-3}\dot n_1=(I-\Pi)\dot W n_1 .
\]
Here \(\dot n_1\perp n_1\), and the change back to the metric frame contributes only \(O(|h|)\) to \(\dot J\).
Together with \(\dot W=O_\infty(q^{-\alpha-2})\), \(\dot x=\dot\lambda/(3m x^2)\) and \(\dot f=-x^{-2}\dot x\) at \(x=f^{-1}\), this gives
\begin{equation}\label{eq:rates}
	\dot J=O_\infty(q^{1-\alpha}),\qquad
	\dot x=O_\infty(q^{-\alpha}),\qquad \dot f=O_\infty(q^{2-\alpha}),
	\qquad \dot K=O(q^{1-\alpha}).
\end{equation}
Here \(|df|_g=O(1)\).
Differentiation of \(\Lie_{K_\eps}g_\eps\equiv0\) now gives \(\Lie_{\dot K}g=-\Lie_K h=0\) by the assumed invariance of \(h\).
By Ricci-flatness \(\Delta_g|\dot K|^2=2|\nabla\dot K|^2\).
Decay at infinity and the maximum principle give
\begin{equation}\label{eq:fixed}
	K_\eps\equiv K,\qquad \iota_K\omega_{\wh g_\eps}\equiv dx_\eps,
\end{equation}
where \(\omega_{\wh g_\eps}=\wh g_\eps(J_\eps\,\cdot,\cdot)\).

\subsection{Periods and the reduction to a single potential}
Write \(Z\) for either complex surface and put \(G_\eps=\wh g_\eps\), \(\omega_\eps=\omega_{\wh g_\eps}\).
We claim that
\begin{equation}\label{eq:exact}
	[\dot\omega]=0\quad\text{in }H^2_{\rm dR}(Z;\R).
\end{equation}
The form is closed by Lemma~\ref{lem:double}.
We shall need also that \(\dot x\) vanishes at every zero of \(K\).

Let \(o\) be any zero of \(K\) and let \(L_o=dK|_o\), which is independent of the metric.
At \(o\), \(dx_\eps\equiv0\).
Taking the trace of the derivative of \(\nabla^{G_\eps}x_\eps\equiv J_\eps K\), and then taking the trace of \eqref{eq:confric} at \(o\), we get
\[
	\tr_{\R}(J_\eps(o)L_o)\equiv\Delta_{G_\eps}x_\eps(o)
	\equiv-\frac16 x_\eps(o)\Scal_{G_\eps}(o)\equiv-2mx_\eps(o)^2.
\]
Indeed \(\Lie_K J=0\) and \(K(o)=0\) give \(L_oJ(o)=J(o)L_o\).
On the other hand, differentiating \(J_\eps^2=-I\) shows that \(\dot J(o)\) anticommutes with \(J(o)\).
Conjugation by \(J(o)\) therefore carries \(\dot J(o)L_o\) to its negative, and its real trace is zero.
Differentiation gives \(4mx(o)\dot x(o)=0\), whence \(\dot x(o)=0\) since \(x(o)>0\).

On either filling \(H_2(Z;\Z)\) is generated by invariant spheres.
For Kerr we take the bolt.
For Chen--Teo we take \(E\) and \(F\) (see Figure~\ref{fig:chen-teo}).
By Sections~\ref{sec:kerr} and~\ref{sec:coregeometry}, the field \(K\) has exactly two zeros \(o_1,o_2\) on each such sphere \(C\).
Every other orbit on \(C\) has the same period \(\ell_*\).
For Kerr this follows from \(|\Omega|=\kappa/2\), and for Chen--Teo from the weights \((1,1)\) in the first blow-up chart.

Differentiating \eqref{eq:fixed} gives \(\iota_K\dot\omega=d\dot x\).
Off the two poles choose an arc \(\gamma\) meeting each orbit once and running from \(o_1\) to \(o_2\).
One may take a meridian on the bolt or a real ray on either of the two coordinate axes.
If \(\Phi_t\) is the flow of \(K\), the parametrization \((t,s)\mapsto\Phi_t(\gamma(s))\) covers the punctured sphere once for \(0\leq t<\ell_*\).
Since \(\dot\omega\) is invariant, we obtain, up to orientation,
\[
	\begin{aligned}
		\int_C\dot\omega
		&=\pm\int_0^{\ell_*}dt\int_\gamma\iota_K\dot\omega
		=\pm\ell_*\int_\gamma d\dot x\\
		&=\pm\ell_*\big(\dot x(o_2)-\dot x(o_1)\big)=0 .
	\end{aligned}
\]
The integral can first be taken over a truncated cylinder.
Smoothness at the poles justifies passage to the limit.
This proves \eqref{eq:exact} on both spaces.

For the deformation argument we shall need to solve two \(\bar\partial\)-equations.
For either surface \(Z=Y_0=\C\times\CP^1\) or \(Z=X=\Bl_{(0,0)}Y_0\) the obstructions vanish, namely
\begin{equation}\label{eq:vanishH}
	H^1(Z,\mathcal O_Z)=0,\qquad H^1(Z,T^{1,0}Z)=0
\end{equation}
in ordinary analytic sheaf cohomology.
On \(Y_0\) the tangent bundle is the sum of the trivial line and the pullback of \(\mathcal O(2)\) from \(\CP^1\).
Projection onto the Stein factor \(\C\) gives both assertions since \(H^1(\CP^1,\mathcal O)=H^1(\CP^1,\mathcal O(2))=0\).

Let \(\pi:X\to Y_0\) be the blow-down.
We have \(\pi_*\mathcal O_X=\mathcal O_{Y_0}\) and \(R^j\pi_*\mathcal O_X=0\) for \(j>0\).
Indeed, over a coordinate ball the blow-up is a hypersurface in the product of the ball with \(\CP^1\), defined by one equation linear in the homogeneous coordinates.
Its ideal sheaf is the pullback of \(\mathcal O(-1)\) from \(\CP^1\), whose cohomology vanishes in every degree.
Pushing down the ideal sequence proves the assertions.
The projection formula and the Leray sequence now give the first equality of \eqref{eq:vanishH} and \(H^1(X,\pi^*T^{1,0}Y_0)=0\).

For the second equality we use the exact sequence
\[
	0\longrightarrow T^{1,0}X\xrightarrow{d\pi}\pi^*T^{1,0}Y_0
	\longrightarrow\mathcal O_E(1)\longrightarrow0.
\]
In the first chart the differential of \((z_1,z_2)\mapsto(z_1z_2,z_1)\) has columns \((z_2,1)^\top,(z_1,0)^\top\).
Its cokernel is supported on \(E\), where it is the quotient of a trivial bundle of rank two by the tautological line.
Translations of \(\C\) and projective vector fields on \(\CP^1\) give arbitrary values in \(T^{1,0}_{(0,0)}Y_0\).
Their images consequently span \(H^0(E,\mathcal O_E(1))\).
The long exact sequence proves \eqref{eq:vanishH}.

With \eqref{eq:exact} established, we can describe the deformation, up to a Lie derivative, by a single real potential.
We use the two vanishings in \eqref{eq:vanishH}, first to remove \(\dot J\) and then to write the remaining exact form as \(dd^c\varphi\).

Write the deformed \((0,1)\)-bundle in local holomorphic coordinates to first order as the span of \(T_{\bar j}=\partial_{\bar j}+\eps\nu_{\bar j}^{\,k}\partial_k\).
Its integrability to first order implies
\[
	[T_{\bar i},T_{\bar j}]^{1,0}\equiv
	\eps(\partial_{\bar i}\nu_{\bar j}^{\,k}-\partial_{\bar j}\nu_{\bar i}^{\,k})\partial_k\equiv0.
\]
Thus \(\bar\partial\nu=0\).
By the second equality in \eqref{eq:vanishH} and the Dolbeault theorem, there is a global vector field of type \((1,0)\) satisfying \(\nu=-\bar\partial V_0^{1,0}\).
Let \(V_0\) be the real vector field with this \((1,0)\) part.
Differentiating \(J_\eps(\partial_{\bar j}+\eps\nu_{\bar j})\equiv-\ii(\partial_{\bar j}+\eps\nu_{\bar j})\) gives \(\dot J\partial_{\bar j}=-2\ii\nu_{\bar j}\).
On the other hand
\[
	(\Lie_{V_0}J)\partial_{\bar j}
	=(-\ii-J)[V_0,\partial_{\bar j}]
	=2\ii\partial_{\bar j}V_0^{1,0}=-2\ii\nu_{\bar j}.
\]
Complex conjugation gives the other half of \(\dot J=\Lie_{V_0}J\).
The circle preserves \(g_\eps\) and the continued simple eigenform, so \(\dot J\) is invariant.
Averaging \(V_0\), we may assume \([K,V_0]=0\).
At this point no growth condition has been imposed on \(V_0\).

Subtract this Lie derivative from the entire variation.
Set \(k=\dot G-\Lie_{V_0}G\), \(\beta=\dot\omega-\Lie_{V_0}\omega\) and \(\psi=\dot x-V_0x\).
Then \(k\) is Hermitian and \(\beta=k(J\,\cdot,\cdot)\) is an exact real \((1,1)\)-form by \eqref{eq:exact}.
It follows from \eqref{eq:conformalvar} and \eqref{eq:fixed} that
\begin{equation}\label{eq:psi}
	\iota_K\beta=d\psi,\qquad \psi(o)=0,\qquad
	\Scal'_G(k)=12m\psi.
\end{equation}
Write \(\beta=d\theta_0\) with \(\theta_0\) real.
Since \(\bar\partial\theta_0^{0,1}=0\), the first equality of \eqref{eq:vanishH} gives \(\theta_0^{0,1}=\bar\partial b_0\) for a smooth complex function \(b_0\).
As \(\theta_0\) is real, \(\theta_0^{1,0}=\partial\bar b_0\).
Using \(d^c=\ii(\bar\partial-\partial)\) on functions gives
\[
	\beta=\partial\bar\partial b_0+\bar\partial\partial\bar b_0
	=2\ii\partial\bar\partial\operatorname{Im}b_0=dd^c\varphi,\qquad
	\varphi=\operatorname{Im}b_0 .
\]
We may again average to make \(\varphi\) circle-invariant.

For \(Z_0=\nabla^G\varphi\) we have \([Z_0,K]=0\) and \(\iota_{Z_0}\omega=d^c\varphi\).
Hence \(\Lie_{Z_0}\omega=\beta\), and the Hamiltonian identities in \eqref{eq:fixed} and \eqref{eq:psi} give
\[
	d\psi=\iota_K\Lie_{Z_0}\omega
	=\Lie_{Z_0}\iota_K\omega=\Lie_{Z_0}dx=d(Z_0x).
\]
At a zero \(o\) of \(K\), both \(\psi(o)\) and \(dx(o)\) vanish.
Thus the additive constant is zero.
For \(\mathcal T=\nabla^g f=-JK=-\nabla^G x=\partial_U\) we therefore have
\begin{equation}\label{eq:transportphi}
	\psi=Z_0x=-\mathcal T\varphi.
\end{equation}

The solutions of the two \(\bar\partial\)-equations come with no bounds at infinity.
Such bounds will follow from two ordinary differential equations along the integral curves of \(\partial_U\).
On the lifted end take the angular coordinate \(\zeta_*=\exp(V+\ii\phi)\) and its reciprocal near the other pole.
In the two cases,
\[
	\zeta_*=e^{\ii\phi}
	\begin{cases}
		\tan(\vartheta/2)e^{V_*(R)} & \text{for Kerr},\\
		\tan(\theta/2)\big((1-u^2)/(1-v^2)\big)^{1/4} & \text{for Chen--Teo}.
	\end{cases}
\]
By \eqref{eq:UVK} and the expansions in Section~\ref{sec:coregeometry}, the factor multiplying the usual stereographic coordinate is \(1+O(q^{-1})\).
Moreover
\[
	U=q+2m\log q+
	\begin{cases}
		-a\cos\vartheta+O(q^{-1}) & \text{for Kerr},\\
		-q^{-1}+O(q^{-2}) & \text{for Chen--Teo}.
	\end{cases}
\]
These estimates hold with all angular derivatives, and a \(q\)-derivative lowers the order of each remainder by one.
Denote the two real angular coordinates in either of the above charts by \(\theta'\).
At fixed \(\theta'\) we have \(\partial_U q=1+O(q^{-1})\), and at fixed \(U\) we have \(\partial_{\theta'}q=O(1)\) by implicit differentiation.
In particular \(\partial_U f=O(1)\) and \(\partial_{\theta'} f=O(1)\).
On \(q\asymp Q_0\) the coordinates \((U/Q_0,\theta',Y/Q_0)\), with \(Y\) unwrapped, are uniformly regular for \(G=x^2g\) by \eqref{eq:end}.

Using \(\partial_U=-JK\), \([V_0,K]=0\) and \(\dot J=\Lie_{V_0}J\) gives
\[
	[\partial_U,V_0]=[V_0,JK]=\dot J K .
\]
The angular coordinate fields have length comparable to \(q\) in \(g\), whereas \(\partial_U,\partial_Y\) have bounded length and the inverse estimates follow in the rescaled charts.
By \eqref{eq:rates}, in these coordinates before rescaling,
\[
	\partial_U V_0^{\theta'}=O(q^{-\alpha}),\qquad
	\partial_U V_0^U,\ \partial_U V_0^Y=O(q^{1-\alpha}).
\]
At fixed \({\theta'},Y\) we have \(dU/dq=1+O(q^{-1})\).

The two bounds integrate differently, since \(1<\alpha<2\),
\[
	\int_{q_0}^{q} t^{-\alpha}\,dt\leq\frac{q_0^{1-\alpha}}{\alpha-1},\qquad
	\int_{q_0}^{q} t^{1-\alpha}\,dt\leq\frac{q^{2-\alpha}}{2-\alpha}.
\]
Thus \(V_0^{\theta'}=O(1)\) and \(V_0^U,V_0^Y=O(q^{2-\alpha})\).
All these bounds hold after any fixed number of angular derivatives.
As \(f\) is independent of \(Y\), we deduce
\[
	V_0(f)=V_0^U\partial_U f+V_0^{\theta'}\partial_{\theta'}f=O(q^{2-\alpha}),
	\qquad
	\psi=\dot x+x^2 V_0(f)=O(q^{-\alpha}).
\]
The same bounds hold with angular derivatives or with \(q\partial_U\), by the expansions and the differential equations above.

Now \(\partial_U\varphi=-\psi\) by \eqref{eq:transportphi}.
Since \(\alpha>1\), integration bounds \(\varphi\) and all its angular derivatives, while the equation bounds the rescaled derivatives involving \(U\).
Independence of \(Y\) then gives
\begin{equation}\label{eq:potentialbound}
	|\varphi|+|d\varphi|_G+|\Hess_G\varphi|_G\leq C.
\end{equation}

We use the variation of scalar curvature to show that the Hessian of \(\varphi\) is Hermitian.
Let \(D_\varphi=\Hess_G\varphi\) and \(D_\varphi^-=\frac12(D_\varphi-D_\varphi(J\,\cdot,J\,\cdot))\).
Use \(d^c\varphi=-d\varphi\circ J\) and \(\nabla^GJ=0\).
For arbitrary vectors \(A,B\) we have
\[
	\begin{aligned}
		k(A,B)&=\beta(A,JB)\\
		&=(\nabla_A^Gd^c\varphi)(JB)-(\nabla_{JB}^Gd^c\varphi)(A)\\
		&=D_\varphi(A,B)+D_\varphi(JB,JA).
	\end{aligned}
\]
Since \(\Lie_{Z_0}G=2D_\varphi\), we have obtained
\[
	k_0:=k-\Lie_{Z_0}G=D_\varphi(J\,\cdot,J\,\cdot)-D_\varphi=-2D_\varphi^-.
\]
This particular Lie derivative removes the variation of the scalar curvature as well.
By naturality, \eqref{eq:psi} and \eqref{eq:transportphi},
\[
	\Scal'_G(k_0)=\Scal'_G(k)-Z_0(\Scal_G)
	=12m(\psi-Z_0x)=0 .
\]
The anti-Hermitian tensor \(k_0\) has zero trace and is orthogonal to \(\Ric_G\).
Hence the scalar curvature variation reduces to
\[
	0=\divg_G\divg_G k_0-\Delta_G\tr_G k_0-\ip{\Ric_G}{k_0}_G
	=\divg_G\divg_G k_0.
\]
The identity \(\divg_G\divg_G k_0=0\) can now be tested against the potential itself, provided the two boundary terms at infinity vanish.
Choose a nonnegative smooth function \(\chi\) equal to one on \([0,1]\) and zero on \([2,\infty)\).
Put \(\chi_{Q_0}=\chi(q/Q_0)\) on the end and extend it by one over the compact part.
Its first and second derivatives in the \(G\)-metric are bounded independently of \(Q_0\).
Indeed \(q/Q_0\) has bounded first and second derivatives in the rescaled coordinates used in \eqref{eq:potentialbound}.
Testing with \(\chi_{Q_0}\varphi\) and integrating twice by parts gives
\[
	\begin{aligned}
		0&=\int_Z\ip{k_0}{\Hess_G(\chi_{Q_0}\varphi)}_G\,dV_G\\
		&=-2\int_Z\chi_{Q_0}|D_\varphi^-|_G^2\,dV_G+O(Q_0^{-1}).
	\end{aligned}
\]
For the main term we used \(\ip{D_\varphi^-}{D_\varphi}=|D_\varphi^-|^2\).
The other terms in the Hessian are \(\varphi\Hess_G\chi_{Q_0}\), \(d\varphi\otimes d\chi_{Q_0}\) and its transpose.
By \eqref{eq:potentialbound}, the remaining integrands are bounded on \(Q_0<q<2Q_0\).
Their integrals are \(O(Q_0^{-1})\) since \(dV_G=x^4dV_g\) and the \(g\)-volume of that annulus is \(O(Q_0^3)\).

For every compact set the cutoff is eventually one, so the nonnegative integral there vanishes on passing to the limit.
Thus \(D_\varphi^-=0\).
With \(W=V_0+Z_0\) we conclude that
\[
	\dot G=\Lie_WG,\qquad \dot x=Wx,\qquad h=\Lie_W g,
\]
where the last equality uses \(g=x^{-2}G\).
This argument uses no integrability assumption on the infinitesimal Einstein deformation.

\begin{proof}[Completion of the proof of Proposition~\ref{prop:kernel}]
	Write \(W_0=W\), so \(h=\Lie_{W_0}g\).
	The Bianchi condition and \(2B_g\delta_g^*=\nabla^*\nabla-\Ric^\sharp\) imply that \(W_0\) is rough harmonic.
	We determine its rotational and translational parts at infinity.

	Differentiate \(\nabla_i(W_0)_j+\nabla_j(W_0)_i=h_{ij}\), add the two identities with differentiating indices \(i,j\) and subtract the one with differentiating index \(k'\).
	Writing \(\xi=W_0^\flat\) for this calculation, we get
	\[
		\begin{aligned}
			\nabla_i h_{jk'}+\nabla_j h_{ik'}-\nabla_{k'} h_{ij}
			={}&2\nabla_i\nabla_j\xi_{k'}+[\nabla_j,\nabla_i]\xi_{k'}\\
			&+[\nabla_i,\nabla_{k'}]\xi_j+[\nabla_j,\nabla_{k'}]\xi_i .
		\end{aligned}
	\]
	Each of the last three terms is a contraction of the curvature with \(\xi\).
	Thus, by \eqref{eq:end},
	\begin{equation}\label{eq:growth}
		|\nabla^2 W_0|\le C\big(|\Rm|\,|W_0|+|\nabla h|\big)
		\le C(q^{-3}|W_0|+q^{-\alpha-1}).
	\end{equation}
	Along each radial ray, starting at a fixed large \(q_0\), we have
	\[
		|W_0(q)|\le C+C\int_{q_0}^q|\nabla W_0(t)|\,dt,\qquad
		|\nabla W_0(q)|\le C+C\int_{q_0}^q t^{-3}|W_0(t)|\,dt .
	\]
	Inserting the first bound into the second and changing the order of integration gives
	\[
		|\nabla W_0(q)|\leq C
		+C\int_{q_0}^q|\nabla W_0(t)|\left(\int_t^q u^{-3}\,du\right)dt .
	\]
	The inner integral is at most \(1/(2t^2)\).
	Gronwall's inequality now gives \(\nabla W_0=O(1)\) uniformly along the rays and hence \(W_0=O(q)\).

	In the coordinates of \eqref{eq:end}, \(\Gamma=O(q^{-2})\), \(\partial\Gamma=O(q^{-3})\).
	The coordinate derivatives satisfy
	\[
		|\partial^2 W_0|\leq C\big(|\nabla^2 W_0|+q^{-2}|\partial W_0|+q^{-3}|W_0|\big).
	\]
	Since \(\partial W_0=\nabla W_0+O(q^{-2})W_0=O(1)\), \eqref{eq:growth} gives \(\partial^2 W_0=O(q^{-2})\).
	Integrating on rays and comparing points on the sphere of radius \(q\) by arcs of length at most \(\pi q\) gives a single constant matrix \(A\) with \(\partial W_0=A+O(q^{-1})\).
	Since \(h\to0\) and \(W_0\partial g=O(q^{-1})\), this matrix is skew.
	Invariance under \(K\) gives \(A\partial_Y=0\), so \(A\) acts on \(\R^3\).
	At a half-turn end \(A\) must commute with the half-turn and thus generates a rotation in the \(X_1,X_2\) plane.
	This rotation extends to an isometry, generated by a constant multiple of \(\partial_\phi\), in both \eqref{eq:kerr} and \eqref{eq:ct}.

	Subtract the resulting global Killing field, still writing \(W_0\) for the difference.
	Now \(\partial W_0=O(q^{-1})\) and \(W_0=O(\log q)\).
	Passing again from covariant to coordinate derivatives in \eqref{eq:growth} gives
	\[
		|\partial^2 W_0|\leq C(q^{-3}\log q+q^{-\alpha-1})=O(q^{-\alpha-1})
	\]
	because \(\alpha<2\).
	More explicitly, the limiting derivative after subtraction of the rotation is zero, so integration from infinity gives
	\[
		|\partial W_0(q)|\leq C\int_q^\infty t^{-\alpha-1}\,dt=O(q^{-\alpha}).
	\]
	The integral of this bound along a ray from \(q\) to infinity is \(O(q^{1-\alpha})\).
	An arc of length at most \(\pi q\) joins any two points on the sphere of radius \(q\).
	The oscillation on the sphere is therefore \(O(q^{1-\alpha})\).
	Since \(\alpha>1\), the limits along the rays coincide.
	By the half-turn identification the common limit is fixed by \(\diag(1,-1,-1,1)\).
	It is therefore \(c_0\partial_Y+c_1 e_0\) for constants \(c_0,c_1\).

	Since \(U_{\rm ax}\) is harmonic, \(W_{\rm ax}\) is rough harmonic by Ricci-flatness.
	The same is true of the Killing field \(K\).
	Hence \(W_0-c_0 K-c_1 W_{\rm ax}\) is rough harmonic and tends to zero by \eqref{eq:translations}.
	Its squared norm is subharmonic, so this field vanishes.
	We obtain
	\[
		h=\Lie_{W_0}g=c_1\Lie_{W_{\rm ax}}g=2c_1\Hess_g U_{\rm ax}.
	\]
	The tensor \(h_{\rm ax}\) constructed above is nonzero and decays as \(O_\infty(q^{-2})\).
	It has the required decay for every \(1<\alpha<2\).
	This proves Proposition~\ref{prop:kernel}.
\end{proof}

\section{The linearized Einstein equation}\label{sec:solve}

Having determined the kernel on each instanton, we turn to the intervals between the levels.
We first prove uniqueness under two transmission conditions, continuity and a prescribed jump in the normal derivative.
We then derive both conditions from the equation on the neck.

\subsection{Uniqueness for the limiting problem}
On each interval, in the parallel orthonormal frame used in Section~\ref{sec:average}, we find
\begin{equation}\label{eq:radial}
	\cJ_{g_0}(a\,dt)=(\cB a)dt,\qquad
	\cB a=-\wh\rho^{-1}(\wh\rho a')'+(|S|^2-3)a .
\end{equation}
In fact the tangential derivatives of \(a\partial_t\) are \(aS_je_j\), and \(|S|^2-3=H^2+3\) by \eqref{eq:ode}.
Let \(\cR\) be the space of continuous functions \(a\) satisfying \(\cB a=0\) on each interval, with \(a\,dt\) smooth at the two ends.
We impose no matching on \(a'\).

\begin{lemma}\label{lem:rad}
	Evaluation at \(t_1,\ldots,t_m\) is an isomorphism of \(\cR\) onto \(\R^m\).
	Let \(u_j\) be the basis with \(u_j(t_i)=\delta_{ij}\).
	One can choose smooth functions \(f_i\) supported in the open interval immediately to the left of \(t_i\) so that the matrix
	\begin{equation}\label{eq:testmatrix}
		\left(\int_0^L f_i u_j\wh\rho\,dt\right)_{1\leq i,j\leq m}
	\end{equation}
	is nonsingular.
\end{lemma}

\begin{proof}
	On an interior interval \([a_-,a_+]\) a solution with zero boundary values satisfies
	\[
		0=\int_{a_-}^{a_+}a\,\cB a\,\wh\rho\,dt
		=\int_{a_-}^{a_+}\big\{(a')^2+(H^2+3)a^2\big\}\wh\rho\,dt .
	\]
	It must therefore vanish.
	Since the solution space has dimension two, evaluation at the two endpoints is an isomorphism.
	At a disk centre, in the distance variable \(u\), one has \(\wh\rho=c u(1+O(u^2))\) and \(|S|^2-3=u^{-2}+O(1)\) with even analytic remainders.
	The indicial equation is \(\lambda^2-1=0\).
	The regular solution \(a_1=u(1+O(u^2))\) has an even analytic factor, while \(a_1\int(\wh\rho a_1^2)^{-1}du\) has a nonzero term of order \(u^{-1}\).
	The regular solution cannot vanish at the adjacent level by the same energy identity, since the boundary term at the disk centre vanishes.
	This proves the assertion about evaluation.
	On the interval immediately to the left of \(t_i\), only \(u_{i-1}\) and \(u_i\) can be nonzero, with just \(u_1\) on the first interval.
	Choose \(f_i\geq0\), smooth and nonzero, with compact support in the part of that interval where \(u_i>1/2\).
	Then \eqref{eq:testmatrix} is lower triangular with positive diagonal.
	We fix these supports at positive distance from the levels.
\end{proof}

Let \(\psi_i(t)=\int_0^t f_i(u)\,du\), extended by the appropriate constants over the fillings.
Only \(d\psi_i\) is required to have support in the indicated interval.
The two end values of \(\psi_i\) can differ.
For \(c=(c_1,\ldots,c_m)\) write \(\Psi c=\sum_i c_id\psi_i\).
We shall use the same notation on the interval and on \(M_N\).

In the parallel orthonormal frame of Section~\ref{sec:average}, put \(\eta=\diag(1,-1,-1,1)\).
For a tensor \(v\) invariant under translations and the half-turn, its matrix in this frame has the form
\begin{equation}\label{eq:block}
	\wh v=
	\begin{pmatrix}
		U&0&0&L_0\\
		0&P_1&P_{12}&0\\
		0&P_{12}&P_2&0\\
		L_0&0&0&P_3
	\end{pmatrix}.
\end{equation}
Indeed the half-turn acts by \(\eta\), so \(\eta\wh v\eta=\wh v\).
At \(t_i\) impose
\begin{equation}\label{eq:jump}
	\wh v(t_i-)=\wh v(t_i+)=H_i,\qquad
	[\partial_t\wh v]_i=\mu_i(\eta:H_i)\eta .
\end{equation}
The jump makes the radial component of the Bianchi one-form continuous and gives the variation of \eqref{eq:mass}.

\begin{proposition}\label{prop:vanish}
	Let \(v\) have the form \eqref{eq:block} with coefficients depending only on \(t\).
	Suppose that \(v\) is smooth up to the ends of each interval and regular at the two disk centres.
	Assume \eqref{eq:jump} and, on each open interval,
	\[
		\lin_{g_0}v=\sum_{j=1}^m c_j\Hess_{g_0}\psi_j .
	\]
	If \(\zeta_0=B_{g_0}v-\Psi c\) satisfies
	\begin{equation}\label{eq:pilim}
		\int_0^L f_i\,\zeta_0(\partial_t)\wh\rho\,dt=0,\qquad 1\leq i\leq m ,
	\end{equation}
	then \(v=0\) and \(c=0\).
\end{proposition}

\begin{proof}
	\emph{The mixed components.}
	On the local covers the reflections of the three translation coordinates separate the diagonal part of the equation from the \(03\) and \(12\) components.
	These projections preserve regularity at the disk centres, since reflection of a collapsing coordinate is a reflection of the disk.
	The right hand side is diagonal.
	Hence the mixed part \(v_{\rm mix}\) satisfies \((\nabla^*\nabla-2\Rmact)v_{\rm mix}=0\).

	Recall from Section~\ref{sec:average} that the curvature operator is diagonal on the coordinate two-planes and \(K_{12}=-S_1S_2\).
	Since \(2(K_{03}-K_{12})=\Ric_{00}+\Ric_{33}-\Ric_{11}-\Ric_{22}=0\), we have \(K_{03}=K_{12}>0\) by \eqref{eq:diag}.
	Indeed \(S_1>0\) and \(S_2<0\) in the interior.
	Thus \(\Rmact v_{\rm mix}=-K_{12}v_{\rm mix}\).
	The mixed components and their derivatives in the parallel frame are continuous across every level by \eqref{eq:jump}.
	After integration by parts the boundary terms cancel there and vanish at the smooth ends where \(\wh\rho=0\).
	Consequently
	\[
		0=\int_0^L\big(|\nabla v_{\rm mix}|^2+2K_{12}|v_{\rm mix}|^2\big)\wh\rho\,dt ,
	\]
	so \(L_0=P_{12}=0\).

	\emph{The Bianchi one-form.}
	Now \(\zeta_0=a\,dt\).
	Since \(E'_{g_0}v+\delta_{g_0}^*\zeta_0=0\) and \(B_{g_0}E'_{g_0}v=0\), we have \(\cB a=0\) on each interval.
	Put \(d_1=d_2=1\), \(d_3=-1\).
	For a diagonal tensor \(v=\diag(U,P_1,P_2,P_3)\), the derivative in the \(e_j\)-direction contributes
	\[
		(\nabla_{e_j}v)(e_j,e_0)
		=-v(-S_je_0,e_0)-v(e_j,S_je_j)=S_j(U-P_j)
	\]
	to the normal component of the divergence.
	The normal derivative contributes \(U'\).
	Since \(\tr v=U+\sum_jP_j\), it follows that
	\[
		(B_{g_0}v)_0=-\frac12 U'+\frac12\sum_{j=1}^3 P_j'-\sum_{j=1}^3 S_j(U-P_j).
	\]
	Fix a level and omit its index on the jumps and on \(\mu\).
	Put \(\lambda=\eta:H_i=U-P_1-P_2+P_3\).
	By \eqref{eq:jump}, \([U']=\mu\lambda\) and \([P_j']=-\mu d_j\lambda\).
	Using \(\sum_jd_j=1\) and \([S_j]=-\mu d_j\), we see the cancellation explicitly,
	\[
		\begin{aligned}
			-\frac12[U']+\frac12\sum_j[P_j']&=-\frac12\mu\lambda(1+\textstyle\sum_j d_j)=-\mu\lambda,\\
			-\sum_j[S_j](U-P_j)&=\mu\{U-(P_1+P_2-P_3)\}=\mu\lambda .
		\end{aligned}
	\]
	As \(\Psi c\) vanishes near the level, \([a]=0\).
	Smoothness at the ends gives \(a\in\cR\).
	Now \eqref{eq:pilim} and Lemma~\ref{lem:rad} imply \(a=0\).
	In particular \(E'_{g_0}v=0\) on every interval.

	\emph{The variation of the matching equation.}
	Use the diagonal components to vary the lapse and the three lengths as in Proposition~\ref{prop:rigid}.
	Differentiation with respect to the varied arclength at a fixed label gives
	\[
		\dot S_j=\frac12(P_j'-US_j),\qquad
		\frac{\dot\mu}{\mu}=\left.\frac{d}{d\eps}\right|_0
		\log\frac{r_i\ell_\eps^2}{\rho_\eps}
		=P_3-\frac12(P_1+P_2+P_3).
	\]
	In particular \(2\dot\mu/\mu=P_3-P_1-P_2=\lambda-U\).
	The transmission formula is therefore precisely the linearized jump condition
	\begin{equation}\label{eq:bridge}
		[\dot S_j]=\frac12([P_j']-U[S_j])=-\frac12\mu d_j(\lambda-U)=-d_j\dot\mu .
	\end{equation}
	The term \(-U[S_j]/2\) in \eqref{eq:bridge} comes from the lapse.
	On the open intervals \(E'_{g_0}v=0\) gives the variation of \eqref{eq:ode}, with \(\partial_t\) replaced by \(n_\eps^{-1}\partial_t\).
	At the disk centres the diagonal components are even and \(U(0)=P_1(0)\), \(U(L)=P_2(L)\) by smoothness.
	For instance, the first variation of the derivative of the collapsing length at zero is \(\pi(P_1(0)-U(0))=0\).
	All hypotheses of Proposition~\ref{prop:rigid} are satisfied, so \eqref{eq:pureg} holds.

	\emph{The radial variation.}
	Since \(v=\Lie_{A\partial_t}g_0\) and \(B_{g_0}v=\Psi c\), we have \(\cB A=\sum_i c_i f_i\).
	Write \(T_0=0\), \(T_i=t_i\) for \(1\leq i\leq m\), and \(T_{m+1}=L\).
	For every \(u\in\cR\), Green's formula gives
	\[
		\sum_i c_i\int_0^L f_i u\wh\rho\,dt
		=\sum_{j=0}^m\big[\wh\rho(Au'-A'u)\big]_{T_j+}^{T_{j+1}-}=0 .
	\]
	At each interior level the term containing \(u'\) is zero on each side, since \(A(t_i)=0\).
	The term containing \(u\) cancels across the level, since \(A'=U/2\), \(u\) and \(\wh\rho\) are continuous there.
	Thus no matching of \(u'\) is needed.
	At either endpoint \(A,u\) are regular and \(\wh\rho=0\).
	Taking \(u=u_j\) in turn gives \(c=0\) by \eqref{eq:testmatrix}.
	The positive potential in \eqref{eq:radial} and the zero boundary values then imply \(A=0\) by integration by parts.
	This proves \(v=0\).
\end{proof}

\subsection{The augmented equation and the neck estimates}
In addition to the \(m\) tests in \eqref{eq:pilim}, we need one condition on each filling by Proposition~\ref{prop:kernel}.
Indeed \(h_{\rm ax}\) is a Lie derivative, but its generating field tends to a nonzero translation.

For the \(i\)-th filling \(X_i\), write \(h_i=h_{\rm ax}\), \(W_i=W_{\rm ax}\), and let \(\jmath_i\) be the inclusion of its truncation.
Choose a smooth nonnegative invariant function \(\chi_i\) of compact support on \(X_i\) with \(\Gamma_i=\int_{X_i}\chi_i|h_i|^2\,dV_{g_{*i}}>0\).
For symmetric tensors \(v\) and one-forms \(\omega\) set
\begin{equation}\label{eq:source}
	\begin{aligned}
		\jmath_i^*\src_i&=\chi_i h_i,\qquad
		\cA_i(v)=\int_{X_i}\chi_i\ip{s_i^{-2}\jmath_i^*v}{h_i}_{g_{*i}}\,dV_{g_{*i}},\\
		\Pi_{g,i}(\omega)&=s^{-2}\int_{M_N}\ip{\omega}{d\psi_i}_g\,dV_g .
	\end{aligned}
\end{equation}
Extend \(\src_i\) by zero.
The absence of a factor \(s_i^2\) in its definition gives a source of order one in the rescaled Ricci equation.
In particular \(\|\src_i\|_{\cY}\) and \(\|\cA_i\|_{\cX^*}\) are uniformly bounded.
On the support of \(d\psi_i\) the volume is \(O(s^2)\), so \(\Pi_{g,i}\) is bounded on bounded one-forms for metrics uniformly comparable to \(\bg\).

The coefficients \(b_i\) allow an error in the translation direction, while \(\cA_i(v)=0\) fixes its component in the unknown.
The coefficients \(c_i\) change the Bianchi one-form in the exterior, and \(\Pi_{g,i}\) tests its radial component.
Write \(\src b=\sum_i b_i\src_i\) for \(b\in\R^m\).
For \(g=\bg+v\) and \(\xi=B_{\bg}v-\Psi c\) consider the equation
\begin{equation}\label{eq:aug}
	\cF(v,c,b):=\big(E(g)+\delta_g^*\xi-\src b,\ \cA(v),\ \Pi_g(\xi)\big)=0 .
\end{equation}
Since \(\xi=0\) at the origin, the differential there is
\begin{equation}\label{eq:linear}
	\trans(v,c,b)=\left(\lin_{\bg}v-\sum_i c_i\Hess_{\bg}\psi_i-\src b,\
	\cA(v),\ \Pi_{\bg}(B_{\bg}v-\Psi c)\right).
\end{equation}

\begin{theorem}\label{thm:inverse}
	For the given ordered list of instantons and all sufficiently large even \(N\), the map \(\trans:\cX\times\R^m\times\R^m\longrightarrow\cY\times\R^m\times\R^m\) is an isomorphism and
	\begin{equation}\label{eq:inverse}
		\|v\|_{\cX}+|c|+|b|\leq C\|\trans(v,c,b)\|
	\end{equation}
	with \(C\) independent of \(N\).
	The product spaces are given the sum norms.
\end{theorem}

The proof is by contradiction.
An oscillation estimate gives the common value in \eqref{eq:jump} and applies also to the one-forms in Section~\ref{sec:nonlin}.
In Section~\ref{sec:flux} we recover the derivative jump from a flux integral and apply Proposition~\ref{prop:vanish}.

Fix one level and choose \(\kappa>0\) so small that the annulus \(\kappa r<\varrho<2\kappa r\) embeds in the cylinder by \eqref{eq:lattice}.
Denote the flat average of the coordinate components of an invariant section \(u\) there on the double cover by \([u]_r\).
This constant is fixed by the linear part of \(\iota\).
Choose the enlarged necks to miss the supports of \(\src_i,d\psi_i\) for every \(i\).

\begin{lemma}\label{lem:osc}
	Let \(L=2\lin_{\bg}\) on symmetric two-tensors or \(L=\cJ_g\) on one-forms.
	In the second case assume that \(g\) is circle-invariant, uniformly elliptic in the scaled charts and satisfies
	\begin{equation}\label{eq:constant}
		g=G_N+O_{2,R}(w^{-1}) \quad\text{on }\neck',\qquad
		G_N\longrightarrow\delta
	\end{equation}
	for constant matrices \(G_N\) and with uniform bounds in the remainder.
	For \(2\lin_{\bg}\) these hypotheses hold with \(G_N=\delta\) by \eqref{eq:precision}.
	In either case
	\begin{equation}\label{eq:osc}
		\sup_{p\in\neck}w^\sigma|u-[u]_r|_{2,\gamma;p}
		\leq C\left(\|u\|_{L^\infty(\neck')}+
		\sup_{p\in\neck'}R^2 w^\beta|Lu|_{0,\gamma;p}\right)
	\end{equation}
	for invariant sections \(u\).
	We may also apply the estimate to the pair \(\neck'\) and its enlargement.
	In either application the coefficients on the larger coordinate balls are estimated inside a further enlargement as specified in Section~\ref{sec:approx}.
\end{lemma}

\begin{proof}
	Constants \(H\) in these coordinates satisfy
	\begin{equation}\label{eq:Lconstant}
		R^2 |L H|_{0,\gamma;p}\leq Cw^{-1}|H|
	\end{equation}
	by \eqref{eq:linop}, \eqref{eq:precision} and \eqref{eq:constant}, since \(R^2\leq w^{-2}\).
	All derivatives of the metric in this estimate occur in scaled units.
	It suffices to bound the left hand side of \eqref{eq:osc} with just the pointwise norm.
	Otherwise choose a sequence \(N_n\to\infty\) for which the expression in parentheses on the right of \eqref{eq:osc} is bounded by one and
	\[
		B_n=\sup_{\neck}w^\sigma|u_n-[u_n]_{r^{(n)}}|\longrightarrow\infty .
	\]
	Choose a point \(p_n\) where the weighted norm is at least \(B_n/2\).
	Write \(w_n=w(p_n)\), \(R_n=R(p_n)\) and \(r^{(n)}=\sqrt{s^{(n)}}\).
	Since the unweighted norm is bounded we have \(w_n\to\infty\), or equivalently \(s^{(n)}\ll R_n\ll1\).

	Measure lengths in units of \(R_n\).
	For the coordinate components set
	\[
		\widetilde u_n=\frac{w_n^\sigma}{B_n}(u_n-[u_n]_{r^{(n)}}).
	\]
	Then \(|\widetilde u_n(p_n)|\geq1/2\) and \(|\widetilde u_n|\leq(w_n/w)^\sigma\).
	The limiting domain depends on \(R_n/r^{(n)}\).
	On compact subsets of each of the three domains below, \(R\asymp R_n\) and \(w\asymp w_n\).
	The two terms in the rescaled equation satisfy, in local \(C^{0,\gamma}\) norms,
	\[
		\begin{aligned}
			R_n^2\,\frac{w_n^\sigma}{B_n}|Lu_n|&\leq C B_n^{-1}w_n^{-2\theta},\\
			R_n^2\,\frac{w_n^\sigma}{B_n}|L[u_n]_{r^{(n)}}|&\leq C B_n^{-1}w_n^{-\theta}.
		\end{aligned}
	\]
	The first exponent is \(\sigma-\beta\), by the assumed bound on the source.
	The second is \(\sigma-1\), by \eqref{eq:Lconstant}.
	Both terms tend to zero.
	The coefficients converge to those of the componentwise flat negative Laplacian.
	Interior Schauder estimates on the unwrapped charts give a harmonic limit in \(C^2_{\rm loc}\) after passage to a subsequence.
	The limit is independent of the circle coordinate by invariance.
	In each case the marked points, translated by periods if necessary, stay in a compact subset of the limiting domain.
	Thus the lower bound at \(p_n\) gives a nonzero limit.

	\emph{Case 1 (punctured Euclidean space).}
	Suppose \(R_n/r^{(n)}\to0\).
	Centre the coordinates at the nearest lifted pole.
	The other lattice translates recede to infinity by \eqref{eq:lattice}, while the marked radius tends to one.
	At \(x\ne0\) in these units \(R/R_n\to |x|\) and \(w/w_n\to|x|\).
	Indeed \(w=R/(s+R^2)\) and \(R_n^2/s^{(n)}\to0\).
	The limit is defined on \(\R^3\setminus\{0\}\), with bound \(C|x|^{-\sigma}\) at every radius.
	The singularity is removable since \(\sigma<1\).
	Indeed the derivative is \(O(|x|^{-1-\sigma})\) by interior estimates, so both boundary terms in Green's identity vanish on shrinking spheres.
	Decay at infinity now gives zero.

	\emph{Case 2 (punctured cylinder).}
	Suppose \(R_n/r^{(n)}\) tends to a finite positive number.
	We may use \(r^{(n)}\) as length unit, since this changes the estimates by bounded factors.
	By \eqref{eq:lattice} the rescaled tori converge to a flat two-torus.
	Modulo the limiting periods the marked points are in a bounded slab and a positive distance from all lifts of the limiting pole.
	Write \(d_*(x)\) for the distance to the limiting set of punctures.
	Since \(R/r^{(n)}\to d_*(x)\), we have \(w^{-1}/r^{(n)}\to d_*(x)+d_*(x)^{-1}\).
	Thus the bound on the cylinder is \(C(d_*(x)+d_*(x)^{-1})^\sigma\).
	Every puncture is removable by the same argument.
	For a nonzero dual vector \(\xi\) the corresponding Fourier coefficient satisfies \(a''=4\pi^2|\xi|^2a\).
	Growth of order at most \(|\tau|^\sigma\) at both ends excludes both exponentials.
	The zero mode is affine and hence constant by the same growth bound.
	The mean-zero condition on the moving annulus passes to the limit, so the constant vanishes.

	\emph{Case 3 (half-line).}
	Suppose \(R_n/r^{(n)}\to\infty\).
	Pass to one side of the level and unwrap both torus directions.
	The transverse diameter is \(O(r^{(n)})\), so \(|\tau|/R_n\to1\) at the marked points.
	On compact subintervals of \(x=|\tau|/R_n>0\) the periods in the \(Z\)-directions tend to zero.
	The derivative bounds imply invariance under all translations there.
	The limit is affine in \(x\) and satisfies \(|u(x)|\leq C x^\sigma\) on the entire half-line.
	The bounds at zero and infinity successively exclude the constant and linear terms.

	In each case we have a contradiction.
	Interior estimates applied to \(u-[u]_r\), with \eqref{eq:Lconstant}, give \eqref{eq:osc} on balls whose enlargements stay in \(\neck\).
	For balls crossing the boundary of \(\neck\) the weight \(w\) is bounded by a constant depending only on \(Q_0,t_0\), and the unweighted bound on \(\neck'\) suffices.
\end{proof}

For a constant \(H\) one has \(R|\bn H|_{0,\gamma;p}+R^2|\bn^2 H|_{0,\gamma;p}\leq Cw^{-1}|H|\) on \(\neck\).
Together with \eqref{eq:osc} and the fixed-scale estimates off \(\neck\), this gives
\begin{equation}\label{eq:basic}
	\|v\|_{\cX}\leq C\big(\|v\|_\infty+\|\lin_{\bg}v\|_{\cY}\big).
\end{equation}
In Case 2 the only surviving harmonic mode before taking the average is a constant.
Consequently \eqref{eq:osc} uses one average per neck.

We now pass to the limit on the exterior and on each instanton.
Suppose that \eqref{eq:inverse} fails along a sequence of even integers \(N\to\infty\).
Choose
\begin{equation}\label{eq:contradiction}
	\|v_N\|_{\cX}+|c_N|+|b_N|=1,\qquad
	\delta_N:=\|\trans(v_N,c_N,b_N)\|\longrightarrow0 .
\end{equation}
Pass to a subsequence such that \(c_N\to c\), \(b_N\to b^\infty\) and the averages \(H_{i,N}=[v_N]_r\) at the respective levels converge to matrices \(H_i\).
We distinguish \(H_i\) from the scalar mean curvature \(H(t)\).
The right hand side of \eqref{eq:linear} controls \(\lin_{\bg}v_N\) on the neck, since \(\src_i\) and \(d\psi_i\) have disjoint support from the enlarged necks.
Each component with one index in \(\{0,3\}\) and the other in \(\{1,2\}\) changes sign under the half-turn.
Its average vanishes.
By Lemma~\ref{lem:osc},
\begin{equation}\label{eq:common}
	v_N=H_{i,N}+O_{2,R}(w^{-\sigma}),\qquad
	H_{i,N}\longrightarrow H_i,\qquad \eta H_i\eta=H_i .
\end{equation}

Take limits of \(v_N\) on the unwrapped exterior and of \(s_i^{-2}\jmath_i^*v_N\) on each \(X_i\).
Interior estimates and a diagonal subsequence give local \(C^2\) convergence to smooth tensors \(v\) and \(v_i^*\) satisfying
\begin{equation}\label{eq:limits}
	\lin_{g_0}v=\sum_j c_j\Hess_{g_0}\psi_j,\qquad
	(\nabla^*\nabla-2\Rmact)_{g_{*i}}v_i^*=2b_i^\infty\chi_i h_i .
\end{equation}
To see the second equation, write \(\jmath_i^*v_N=s_i^2v_{i,N}^*\) on a fixed truncation of \(X_i\).
By \eqref{eq:scalelin}, the pullback of \(2\lin_{\bg}v_N\) is
\[
	(\nabla^*\nabla-2\Rmact)_{g_{*i}} v_{i,N}^* -6s_i^2 v_{i,N}^* .
\]
The source is \(2 b_{i,N}\chi_i h_i\) by \eqref{eq:source}, and the pulled-back error tends to zero by \eqref{eq:norm}.
This gives precisely the second equation in \eqref{eq:limits}.

In the exterior the lattice generators tend to zero, so invariance under deck translations implies invariance of \(v\) under all three translations.
The half-turn then gives \eqref{eq:block} throughout each open interval.
At a disk centre the charts containing the whole disk give a smooth limit, already rotationally invariant on the punctured disk.
Indeed a lattice vector completing \(v_-\) has \(u_2\)-component \(\pm1/d\).
Thus we can bring the transverse coordinate into a fixed compact set by a deck transformation which rotates the disk.
The same argument applies at the other end.
At a level the ordinary differential system on either side has smooth one-sided coefficients and invertible leading coefficient.
Its solution extends smoothly from that side.

Write \(\wh v\) for the components in the parallel orthonormal frame, which agrees at the level with the physical coordinate frame.
We check that the same \(H_i\) occurs on both sides of the level and at infinity on the instanton.
In the exterior, at any fixed \(\tau\ne0\), the transverse diameter tends to zero, and \(w^{-1}\to|\tau|\).
On the model, at fixed large \(q\), one has \(\varrho=s_iq\) and
\[
	R=s(1+\gamma_i^2q^2)^{1/2},\qquad w^{-1}=R+\frac{s}{R}\longrightarrow(1+\gamma_i^2q^2)^{-1/2}.
\]
Estimate \eqref{eq:common} thus bounds the two limiting errors by \(C|\tau|^\sigma\) and \(C(1+\gamma_i^2q^2)^{-\sigma/2}\), respectively, in the marked coordinates.
The passage to the parallel frame is continuous across the level.
Letting \(\tau\to0\) on each side gives
\begin{equation}\label{eq:limitends}
	\wh v(t_i-)=\wh v(t_i+)=H_i,\qquad v_i^*=H_i+O_\infty(q^{-\sigma}).
\end{equation}
The end estimate initially holds through two derivatives.
Higher derivatives follow by interior estimates on annuli in \eqref{eq:limits}, since the operator applied to \(H_i\) is \(O_\infty(q^{-3})\) by \eqref{eq:end}.
In particular we have the full derivative estimates required for integration by parts on the end.

Pair the second equation in \eqref{eq:limits} with \(h_i\) and integrate by parts up to \(q=Q\).
The boundary terms are bounded by \(C Q^2(Q^{-3}+Q^{-1-\sigma}Q^{-2})=o(1)\), using \eqref{eq:translations} and \eqref{eq:limitends}.
Since \(h_i\) solves the homogeneous equation, \(2b_i^\infty\Gamma_i=0\).
Thus every \(b_i^\infty\) vanishes.

The trace of \(v_i^*\) is now harmonic, since the contraction of the curvature term is \(\ip{\Ric}{v_i^*}=0\).
For the Bianchi one-form let \(B=B_{g_{*i}}\).
Differentiating \(B_g\Ric(g)=0\) at a Ricci-flat metric gives \(B\Ric'(v_i^*)=0\).
The homogeneous equation and \eqref{eq:linop} therefore give
\[
	0=2B\big(\Ric'(v_i^*)+\delta^* Bv_i^*\big)=\nabla^*\nabla(Bv_i^*).
\]
The trace minus its limiting value tends to zero, and so does \(Bv_i^*\).
Apply the maximum principle to the harmonic function and to the subharmonic function \(|Bv_i^*|^2\).
We conclude that
\begin{equation}\label{eq:corebianchi}
	\tr_{g_{*i}}v_i^*=\tr H_i,\qquad B_{g_{*i}}v_i^*=0,\qquad \divg_{g_{*i}}v_i^*=0 .
\end{equation}

\subsection{The transmission condition and the uniform estimate}\label{sec:flux}
It remains to derive the second condition in \eqref{eq:jump}.
We compute a flux at infinity on the instanton.
The trace equation gives its trace, and testing the divergence equation against the three coordinate functions gives its first three rows.

Fix a level \(j\).
In this calculation write \(H=H_j\), \(v^*=v_j^*\), \(e=H:D\) and \(C_H=(DH+HD)/2\).
Use horizontal indices \(0,1,2\) and vertical index \(3\).
Put \(U_{03}=e_0\otimes e_3+e_3\otimes e_0\).
All derivatives in the following lemma are Euclidean, on the lifted end.

Let \(\mathcal L_H(k,u)\) be the linearization of \((g,v)\mapsto(\nabla^*\nabla-2\Rmact)_g v\) at \((\delta,H)\) in the direction \((k,u)\).
This is a constant coefficient sum of second derivatives for arbitrary \(k,u\).
For a function \(F\) of \(X\) alone, the formula we shall use is
\begin{equation}\label{eq:LH}
	\begin{aligned}
		\mathcal L_H(FD,u)&=-\Delta_0 u+\mathcal Q_H(\partial^2F),\\
		\mathcal Q_H(Z)&=(\tr Z)C_H+(H:Z)D+eZ-ZHD-DHZ .
	\end{aligned}
\end{equation}
Here the horizontal Hessian has been extended by zero in the last row and column.
To check the rough Laplacian term, put \(k=FD\).
Then \(\divg_0 k=dF=\frac12d\tr k\), whence
\[
	2\partial_i\dot\Gamma^b_{ij}
	=\Delta_0 k_{jb}+\partial_j(\divg_0 k)_b-\partial_b(\divg_0 k)_j
	=\Delta_0 k_{jb}.
\]
The two covariant indices of \(H\) thus give \((\Delta_0 F)C_H\).
Writing \(F_{ij}=\partial_i\partial_jF\), differentiation of the Christoffel symbols gives
\[
	2R'_{ia\,jb}(FD)=D_{aj}F_{ib}+D_{ib}F_{aj}-D_{ab}F_{ij}-D_{ij}F_{ab}.
\]
Contraction with \(-H_{ab}\) gives the other four terms of \(\mathcal Q_H\).

\begin{lemma}\label{lem:flux}
	Extend \(F=2\mathfrak m_j/q\) and \(u=v^*-H\) smoothly across a ball in \(\R^3\), keeping their values near infinity.
	For \(P=\mathcal L_H(FD,u)\) one has
	\begin{equation}\label{eq:fluxmodel}
		\int_{\R^3}P\,dX=8\pi\mathfrak m_j J_H,\qquad
		J_H=-\frac e2D-H_{03}U_{03}.
	\end{equation}
	In particular, if \(H=0\), then \(v^*=O_\infty(q^{-1-\sigma})\).
\end{lemma}

\begin{proof}
	The components are independent of \(Y\) by invariance.
	We first record the decay needed for integration by parts.
	Equations \eqref{eq:end}, \eqref{eq:limits} and \eqref{eq:limitends}, with \(b_j^\infty=0\), give
	\[
		P=O_\infty(q^{-3-\sigma}).
	\]
	Indeed on a rescaled annulus the omitted terms contain either two metric perturbations, the \(O(q^{-2})\) remainder in the metric, or a product of orders \(q^{-1}\) and \(q^{-\sigma}\).
	Two derivatives supply the factor \(q^{-2}\) upon rescaling back.

	Similarly, by the two contractions in \eqref{eq:corebianchi},
	\[
		p:=\tr u-eF=O_\infty(q^{-1-\sigma}),\qquad
		E:=\divg_0u-\frac e2\nabla F=O_\infty(q^{-2-\sigma}).
	\]
	For the trace, the first variation of the inverse metric is \(-FD\).
	For the divergence, the contracted Christoffel symbol \(\dot\Gamma^b_{ii}\) vanishes, and
	\[
		2H_{ib}\dot\Gamma^b_{ij}
		=H_{ib}(D_{jb}F_i+D_{ib}F_j-D_{ij}F_b)=eF_j,
	\]
	since the first and last terms cancel on interchanging \(i,b\).

	\emph{The two contractions of \(P\).}
	For a horizontal vector \(\xi\), put \(Z=\xi\otimes\xi\).
	As \(D\xi=\xi\) and \(\tr D=2\), \eqref{eq:LH} gives
	\[
		\tr\mathcal Q_H(Z)=2e|\xi|^2,\qquad
		\mathcal Q_H(Z)\xi=|\xi|^2(eI+C_H-DH)\xi .
	\]
	In the first equality the last two terms contribute \(-2(H:Z)\).
	In the second, \((H:Z)D\xi=ZHD\xi\).
	Replacing the components of \(\xi\) by the commuting partial derivatives and using the definitions of \(p,E\), we obtain
	\[
		\tr P=e\Delta_0F-\Delta_0p,\qquad
		\divg_0 P=B_H\nabla\Delta_0 F-\Delta_0 E,\qquad
		B_H=\frac e2 I+C_H-DH .
	\]

	\emph{The integrals.}
	Write \(\mathcal I=\int_{\R^3}P\,dX\).
	Since \(4\pi q^2 F_q=-8\pi\mathfrak m_j\) near infinity, integration of the first identity gives \(\tr\mathcal I=-8\pi\mathfrak m_j e\).
	For \(a=0,1,2\) and \(0\leq b\leq3\), the second gives
	\[
		\begin{aligned}
			\mathcal I_{ab}
			&=-\int_{\R^3} X_a(\divg_0 P)_b\,dX\\
			&=(B_H)_{ba}\int_{\R^3}\Delta_0 F\,dX
			=-8\pi\mathfrak m_j(B_H)_{ba}.
		\end{aligned}
	\]
	Indeed \(\Delta_0 F\) is compactly supported.
	On \(q=Q\) the boundary terms for \(p,P,E\) are bounded, respectively, by constants times
	\[
		Q^2|\partial p|,\qquad Q^3|P|,\qquad Q^2(Q|\partial E|+|E|).
	\]
	All three are \(O(Q^{-\sigma})\).
	Here we have integrated the term \(X_a\Delta_0 E\) twice, using \(\Delta_0 X_a=0\).

	For horizontal \(\xi\) we have \((C_H-DH)\xi=(H\xi)_3 e_3=H_{03}\xi_0 e_3\) by \eqref{eq:block}.
	Thus, after division by \(8\pi\mathfrak m_j\), the horizontal block is \(-e I_3/2\), and the mixed column is \((-H_{03},0,0)^\top\).
	The trace gives the last diagonal entry \(-e+3e/2=e/2\).
	This proves \eqref{eq:fluxmodel}.

	\emph{Decay when \(H=0\).}
	Now \(P=-\Delta_0 u\) and \(\int P=0\).
	With \(\Gamma(X)=1/(4\pi|X|)\), it follows that
	\[
		u(X)=\int_{\R^3}\big(\Gamma(X-X')-\Gamma(X)\big)P(X')\,dX'.
	\]
	Indeed the Newton potential tends to zero, and its difference from \(u\) is entire harmonic and tends to zero.
	On \(|X'|\le q/2\) the mean value theorem bounds the difference of the kernels by \(Cq^{-2}|X'|\).
	This part of the integral is bounded by \(Cq^{-2}(1+\int_1^{q/2}t^{-\sigma}\,dt)=O(q^{-1-\sigma})\) since \(\sigma<1\).
	On the complement put \(X'=qz\), \(X=qn'\).
	Its absolute value is at most
	\[
		Cq^{-1-\sigma}\int_{|z|>1/2}
		\big(|n'-z|^{-1}+1\big)|z|^{-3-\sigma}\,dz .
	\]
	The integral is independent of \(n'\in S^2\) by rotation and is finite at \(n'\) and at infinity since \(\sigma>0\).
	Interior estimates on annuli give the same decay with derivatives.
\end{proof}

We now compare the flux on a large sphere in the instanton with the flux on the two faces of a thin slab in the exterior.
The calculation is on the double cover, where there is a single inner boundary at the level in question.

\begin{lemma}\label{lem:transmission}
	The exterior limit in \eqref{eq:limits} satisfies the derivative condition in \eqref{eq:jump} at every level.
\end{lemma}

\begin{proof}
	Fix \(j\), and put \(H=H_j\), \(H_N=H_{j,N}\), \(\mu=\mu_j\).
	In this proof brackets denote the jump at \(t_j\).
	We integrate over \(\Omega_j(Q,b')\) with flat volume divided by \(\rho_j=A_j\ell_j\).

	\emph{A boundary formula.}
	Every component of \(\mathcal L_H\) is a sum of terms \(c^{ab}\partial_a\partial_b w_0\) with constant coefficients, where \(w_0\) is one component of \(k\) or \(u\).
	On a closed boundary assign to this term the flux \(\int c^{ab}n_a\partial_b w_0\,dA_\delta\).
	It depends only on the first derivatives there.
	In particular the flux of prescribed smooth data on a collar can be computed using any smooth extension to the interior.
	Indeed the difference of two extensions has support away from the boundary and its second derivatives integrate to zero.
	This argument requires no gauge condition on the error terms.

	Let \(I_{\rm out}\) be the sum of the fluxes on \(\tau=\pm b'\), with normals \(\pm\partial_\tau\), and \(I_{\rm in}\) the flux pointing away from the centre of the ball.
	Use the data \(H_N,\bg-\delta,v_N-H_N\) and divide by \(\rho_j\).
	The normal of the punctured region on the inner sphere points towards the centre (see Figure~\ref{fig:flux}).
	All period faces cancel.
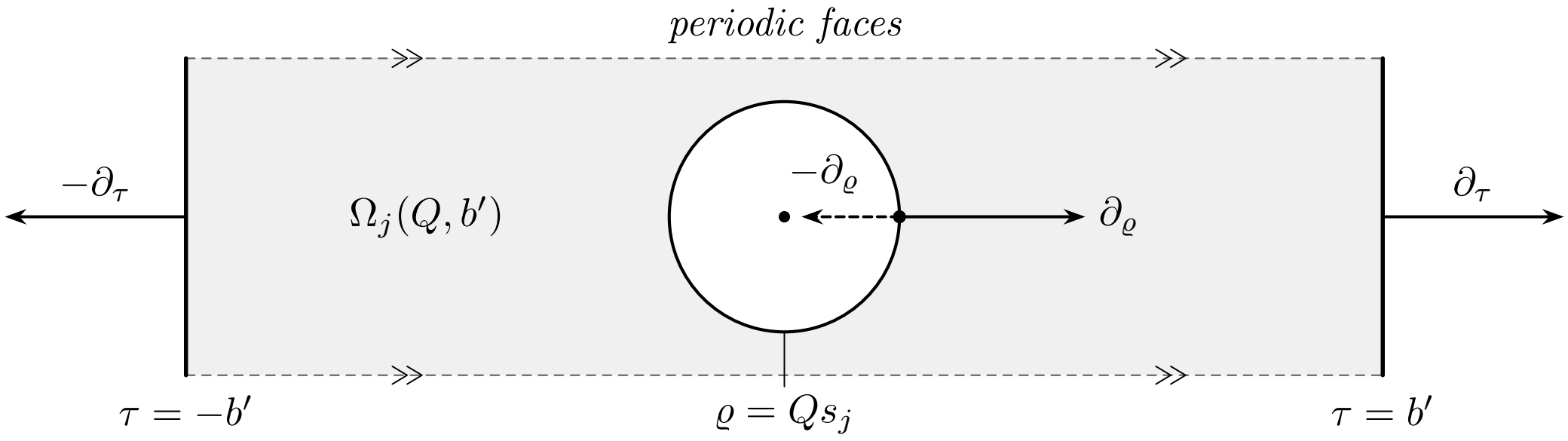
\begin{figure}[htbp]
\centering
\begin{tikzpicture}[ht diagram]
  \fill[black!6] (-5.25,-1.39) rectangle (5.25,1.39);
  \foreach \y in {-1.39,1.39}{
    \draw[ht guide] (-5.25,\y) -- (5.25,\y);
    \foreach \x in {-3.35,3.35}{
      \draw[ht fine] (\x-.09,\y-.078) -- (\x+.04,\y) -- (\x-.09,\y+.078);
      \draw[ht fine] (\x+.04,\y-.078) -- (\x+.17,\y) -- (\x+.04,\y+.078);
    }
  }
  \node[above=2pt] at (0,1.39) {\itshape periodic faces};
  \draw[ht heavy] (-5.25,-1.39) -- (-5.25,1.39);
  \draw[ht heavy] (5.25,-1.39) -- (5.25,1.39);
  \draw[->,line width=.75pt] (-5.25,0) -- node[above=2pt] {$-\partial_\tau$} (-6.84,0);
  \draw[->,line width=.75pt] (5.25,0) -- node[above=2pt] {$\partial_\tau$} (6.84,0);
  \node[below=3.2pt] at (-5.25,-1.39) {$\tau=-b'$};
  \node[below=3.2pt] at (5.25,-1.39) {$\tau=b'$};
  \node at (-3.14,0) {$\Omega_j(Q,b')$};
  \draw[fill=white,line width=.78pt] (0,0) circle[radius=1.01];
  \node[ht point,minimum size=2.4pt] at (0,0) {};
  \node[ht point,minimum size=2.8pt] at (1.01,0) {};
  \draw[->,line width=.77pt] (1.01,0) -- (2.64,0) node[right=1.5pt] {$\partial_\varrho$};
  \draw[->,line width=.72pt,dash pattern=on 2.1pt off 1.35pt]
    (1.01,0) -- (.15,0);
  \node at (.35,.37) {$-\partial_\varrho$};
  \draw[ht fine] (0,-1.01) -- (0,-1.49);
  \node[below=3.2pt] at (0,-1.39) {$\varrho=Qs_j$};
\end{tikzpicture}
\caption{The outward flux \(I_{\rm out}-I_{\rm in}\) across \(\partial\Omega_j(Q,b')\).}
\label{fig:flux}
\end{figure}

	\emph{Estimate of the difference.}
	The sources are supported outside this region.
	By \eqref{eq:linear}, \eqref{eq:norm} and \eqref{eq:sum} the normalized integral of \(|2\lin_{\bg}v_N|\) is at most \(C\delta_N(Q^{1-\beta}+(b')^{\beta-1})\).
	For fixed \(Q,b'\) this tends to zero by \eqref{eq:contradiction}.

	By \eqref{eq:linop} the difference between \(2\lin_{\bg}v_N\) and \((\bn^*\bn-2\Rmact_{\bg})v_N\) is \(E(\bg)\circ v_N+v_N\circ E(\bg)\).
	This is \(O(R^{-2}w^{-2})\) by Lemma~\ref{lem:defect}.
	Replacing the latter operator applied to \(v_N\) by \(\mathcal L_{H_N}(\bg-\delta,v_N-H_N)\) costs at most
	\[
		C R^{-2}\big(w^{-2}+w^{-1-\sigma}\big).
	\]
	Indeed \eqref{eq:precision} controls the terms quadratic in the metric perturbation.
	Each remaining term contains this perturbation and the difference \(v_N-H_N\), possibly differentiated.
	Their scaled derivatives are controlled by \eqref{eq:precision} and \eqref{eq:common}.
	Here one must use the actual average \(H_N\) before passing to the limit.
	Integrating the preceding errors by \eqref{eq:sum} gives
	\begin{equation}\label{eq:fluxdifference}
		\limsup_{N\to\infty}|I_{\rm out}-I_{\rm in}|
		\leq C\big(Q^{-1}+Q^{-\sigma}+b'+(b')^\sigma\big).
	\end{equation}

	\emph{The inner sphere.}
	First let \(N\to\infty\) with \(Q\) fixed.
	In model coordinates the limiting metric perturbation is \(FD+O_\infty(q^{-2})\).
	The remainder contributes \(O(Q^{-1})\) to the flux per unit \(Y\)-length, since only first derivatives occur.
	For \(FD,u\) this flux is exactly \(\int_{q<Q}P\,dX\) by the divergence theorem, with the smooth extensions of Lemma~\ref{lem:flux}.
	The omitted tail is \(O(Q^{-\sigma})\).
	In physical units the transverse area acquires a factor \(s_j^2\), the derivative a factor \(s_j^{-1}\), and the circle length \(\ell_j\) cancels that in \(\rho_j\).
	Consequently \eqref{eq:greenmatch} gives
	\[
		\lim_{Q\to\infty}\lim_{N\to\infty}I_{\rm in}
		=\frac{s_j}{A_j}\,8\pi\mathfrak m_j J_H=2\mu J_H ,
	\]
	where \(s_j/A_j\) is independent of \(N\).

	\emph{The outer faces.}
	In the limit on each side, \eqref{eq:outer} gives \(g_0-\delta=\tau M_j-\mu|\tau|D+O(\tau^2)\).
	At \(\tau=\pm b'\) the smooth one-sided Taylor remainders contribute \(O(b')\) to the flux.
	The affine term has equal derivatives on the two sides.
	The derivatives of \(-\mu|\tau|\) are \(-\mu\) on the right and \(\mu\) on the left.
	All limiting coefficients depend only on \(\tau\).
	Hence the metric term in \eqref{eq:LH} acts on a scalar \(F(\tau)\) as \(F''(\tau)\mathcal Q_H(E_{00})\), with \(E_{00}=e_0\otimes e_0\).
	The outward normals at the two faces have opposite signs, so the flux is the difference of the first derivatives, giving
	\[
		\lim_{b'\downarrow0}\lim_{N\to\infty} I_{\rm out}
		=-[\partial_\tau v]-2\mu\mathcal Q_H(E_{00}).
	\]
	Here \(v\) is in the coordinate frame.
	Since \(\wh v=g_0^{-1/2}v g_0^{-1/2}\), \(g_0|_{\tau=0}=I\) in these coordinates and \(dt/d\tau=1\) at the level,
	\[
		[\partial_t\wh v]=[\partial_\tau v]-\frac12\big([\partial_\tau g_0]H+H[\partial_\tau g_0]\big)
		=[\partial_\tau v]+2\mu C_H .
	\]

	\emph{Comparison.}
	Letting \(Q\to\infty\) and \(b'\downarrow0\) in \eqref{eq:fluxdifference} gives
	\[
		[\partial_t\wh v]=-2\mu\big(\mathcal Q_H(E_{00})-C_H+J_H\big).
	\]
	To evaluate the right hand side, the first row of \(HD\) in \eqref{eq:block} is \((H_{00},0,0,-H_{03})\).
	Thus \(E_{00}HD+DHE_{00}=2H_{00}E_{00}-H_{03}U_{03}\).
	Equations \eqref{eq:LH} and \eqref{eq:fluxmodel} now give
	\[
		\begin{aligned}
			\mathcal Q_H(E_{00})-C_H&=H_{00}D+(e-2H_{00})E_{00}+H_{03}U_{03},\\
			J_H&=-\frac e2D-H_{03}U_{03}.
		\end{aligned}
	\]
	The mixed terms cancel.
	The sum is \((H_{00}-e/2)(D-2E_{00})\).
	As \(2E_{00}-D=\eta\) and \(2H_{00}-e=\eta:H\), this proves \eqref{eq:jump}.
\end{proof}

\begin{proof}[Proof of Theorem~\ref{thm:inverse}]
	Pass to the limit in the last \(m\) components of \eqref{eq:linear} on the fixed supports of \(d\psi_i\).
	After cancellation of the common factor \(1/2\) from the quotient we obtain \eqref{eq:pilim}.
	By \eqref{eq:limitends} and Lemma~\ref{lem:transmission}, both conditions in \eqref{eq:jump} hold.
	Proposition~\ref{prop:vanish} gives \(v=0\) and \(c=0\).
	Hence all \(H_i\) vanish.
	By Lemma~\ref{lem:flux}, \(v_i^*=O_\infty(q^{-1-\sigma})\).
	Since \(1<1+\sigma<2\), we may now apply \eqref{eq:corebianchi} and Proposition~\ref{prop:kernel} to obtain \(v_i^*=\lambda_i h_i\).
	Passing to the limit in \(\cA_i(v_N)\to0\) gives \(\lambda_i\Gamma_i=0\), so all the model limits vanish.

	For a sequence of points with \(w\to\infty\), \eqref{eq:common} and \(H_{i,N}\to0\) imply \(v_N\to0\) there.
	If \(w\) stays bounded, a subsequence lies in fixed compact charts of a rescaled filling or of the exterior, with the same conclusion.
	Thus \(\|v_N\|_\infty\to0\).
	As \(b_N,c_N\to0\), \eqref{eq:linear} gives \(\|\lin_{\bg}v_N\|_{\cY}\to0\).
	Estimate \eqref{eq:basic} contradicts \eqref{eq:contradiction}.

	For fixed \(N\), \eqref{eq:linop} makes \(\lin_{\bg}\) elliptic and formally self-adjoint on the closed manifold.
	Its restriction to invariant sections has index zero.
	Indeed, circle averaging shows that an invariant right hand side orthogonal to the invariant kernel is orthogonal to the full kernel.
	The Fredholm alternative gives a solution, and its circle average is an invariant solution.
	Elliptic regularity gives the assertion in the indicated H\"older spaces.
	The operator \(\trans\) differs from \(\lin_{\bg}\oplus\Id_{\R^{2m}}\) by a finite rank operator.
	Injectivity from \eqref{eq:inverse} therefore gives surjectivity as well.
\end{proof}

\section{Existence of the Einstein metrics}\label{sec:nonlin}

Theorem~\ref{thm:inverse} allows us to solve \eqref{eq:aug} by contraction.
We then use the contracted Bianchi identity to eliminate the axial errors.

Write \(x=(v,c,b)\) and \(\mathcal N(x)=\cF(x)-\cF(0)-\trans x\).
The only loss in estimating the derivative of \(\mathcal N\) will be the difference of the two exponents in \eqref{eq:norm}.
Indeed \(w\leq(2r)^{-1}\) on a collar and \(\beta-\sigma=2\theta\), so that \(w^{\beta-\sigma}\leq Cb_s^{-4\theta}\).
On the ball \(\|x\|\leq\varepsilon_0\) in the domain of \(\trans\), for sufficiently small \(\varepsilon_0\) independent of \(N\), one has
\begin{equation}\label{eq:loss}
	\|\mathcal N'(x)\|\leq C\varepsilon_0\,s^{-(\beta-\sigma)/2}
	=C\varepsilon_0\,b_s^{-4\theta}.
\end{equation}
Indeed the difference of the connections is \(C^a{}_{ij}=\tfrac12 g^{al}(\bn_i v_{jl}+\bn_j v_{il}-\bn_l v_{ij})\).
Keeping the order of derivatives gives
\[
	\begin{aligned}
		(\Ric_g-\Ric_{\bg})_{ij}
		&=\bn_a C^a{}_{ij}-\bn_j C^a{}_{ai}
		+C^a{}_{ab}C^b{}_{ij}-C^a{}_{jb}C^b{}_{ai},\\
		((\delta_g^*-\delta_{\bg}^*)\xi)_{ij}&=-C^a{}_{ij}\xi_a .
	\end{aligned}
\]
There are only two kinds of product to estimate.
The connection difference is linear in \(\bn v\), with coefficient \(g^{-1}\).
If the derivative of \(C\) falls on \(\bn v\), subtraction of the linear part leaves the coefficient \(g^{-1}-\bg^{-1}\).
If it falls on \(g^{-1}\), there are two first derivatives.
Indeed
\[
	g^{-1}-\bg^{-1}=-g^{-1}v\bg^{-1},\qquad
	\bn g^{-1}=-g^{-1}(\bn v)g^{-1}.
\]
The quadratic terms are therefore contractions of \(v\otimes\bn^2v\) and \(\bn v\otimes\bn v\) with smooth algebraic coefficients.
The gauge term has the same form, apart from the terms supported on \(\operatorname{supp}d\psi_i\).
In this computation we did not commute two derivatives, which would introduce a curvature term.

For an increment \((v',c',b')\) of norm at most one, \(|v'|_{0,\gamma;p}\leq C\) by the first derivative and uniform connection bounds.
After differentiation of the remainder every term contains at least one differentiated tensor, or a factor supported in the fixed exterior from \(d\psi_i\).
For clarity, write \(D_1=R\bn\), \(D_2=R^2\bn^2\) in the local estimate, with \(R\) fixed at the centre of the chart.
In the local \(C^{0,\gamma}\) norm, the products with one increment have bounds
\[
	\begin{aligned}
		|v'|\,|D_2v|+|v|\,|D_2v'|&\leq C\varepsilon_0 w^{-\sigma},\\
		|D_1v'|\,|D_1v|&\leq C\varepsilon_0 w^{-2\sigma}.
	\end{aligned}
\]
If the increment falls on an algebraic coefficient it leaves two factors of the original unknown, giving the same bounds with \(\varepsilon_0^2\) in place of \(\varepsilon_0\).
The term involving \(\Psi c\) is \(O(\varepsilon_0)\) after variation on its support, where the weights are bounded.
On multiplying by \(w^\beta\) the largest remaining power is \(w^{\beta-\sigma}\).
This proves \eqref{eq:loss} for the first component.

The component \(\cA(v)\) is linear.
For the remaining component the integrand contains \(d\psi_i\), supported where the two weights are bounded above and below.
The first variations of the metric factors are
\[
	(g^{-1})'=-g^{-1}v'g^{-1},\qquad
	(dV_g)'=\frac12(\tr_g v')\,dV_g.
\]
Each term in the derivative of the nonlinear remainder therefore contains a factor of size \(O(\varepsilon_0)\) on this support.
The support has volume \(O(s^2)\), which cancels the factor \(s^{-2}\) in \eqref{eq:source}.

\begin{proposition}\label{prop:augsolve}
	For all sufficiently large even \(N\) there is a solution of \eqref{eq:aug} with \(g=\bg+v\) smooth and invariant and
	\begin{equation}\label{eq:rate}
		\|v\|_{\cX}+|c|+|b|\leq C b_s^{1-\theta}.
	\end{equation}
	On each \(\neck'_i\) there is a constant matrix \(G_{i,N}=\delta+O(b_s^{1-\theta})\) such that
	\begin{equation}\label{eq:refined}
		g=G_{i,N}+k_0+O_{2,R}\big(w^{-2}+\epsilon_s w^{-1}\big),\qquad
		\epsilon_s=b_s^{1-3\theta}.
	\end{equation}
	On compact subsets of the unwrapped exterior and of the rescaled fillings the metrics converge smoothly to \(g_0\) and \(g_{*i}\), respectively.
\end{proposition}

\begin{proof}
	\emph{The fixed point.}
	By Theorem~\ref{thm:inverse} and Lemma~\ref{lem:defect}, the map
	\[
		x\longmapsto-\trans^{-1}\big((E(\bg),0,0)+\mathcal N(x)\big)
	\]
	takes zero into the ball of radius \(\varepsilon_0/2\) for \(\varepsilon_0=C_0b_s^{1-\theta}\) with \(C_0\) sufficiently large.
	Since \((1-\theta)-4\theta=1-5\theta>0\), \eqref{eq:loss} bounds its Lipschitz constant on the ball of radius \(\varepsilon_0\) by \(C b_s^{1-5\theta}<1/2\) for large \(N\).
	It is therefore a contraction into the ball of radius \(\varepsilon_0\).

	\emph{Regularity.}
	The first equation in \eqref{eq:aug} has principal symbol a small perturbation of the positive scalar symbol of \(\lin_{\bg}\) in the scaled charts.
	The fixed point gives a positive metric, smooth by quasilinear elliptic regularity for each \(N\).
	On compact subsets of the exterior and the rescaled fillings the metrics converge in \(C^{2,\gamma}\) to the respective models, by \eqref{eq:rate}.
	The convergence is smooth there by interior estimates, since the rescaled source coefficients \(b_j,c_j\) tend to zero.

	\emph{The constant part of the correction.}
	At the torus scale the leading perturbation of the flat metric has size \(r=b_s^2\).
	The bound \(O(b_s^{1-\theta})\) on \(\|v\|_\infty\) is larger.
	The constant part of the correction has zero coordinate derivatives, however, so we need only improve the bound on its oscillation.
	Apply \eqref{eq:osc} to \(v\), enlarging the annuli once, with \(L=2\lin_{\bg}\).
	The first component of the fixed point equation gives
	\[
		\|\lin_{\bg}v\|_{\cY}
		\leq \|E(\bg)\|_{\cY}+C(|b|+|c|)+C\varepsilon_0^2 b_s^{-4\theta}
		\leq C' b_s^{1-\theta}.
	\]
	Here we used \eqref{eq:source}, the fixed support of \(\Hess_{\bg}\psi_i\), \eqref{eq:loss} and \eqref{eq:rate}.
	Hence \(v-[v]_r=O_{2,R}(b_s^{1-\theta}w^{-\sigma})\).
	Take \(G_{i,N}=\delta+[v]_r\).
	Since
	\[
		b_s^{1-\theta}w^{1-\sigma}\leq b_s^{1-\theta-2\theta}=b_s^{1-3\theta},
	\]
	equation \eqref{eq:precision} proves \eqref{eq:refined}.
\end{proof}

Let \(g\) be the metric given by Proposition~\ref{prop:augsolve}.
We use \(g\) for duals, inner products and volume elements unless otherwise indicated.
Since \(K_N=s^{-1}\partial_y\) is Killing, adding a constant multiple of \(K_N^\flat\) to \(\xi\) leaves \(\delta_g^*\xi\) unchanged.
Choose a nonzero smooth \(\kappa_1\geq0\) supported in a compact subinterval of \((0,t_1)\) and put
\[
	\omega=\xi-\frac{\int\kappa_1\,\xi(K_N)\,dV_g}{\int\kappa_1\,|K_N|_g^2\,dV_g}K_N^\flat .
\]
The denominator is positive, and \(\Pi_g(K_N^\flat)=0\) because \(K_N\psi_i=0\).
Applying \(2B_g\) to the first equation of \eqref{eq:aug}, and using \(B_g E(g)=0\) and \(2B_g\delta_g^*=\cJ_g\), we obtain
\begin{equation}\label{eq:vector}
	\cJ_g\omega=2B_g(\src b),\qquad \Pi_g(\omega)=0,\qquad
	\int\kappa_1\,\omega(K_N)\,dV_g=0,\qquad \delta_g^*\omega=\delta_g^*\xi .
\end{equation}
Put \(\normd=\|\omega\|_\infty+\sum_i|b_i|/s_i\).
We shall estimate the errors relative to \(\normd\), which may itself be arbitrarily small.

\begin{lemma}\label{lem:vector}
	Along any sequence with \(\normd>0\) and \(N\to\infty\), the forms \(\alpha_N=\omega/\normd\) converge to zero in \(C^2_{\rm loc}\) on the unwrapped exterior.
	On each \(\neck_i\) we have
	\begin{equation}\label{eq:vecosc}
		\alpha_N=A_{i,N}+O_{2,R}(w^{-\sigma}),\qquad A_{i,N}\longrightarrow0
	\end{equation}
	for constant one-forms \(A_{i,N}\).
\end{lemma}

\begin{proof}
	By \eqref{eq:refined} and the vanishing of the source on each neck, Lemma~\ref{lem:osc} gives the expansion in \eqref{eq:vecosc} with \(A_{i,N}\) bounded.

	We spell out the scaling of the right hand side.
	On the \(i\)-th instanton put \(\wh g_{i,N}=s_i^{-2}\jmath_i^*g\), \(\alpha_{i,N}^*=s_i^{-1}\jmath_i^*\alpha_N\).
	For a constant \(a>0\), a metric \(g'\), a fixed one-form \(\beta_0\) and a fixed covariant two-tensor \(h_0\),
	\[
		\cJ_{a^2g'}\beta_0=a^{-2}\cJ_{g'}\beta_0,\qquad
		B_{a^2g'}h_0=a^{-2}B_{g'}h_0.
	\]
	Both identities use one inverse metric and the unchanged connection.
	Consequently \(\jmath_i^*(\cJ_g\alpha_N)\) has a factor \(s_i^{-1}\), whereas \(\jmath_i^*B_g(\src_i)\) has a factor \(s_i^{-2}\).
	Equation \eqref{eq:vector} becomes
	\begin{equation}\label{eq:vmodel}
		\cJ_{\wh g_{i,N}}\alpha_{i,N}^*
		=2\frac{b_i}{s_i\normd}\,B_{\wh g_{i,N}}(\chi_i h_i).
	\end{equation}
	The coefficient \(b_i/(s_i\normd)\) is bounded by one.
	This is the reason for including \(1/s_i\) in the definition of \(\normd\).
	We may take limits on compact subsets of the exterior and of all the rescaled fillings, passing also to limits of the constants.
	At this point no vanishing of the coefficients \(b_i/(s_i\normd)\) is assumed.

	\emph{The radial component.}
	As in \eqref{eq:limitends} the exterior limit has matching one-sided values at each level and is smooth at the disk centres.
	Translation invariance and the half-turn give
	\[
		\alpha_\infty=a(t)\,dt+F_0(t)K^\flat,\qquad K=\partial_{u_3},\qquad |K|_{g_0}=k(t).
	\]
	At the level \(t_i\), \(K^\flat=k(t_i)\,dy_i\) on both sides.
	Hence \(a,F_0\) are continuous.
	Reflection of \(u_3\) separates the two equations in \(\cJ_{g_0}\alpha_\infty=0\).
	We obtain \(a\in\cR\), and the limit of \(\Pi_g(\alpha_N)=0\) gives \(a=0\) by \eqref{eq:testmatrix}.

	\emph{The circle component.}
	Since \(\cJ_{g_0}K^\flat=0\) and \(\nabla_{\partial_t}K=S_3K\), the product rule for the rough Laplacian gives the coefficient \(-F_0''-(H+2S_3)F_0'\) of \(K^\flat\).
	Since \(H+2S_3=(\log(\wh\rho k^2))'\), the equation is
	\begin{equation}\label{eq:circle}
		(\wh\rho\, k^2 F_0')'=0
	\end{equation}
	on each open interval.

	Fix any one of the intervals.
	Take a smooth function \(\phi\) increasing from zero to one with derivative supported in a compact subinterval of it.
	Extend \(\phi\) by zero to the left and one to the right, including on the corresponding fillings.
	Then \(\delta_g^*(\phi K_N^\flat)=0\) near every source.
	By self-adjointness of \(\cJ_g\), \eqref{eq:vector} and \(B_g=-\divg_g\cH_g\), on the closed manifold we have
	\[
		\begin{aligned}
			\int\ip{\alpha_N}{\cJ_g(\phi K_N^\flat)}\,dV_g
			&=\int\ip{\cJ_g\alpha_N}{\phi K_N^\flat}\,dV_g\\
			&=\frac2{\normd}\int\ip{\cH_g(\src b)}{\delta_g^*(\phi K_N^\flat)}\,dV_g=0 .
		\end{aligned}
	\]
	For a Killing field \(\cJ_g K_N^\flat=0\).
	The product rule therefore gives
	\[
		\cJ_g(\phi K_N^\flat)=-(\Delta_g\phi)K_N^\flat-2\nabla_{\nabla^g\phi}K_N^\flat ,
	\]
	which has support in a fixed regular strip.
	Divide the integral by \(s^2\), pass to the limit and cancel the factor \(1/2\) from the quotient.
	Since \(\Delta_{g_0}\phi=\phi''+H\phi'\), the coefficient of \(K^\flat\) in the limit is \(-\phi''-(H+2S_3)\phi'\).
	Pairing with \(F_0 K^\flat\) contributes the factor \(F_0 k^2\).
	We obtain
	\[
		0=-\int F_0(\wh\rho k^2\phi')'\,dt
		=\int \wh\rho k^2 F_0'\phi'\,dt .
	\]
	By \eqref{eq:circle} the last integral is the constant flux on the chosen interval times \(\int\phi'\,dt=1\).
	It follows that every such flux vanishes.
	The different end values of \(\phi\) are essential here, since a test function of compact support in the interval would give zero for any constant flux.

	By continuity \(F_0\) is a single constant.
	Dividing the orthogonality condition in \eqref{eq:vector} by \(s^2\normd\) and passing to the limit now gives \(F_0\int\kappa_1 k^2\wh\rho\,dt=0\), so \(F_0=0\).
	This proves \eqref{eq:vecosc} and vanishing on the exterior for every convergent subsequence.
\end{proof}

It remains to rule out the errors in the axial directions.
For this we extend the axial translation on each filling to a test field on \(M_N\).

\begin{proposition}\label{prop:obst}
	For all sufficiently large even \(N\), the solution in Proposition~\ref{prop:augsolve} satisfies \(b=0\) and \(\delta_g^*\xi=0\).
	In particular \(\Ric(g)=3g\).
\end{proposition}

\begin{proof}
	Suppose to the contrary that \(\normd>0\) along a subsequence.
	Take further subsequences on which all \(\zeta_i=\lim b_i/(s_i\normd)\) exist and the \(\alpha_{i,N}^*\) converge on compact subsets.
	For \(q\) fixed on the \(i\)-th end we have \(w^{-1}\to(1+\gamma_i^2 q^2)^{-1/2}\).
	By \eqref{eq:vecosc} the limit satisfies \(\alpha_i^*=O(q^{-\sigma})\).
	Interior estimates in \eqref{eq:vmodel} give \(\alpha_i^*=O_\infty(q^{-\sigma})\) outside the fixed source.

	\emph{An axial test field.}
	Fix a level \(i\).
	We use the same inner radius \(a_s=s^{3/4}\) as in Section~\ref{sec:approx} (see Figure~\ref{fig:gluing}).
	The marking \eqref{eq:mark} gives \(\jmath_i^*\partial_\tau=s_i^{-1}e_0\).
	Take a smooth cutoff \(\chi\) equal to one on \([0,1]\) and zero on \([2,\infty)\).
	Define \(Z_i\) on the filling by \(\jmath_i^* Z_i=s_i^{-1}W_i\) up to \(\varrho=a_s\).
	On the end use \eqref{eq:mark} to write \(W_i=e_0+V_i\).
	On \(a_s\leq\varrho\leq2a_s\) put
	\[
		Z_i=\partial_\tau+\chi(\varrho/a_s)\widehat V_i,\qquad
		\widehat V_i=(\jmath_i)_*(s_i^{-1}V_i),
	\]
	where the marking extends \(\jmath_i\) over the transition annulus.
	Indeed \(2a_s\ll r\), so a single lift of the pole suffices there.
	Continue \(Z_i\) by \(\partial_\tau\) and cut it off on fixed exterior strips on either side of \(t_i\).
	The half-turn fixes the axis.
	Thus \(Z_i\) descends, and its support misses all other fillings.
	Since \(a_s/s_i\to\infty\), the field agrees with \(s_i^{-1}W_i\) in model coordinates on every fixed truncation for large \(N\).

	Since \(\cH_g E(g)\) is divergence-free, integration by parts on the closed manifold, followed by \eqref{eq:aug} and \eqref{eq:vector}, gives
	\begin{equation}\label{eq:testZ}
		\int_{M_N}\ip{\cH_g(\src b)}{\Lie_{Z_i}g}_g\,dV_g
		=\int_{M_N}\ip{\cH_g\delta_g^*\omega}{\Lie_{Z_i}g}_g\,dV_g .
	\end{equation}
	There is just one term on the left.
	On the support of this term \(\jmath_i^*(\Lie_{Z_i}g)=s_i\Lie_{W_i}\wh g_{i,N}\).
	In dimension four the inner product of two fixed covariant two-tensors times the volume element is unchanged by constant rescaling, as is \(\cH_g\).
	Since \(h_i=\Lie_{W_i}g_{*i}\) is trace-free, the left side is
	\begin{equation}\label{eq:leftZ}
		s_i b_i\int_{X_i}
		\ip{\cH_{\wh g_{i,N}}(\chi_i h_i)}{\Lie_{W_i}\wh g_{i,N}}_{\wh g_{i,N}}\,dV_{\wh g_{i,N}}
		=s_i b_i\big(\Gamma_i+o_N(1)\big).
	\end{equation}
	In particular the error here still has the factor \(b_i\).

	Divide \eqref{eq:testZ} by \(s^2\normd\).
	By \eqref{eq:leftZ} the left hand side tends to
	\[
		\lim_{N\to\infty}\frac{s_i^2}{s^2}\frac{b_i}{s_i\normd}\big(\Gamma_i+o_N(1)\big)
		=\gamma_i^2\zeta_i\Gamma_i .
	\]
	On the right we are left with \(s^{-2}\int\ip{\cH_g\delta_g^*\alpha_N}{\Lie_{Z_i}g}_g\,dV_g\).
	Let \(Q\geq Q_0\) exceed the radii of the source supports, and fix \(0<b'<t_0\).
	These two numbers serve only to divide the integral.
	The test field is independent of them.

	\emph{The neck.}
	We first prove the uniform bound
	\[
		R|\Lie_{Z_i}g|\leq Cw^{-1}\qquad\text{on }\Omega_i(Q,b').
	\]
	The constant matrix \(G_{i,N}\) in \eqref{eq:refined} has zero coordinate derivatives.
	Equations \eqref{eq:precision} and \eqref{eq:refined} therefore give \(R|\partial g|\leq Cw^{-1}\).
	In physical coordinates the components of \(\widehat V_i\) equal those of \(V_i\) evaluated at scale \(s_i\).
	On \(Qs_i<\varrho\leq 2a_s\), \eqref{eq:translations} yields
	\[
		|\widehat V_i|\leq C s_i/\varrho,\qquad
		|\partial\widehat V_i|\leq C s_i/\varrho^2 .
	\]
	In the transition annulus \(R\asymp\varrho\asymp a_s\).
	The term from the derivative of the cutoff is bounded by
	\[
		R|\partial\chi(\varrho/a_s)|\,|\widehat V_i|
		\leq C\frac{R}{a_s}\frac{s_i}{\varrho}
		\leq C'\frac{s}{R}.
	\]
	The other term satisfies \(R\chi|\partial\widehat V_i|\leq C s/R\) since \(R\asymp\varrho\) wherever \(\chi\ne0\) in \(\Omega_i(Q,b')\).
	For \(\varrho>2a_s\) the components of \(Z_i\) are constant on the neck.
	Hence \(|Z_i|\leq C\) and \(R|\partial Z_i|\leq C s/R\) throughout the region.
	The coordinate formula for the Lie derivative gives the asserted bound, since \(s/R\leq w^{-1}\).

	By \eqref{eq:vecosc}, \(R|\nabla^g\alpha_N|\leq Cw^{-\sigma}\).
	Here the covariant derivative of the bounded constant part costs at most \(C R^{-1}w^{-1}\).
	Using \eqref{eq:sum} with \(\lambda=1+\sigma\), we obtain
	\[
		s^{-2}\int_{\Omega_i(Q,b')}
		\big|\ip{\cH_g\delta_g^*\alpha_N}{\Lie_{Z_i}g}_g\big|\,dV_g
		\leq C s^{-2}\int_{\Omega_i(Q,b')}R^{-2}w^{-1-\sigma}\,dV_g
		\leq C'\big(Q^{-\sigma}+(b')^\sigma\big).
	\]

	\emph{The exterior and the filling.}
	Where \(|\tau|\geq b'\) on the support of the field, \(\alpha_N\to0\) locally in \(C^1\), the Lie derivative of \(g\) is bounded and the volume is \(O(s^2)\).
	This contribution tends to zero.
	For fixed \(Q\) we have \(Qs_i<a_s\) for all large \(N\).
	On \(q\leq Q\) the two tensors in the pairing pull back to
	\[
		\jmath_i^*(\delta_g^*\alpha_N)=s_i\delta_{\wh g_{i,N}}^*\alpha_{i,N}^*,\qquad
		\jmath_i^*(\Lie_{Z_i}g)=s_i\Lie_{W_i}\wh g_{i,N}.
	\]
	The two factors \(s_i\) give \(s_i^2/s^2=\gamma_i^2\) after normalization.
	In the limit \(\Lie_{W_i}g_{*i}=h_i\), and \(\cH_{g_{*i}}h_i=h_i\) since \(U_{\rm ax}\) is harmonic.
	Using the symmetry of \(\cH\) and then \(\divg_{g_{*i}}h_i=0\), the limit of this integral is
	\[
		\gamma_i^2\int_{q\leq Q}\ip{\delta_{g_{*i}}^*\alpha_i^*}{h_i}\,dV_{g_{*i}}
		=\gamma_i^2\int_{q=Q} h_i(n,(\alpha_i^*)^\sharp)\,dA_{g_{*i}},
	\]
	where \(n\) is the outward unit normal.
	The area is \(O(Q^2)\) and \(h_i=O(Q^{-2})\), giving a bound \(C Q^{-\sigma}\).

	It follows from \eqref{eq:testZ} and \eqref{eq:leftZ}, first letting \(N\to\infty\) for fixed \(Q,b'\), that
	\[
		\gamma_i^2\Gamma_i|\zeta_i|\leq C\big(Q^{-\sigma}+(b')^\sigma\big).
	\]
	Now let \(Q\to\infty\) and \(b'\downarrow0\).
	We obtain \(\zeta_i=0\) for each \(i\).

	\emph{Conclusion.}
	Now \eqref{eq:vmodel} shows that each limit \(\alpha_i^*\) is rough harmonic.
	Since \(\alpha_i^*=O(q^{-\sigma})\), the maximum principle applied to \(|\alpha_i^*|^2\) gives \(\alpha_i^*=0\).
	Together with Lemma~\ref{lem:vector}, this gives \(\|\alpha_N\|_\infty\to0\).
	Indeed points with bounded \(w\) lie in fixed compact charts after passing to a subsequence and rescaling if necessary, and at points where \(w\to\infty\) we use \eqref{eq:vecosc}.
	We have reached a contradiction to
	\[
		1=\|\alpha_N\|_\infty+\sum_i\frac{|b_i|}{s_i\normd}
		\longrightarrow 0+\sum_i|\zeta_i|=0 .
	\]
	Thus \(\normd=0\) for large \(N\), so \(b=0\) and \(\xi\) is a constant multiple of \(K_N^\flat\).
	Equation \eqref{eq:aug} reduces to the Einstein equation.
\end{proof}

The separation of the levels permits independent tests of the axial translations, with the outer cutoffs on fixed exterior strips.
We do not need \(c_i=0\) for finite \(N\).

\begin{proof}[Proof of Theorem~\ref{thm:main}]
	Fix a list of fillings as in Section~\ref{sec:top} and identify each \(M_N\) with \(M\).
	By Propositions~\ref{prop:augsolve} and~\ref{prop:obst}, \(M\) carries a smooth invariant metric \(g_N\) with \(\Ric(g_N)=3g_N\) for every sufficiently large even \(N\).

	\emph{Volume.}
	Recall that \(d=N^2+1,\ s=d^{-1}\) and \(b_s=s^{1/4}\).
	By \eqref{eq:Vzero} the initial volume is \(V_0=s^2\Mass_0/6\).
	The factors \(1/2\) and \(1/3\) come from the quotient and the identity \(3\int_0^L\rho\,dt=\Mass\), respectively.

	Each removed strip \(|\tau|<2b_s\) has width \(O(b_s)\) in the \(t\)-coordinate since \(dt/d\tau=\rho/\rho_i\) tends to one at the level.
	Its volume is \(O(s^2b_s)\) by \(\rho=s^2\wh\rho\).
	In the replacement, the region outside a fixed truncation of the instanton has metric uniformly comparable to the flat metric in the physical coordinates.
	Its volume is bounded by
	\[
		C b_s A_i\ell_i=C b_s\rho_i=O(s^2 b_s),
	\]
	by \eqref{eq:lattice} and \eqref{eq:mark}.
	The fixed truncation has volume \(O(s_i^4)=O(s^4)\).
	Since \(m\) is fixed, this proves
	\[
		\big|\Vol(M,\bg)-V_0\big|\leq C(s^2b_s+s^4)\leq C' s^2 b_s.
	\]

	By \eqref{eq:rate} the eigenvalues \(\lambda_j\) of \(\bg^{-1}v\) have absolute value at most \(C b_s^{1-\theta}\).
	Hence
	\[
		\frac{dV_{g_N}}{dV_{\bg}}
		=\prod_{j=1}^4(1+\lambda_j)^{1/2}
		=1+O(b_s^{1-\theta})
	\]
	uniformly on the whole manifold, including the fillings.
	As \(\Vol(M,\bg)=O(s^2)\), these two comparisons and \eqref{eq:Vzero} give
	\begin{equation}\label{eq:vol}
		\begin{aligned}
			\Vol(M,g_N)&=\frac{s^2\Mass_0}{6}+O(s^2 b_s^{1-\theta}),\\
			d^2\Vol(M,g_N)&=C(\mathbf r)+O\big(d^{-(1-\theta)/4}\big).
		\end{aligned}
	\end{equation}
	Here one may take any fixed \(0<\theta<1/5\).
	The coefficient depends only on the ordered weights, by \eqref{eq:system} and \eqref{eq:scale}.

	In particular, \(\Vol(M,g_N)\to0\) for every list in Section~\ref{sec:top}.
	We may therefore choose a subsequence with strictly decreasing volumes.
	Multiplying a metric by \(\lambda>0\) changes its Einstein constant from three to \(3/\lambda\).
	Thus equivalent metrics in this normalization have the same volume.
	The metrics of the subsequence are pairwise inequivalent.

	\emph{Killing fields.}
	The short circle acts effectively and isometrically on \(g_N\).
	Suppose that there is a second linearly independent Killing field along a subsequence.
	At the point \(p_N\) with lifted coordinates \((t_1/2,0,0,0)\) in the first interval, subtract a multiple of \(K_N\) and normalize the resulting field \(V_N\) so that
	\[
		g_N(V_N,K_N)(p_N)=0,\qquad
		\big(|V_N|^2+|\nabla V_N|^2\big)(p_N)=1.
	\]
	Here \(K_N(p_N)\ne0\), and a Killing field is determined by its first jet at a point since its restriction to any geodesic is a Jacobi field.

	Lift to a fixed strip \((t_1/3,2t_1/3)\times\R^3\), where the metrics converge to \(g_0\) in \(C^{2,\gamma}_{\rm loc}\).
	Put \(A_N'=\nabla V_N\).
	The first jet of a Killing field satisfies
	\[
		\nabla_U V_N=A_N'(U),\qquad (\nabla_U A_N')(V)=R(U,V_N)V .
	\]
	Indeed for \(U=V\) this is the Jacobi equation along a geodesic with velocity \(U\), so polarization gives the symmetric part.
	The alternating difference on the left is \(R(U,V)V_N\).
	On the right it is \(R(U,V_N)V-R(V,V_N)U\), the same vector by the first Bianchi identity.
	Thus \((V_N,A_N')\) satisfies a first order linear system with uniformly bounded coefficients on compact subsets.
	Integrating along paths of bounded length from the marked point gives local bounds and then equicontinuity for both fields.
	Passing to a subsequence we obtain a nonzero \(C^1_{\rm loc}\) limit \(V\) of \(V_N\), Killing for \(g_0\).

	The translation periods have an orthogonal basis of lengths \(r,r,s\) in the lattice coordinates.
	For any fixed translation choose deck translations converging to it.
	As the convergence of the lifted vector fields is uniform on compact sets, \(V\) is invariant under that translation.
	Invariance under \(\iota\) now forces both \(u_1,u_2\)-components to vanish, since its differential acts by \(-\Id\) on the \(u_1,u_2\)-plane.
	In particular no invariance of the original \(V_N\) under the circle has been assumed.
	Write \(V=A(t)\partial_t+B(t)\partial_{u_3}\).
	The first interval has \(z=0\), so \(k'/k=-\Mass_0 x/\wh\rho<0\) by \eqref{eq:diag}.
	We need just two components of the Killing equation.
	In the coordinates \(t,u_3\) they read
	\[
		0=(\Lie_Vg_0)_{33}=A(t)(k^2)',\qquad
		0=(\Lie_Vg_0)_{03}=k^2B'(t).
	\]
	Thus \(A=0\) and \(B\) is constant.
	At the marked point the orthogonality in the normalization gives \(k^2B=0\), so \(V=0\).
	This contradicts the normalization of the first jet.
	It follows that the effective circle is the full identity component of the isometry group for large \(N\).

	This proves \eqref{eq:metric}.
	Finally, for a K\"ahler metric with K\"ahler form \(\omega\) and \(\Ric(g)=3g\) we have \(3[\omega]=2\pi c_1(M,J)\).
	In the complex orientation,
	\[
		\Vol(M,g)=\frac12\int_M\omega^2=\frac{2\pi^2}{9}c_1^2(M,J)\geq\frac{2\pi^2}{9}.
	\]
	By LeBrun \cite[Theorem~A]{LeHE} the only non-K\"ahler Einstein Hermitian possibilities have the fixed positive volumes of the Page and Chen--LeBrun--Weber metrics in our normalization.
	By \eqref{eq:vol} all these possibilities are excluded for large \(N\), in either orientation.
	This completes the proof of Theorem~\ref{thm:main}.
\end{proof}

\begin{proof}[Proof of Corollary~\ref{cor:moduli}]
	By Theorem~\ref{thm:main} we may choose a subsequence with volumes decreasing strictly to zero.
	If \(\Ric(g)=3g\) and \(V=\Vol(M,g)\), then the metric \(V^{-1/2}g\) has volume one and total scalar curvature \(12\sqrt V\).
	By Besse \cite[Corollary~12.52 and its proof]{Besse}, the total scalar curvature at unit volume is locally constant on \(\cE(M)\).
	Moreover \(\cE(M)\) has at most countably many connected components.
	Thus \(\cE^+(M)\) is a union of connected components of \(\cE(M)\), and the metrics in the subsequence lie in distinct components.
\end{proof}

\begin{proof}[Proof of Corollary~\ref{cor:nontoric}]
	Fix \(M\) and let \(\mathcal E_{\mathrm{tor}}(M)\subset\cE^+(M)\) consist of the classes admitting an effective isometric \(T^2\)-action.
	Here \(M\) is closed and simply connected.
	By Li and Sun \cite[Theorem~C.1 and the proof of Corollary~C.2]{LS}, only finitely many rod structures occur for this Euler characteristic.
	For each such structure the space of toric Einstein metrics with \(\Ric=3g\), modulo the indicated equivariant diffeomorphisms, is compact.
	Forgetting the action and the marking gives a continuous map to \(\cE^+(M)\) whenever the underlying manifold is diffeomorphic to \(M\).
	The image is independent of the chosen diffeomorphism.
	Thus \(\mathcal E_{\mathrm{tor}}(M)\) is a finite union of compact sets.

	By Besse \cite[Corollary~12.52]{Besse} the moduli space is locally arcwise connected.
	Consequently the connected components of \(\cE^+(M)\) are open.
	They cover \(\mathcal E_{\mathrm{tor}}(M)\), so finitely many suffice.
	Since distinct components are disjoint, no other component meets this locus.

	We next consider Hermitian metrics, allowing either complex orientation.
	Fix one orientation and suppose that \(h\) is a positive K\"ahler--Einstein metric for a complex structure \(J\) inducing it.
	Normalize \(h\) by \(\Ric(h)=3h\) and denote its K\"ahler form by \(\omega\).
	Since \(2\pi c_1(M,J)=3[\omega]\), the complex surface \((M,J)\) is a del Pezzo surface.
	The form \(\omega\) is self-dual and harmonic, and the curvature identity for K\"ahler surfaces
	\[
		W_h^+(\omega)=\frac{\Scal(h)}{6}\,\omega
	\]
	gives \(W_h^+(\omega,\omega)>0\) everywhere.
	Thus the conformal class of \(h\) is of positive symplectic type.
	By LeBrun \cite[Theorem~B and Corollary~1]{LeBrun}, the locus of such Einstein metrics on this oriented manifold is a single connected component of the moduli space.
	Its image in \(\cE(M)\) after forgetting the orientation is connected and meets \(\cE^+(M)\).
	Since \(\cE^+(M)\) is a union of connected components, all such K\"ahler--Einstein metrics lie in one component of \(\cE^+(M)\).
	The two choices of orientation therefore account for at most two components.
	By LeBrun \cite[Theorem~A]{LeHE}, a Hermitian Einstein metric which is not K\"ahler is equivalent to the Page or the Chen--LeBrun--Weber metric.
	These give at most two further classes.

	Consequently only finitely many components of \(\cE^+(M)\) contain a toric or a Hermitian metric.
	In the normalization \(\Ric(g)=3g\), the volume is constant on each of them by the proof of Corollary~\ref{cor:moduli}.
	The volumes on their union thus form a finite set of positive numbers.
	By \eqref{eq:vol}, \([g_N]\) lies outside this union for all sufficiently large even \(N\).
	A subsequence with strictly decreasing volumes meets infinitely many distinct components, and \eqref{eq:metric} gives \(\Isom_0(M,g_N)\cong S^1\) for every metric in this subsequence.
\end{proof}

The fact that \(N\) runs through all sufficiently large even integers gives a little more.
For any \(A>1\), the number of distinct volumes in \([v,Av]\) realized by these metrics tends to infinity as \(v\) decreases to zero.
Indeed, fix any positive integer \(l\) and choose \(1<c_1<\cdots<c_l<A\).
For each \(i\), let \(N_i\) be an even integer nearest to \((C(\mathbf r)/(c_i v))^{1/4}\).
The rounding error is at most one, so \(v(N_i^2+1)^2\to C(\mathbf r)/c_i\).
By \eqref{eq:vol}, \(\Vol(M,g_{N_i})/v\to c_i\).
Thus all \(l\) volumes lie in the given interval and are distinct for sufficiently small \(v\).
They occur in different components by the proof of Corollary~\ref{cor:moduli}.

\section{Volume asymptotics and collapse}\label{sec:actualvol}

The critical point of \(\Fpart\) determines the levels, and its critical value gives the leading term of the volume.
After computing this term we turn, in Section~\ref{sec:collapse}, to the limiting interval and the curvature measures.

\subsection{The volume coefficient}
\begin{proposition}\label{prop:volcoef}
	For each ordered list of fillings in Section~\ref{sec:top},
	\begin{equation}\label{eq:criticalvalue}
		\lim_{N\to\infty}(N^2+1)^2\Vol(M,g_N)
		=C(\mathbf r)=\frac{2\pi^4}{9}\exp\left(\min_a\Fpart(a)\right).
	\end{equation}
	The minimum is taken over the positive partitions of unity.
\end{proposition}

\begin{proof}
	By \eqref{eq:vol} it suffices to compute \(\Mass_0/6\).
	First take any positive partition \(a\) and construct \(l_\pm,u_a\) by \eqref{eq:lengths} and \eqref{eq:shape}.
	Write \(\cD=\cD_a\).
	The polar conditions give \(u_a(0)=1/(\pi l_+(0))\) and \(l_+(x)/\sqrt{1-x}\to2\pi/\sqrt3\) as \(x\to1\).
	By \eqref{eq:lengths},
	\[
		-2\frac{d}{dx}\log\frac{l_+(x)}{\sqrt{1-x}}
		=\frac{2(z+x)}{\cD}-\frac1{1-x}.
	\]
	The singular terms on the right cancel on the last interval.
	Integration therefore gives
	\begin{equation}\label{eq:polar}
		\log\frac{3}{4\pi^4u_a(0)^2}
		=\int_0^1\left(\frac{2(z+x)}{\cD}-\frac1{1-x}\right)dx .
	\end{equation}

	For \(x_i<x<x_{i+1}\), the levels to the right of \(x\) have total mass \(1-z_i\).
	Integrate \eqref{eq:logshape} from \(0\) to \(x_i\), multiply by \(a_i\) and sum.
	Interchanging the finite sum and the integral gives
	\[
		\sum_i a_i\log\frac{u_a(x_i)}{u_a(0)}
		=\int_0^1\left(\sum_{x_i>x}a_i\right) f(x,z(x))\,dx
		=\int_0^1(1-z)\frac{z-x}{\cD}\,dx .
	\]
	Subtract twice this identity from \eqref{eq:polar}.
	Between consecutive levels \(\cD'=4-8x-2(z-x)\), whence
	\[
		2\cD-x\cD'=4x+2z(z-x)=2(z+x)-2(1-z)(z-x).
	\]
	Since \(x(\log\cD_0)'=2-1/(1-x)\), the new integrand is
	\[
		\frac{2(z+x)-2(1-z)(z-x)}{\cD}-\frac1{1-x}
		=2-x\frac{\cD'}{\cD}-\frac1{1-x}
		=-x\left(\log\frac{\cD}{\cD_0}\right)' .
	\]
	Integration by parts leaves no boundary terms, by continuity at the levels and the endpoint values of \(\cD/\cD_0\).
	Thus
	\[
		\Jpart(a)=\log\frac{3}{4\pi^4u_a(0)^2}-2\sum_i a_i\log\frac{u_a(x_i)}{u_a(0)}
		=\log\frac{3}{4\pi^4}-2\sum_i a_i\log u_a(x_i).
	\]
	Adding \(\sum_i a_i\log(a_i/r_i)\), we obtain the identity
	\[
		\Fpart(a)=\sum_i a_i\log\frac{3a_i}{4\pi^4 r_i u_a(x_i)^2}.
	\]
	At the minimum point given by Lemma~\ref{lem:diffeo}, all these logarithms agree by \eqref{eq:scale}.
	Their common value is \(\log(3\Mass_0/(4\pi^4))\).
	Now \eqref{eq:Vzero} proves \eqref{eq:criticalvalue}.
\end{proof}

For an explicit formula we return to the \(p+1\) levels in the table of Section~\ref{sec:top}.
For an order \(\omega\) of the \(2p+1-q\) Kerr and \(q-p\) Chen--Teo fillings of \(M_{p,q}\), write \(g_{N,\omega}\) for the resulting metric.
The first and last fillings contribute a factor \(A_\omega=2/\sqrt{r_1r_{p+1}}\).
Indeed, \eqref{eq:weights} gives
\[
	\sqrt{2/\KK}=1+\sqrt3,\qquad
	\sqrt{2/\CC}=1+\sqrt2 .
\]
There are \(\binom{p+1}{q-p}\) choices for the positions of \(\mathrm C\), disregarding the Kerr signs.
For \(p\geq1\), prescribing the end types leaves \(p-1\) places.
\begin{center}
	\begin{tabular}{@{}lcc@{}}
		\toprule
		End types & Number of orders & \(A_\omega\)\\
		\midrule
		\(\mathrm K,\mathrm K\) & \(\binom{p-1}{q-p}\) & \((1+\sqrt3)^2\)\\
		\addlinespace[.35em]
		\(\mathrm K,\mathrm C\) or \(\mathrm C,\mathrm K\) & \(2\binom{p-1}{q-p-1}\) & \((1+\sqrt3)(1+\sqrt2)\)\\
		\addlinespace[.35em]
		\(\mathrm C,\mathrm C\) & \(\binom{p-1}{q-p-2}\) & \((1+\sqrt2)^2\)\\
		\bottomrule
	\end{tabular}
\end{center}
Here a binomial coefficient is zero if its lower index lies outside \([0,p-1]\).
For \(p=0\) the single filling has type \(\mathrm C\), so \(A_\omega=(1+\sqrt2)^2\).
These counts concern orders of the fillings, and several orders can have the same volume coefficient.

For the rest of this subsection \(a\) denotes the matching partition.
Recall that \(z_0=0,\ z_i=\sum_{k=1}^i a_k\) and \(x_i=(z_{i-1}+z_i)/2\).
Set \(B_i=l_-(x_i)l_+(x_i)\) and \(D_i=\cD_a(x_i)\).
Equations \eqref{eq:shape}, \eqref{eq:scale} and \eqref{eq:Vzero} give, at any level,
\begin{equation}\label{eq:coefficient}
	C(\mathbf r)=\frac{\Mass_0}{6}=\frac{a_i}{6r_i u_a(x_i)^2}
	=\frac{a_i B_i^2}{2r_i D_i}.
\end{equation}
To use the polar conditions at both ends, take the geometric mean of the two expressions in \eqref{eq:coefficient} corresponding to \(i=1\) and \(i=p+1\).
This gives
\begin{equation}\label{eq:bothends}
	C(\mathbf r)=
	\frac{\sqrt{a_1a_{p+1}}\,B_1 B_{p+1}}
	{2\sqrt{r_1r_{p+1}D_1D_{p+1}}}.
\end{equation}
When \(p=0\) the two expressions coincide.

By \eqref{eq:mid}, \(x_1=a_1/2\) and \(1-x_{p+1}=a_{p+1}/2\).
On the left end interval \(\cD_a(x)=x(4-3x)\).
Integrating the first logarithmic derivative in \eqref{eq:lengths} with the polar condition at zero, we obtain
\begin{equation}\label{eq:firstmeridian}
	l_-(x)=\frac{2\pi}{\sqrt3}\sqrt{x}\left(\frac4{4-3x}\right)^{1/6},
	\qquad 0\leq x\leq x_1 .
\end{equation}
On the right end interval the same calculation applies to \(l_+\) with \(x\) replaced by \(1-x\).
Thus
\[
	\begin{aligned}
		D_1&=\frac{a_1(8-3a_1)}4,
		& l_-^2(x_1)&=\frac{4\pi^2 a_1}{3(8-3a_1)^{1/3}},\\
		D_{p+1}&=\frac{a_{p+1}(8-3a_{p+1})}4,
		& l_+^2(x_{p+1})&=\frac{4\pi^2 a_{p+1}}{3(8-3a_{p+1})^{1/3}} .
	\end{aligned}
\]

The other two lengths in \(B_1B_{p+1}\) enter only through a ratio.
Indeed,
\[
	\frac{B_1 B_{p+1}}{l_-^2(x_1)l_+^2(x_{p+1})}
	=\frac{l_-(x_{p+1})/l_+(x_{p+1})}{l_-(x_1)/l_+(x_1)} .
\]
Subtracting the two meridian equations in \eqref{eq:lengths} cancels both \(z\) and \(x\) in the numerator and gives
\[
	\frac{d}{dx}\log\frac{l_-}{l_+}
	=\frac{(2-z-x)-(-z-x)}{\cD_a(x)}
	=\frac{2}{\cD_a(x)} .
\]
The lengths are continuous at the levels.
Integrating and substituting in \eqref{eq:bothends} yields
\begin{equation}\label{eq:meridianintegral}
	C(\mathbf r)=
	\frac{16\pi^4 A_\omega\,a_1a_{p+1}}
	{9\big[(8-3a_1)(8-3a_{p+1})\big]^{5/6}}
	\exp\left(\int_{x_1}^{x_{p+1}}\frac{2\,dx}{\cD_a(x)}\right).
\end{equation}
Here the exponent \(5/6\) is the sum of \(1/2\) from \(D_1D_{p+1}\) under the square root and \(1/3\) from the squared lengths.

It remains to integrate over the intervals between the levels.
For \(z\in[0,1]\) let
\[
	\alpha(z)=\frac{2-z-2\sqrt{1-z+z^2}}3,\qquad
	\beta(z)=\frac{2-z+2\sqrt{1-z+z^2}}3 .
\]
Then \(\cD(x,z)=3(x-\alpha(z))(\beta(z)-x)\).
Write \(\alpha_i=\alpha(z_i)\) and \(\beta_i=\beta(z_i)\).
For \(x_j<x<x_{j+1}\), \(1\leq j\leq p\), we have
\[
	\cD_a(x)=3(x-\alpha_j)(\beta_j-x),\qquad
	3(\beta_j-\alpha_j)=4\sqrt{1-z_j+z_j^2}.
\]
Since \(0<z_j<1\), the quadratic \(\cD(x,z_j)\) is positive throughout \([0,1]\).
Hence \(\alpha_j<0<1<\beta_j\).
Partial fractions now give
\[
	\begin{aligned}
		\int_{x_j}^{x_{j+1}}\frac{2\,dx}{\cD_a(x)}
		&=\frac{2}{3(\beta_j-\alpha_j)}
		\int_{x_j}^{x_{j+1}}\left(\frac1{x-\alpha_j}+\frac1{\beta_j-x}\right)dx\\
		&=\frac{1}{2\sqrt{1-z_j+z_j^2}}
		\log\frac{(x_{j+1}-\alpha_j)(\beta_j-x_j)}
		{(x_j-\alpha_j)(\beta_j-x_{j+1})}.
	\end{aligned}
\]
Adding these identities and exponentiating, we obtain
\[
	\exp\left(\int_{x_1}^{x_{p+1}}\frac{2\,dx}{\cD_a(x)}\right)
	=\prod_{j=1}^p
	\left(\frac{(x_{j+1}-\alpha_j)(\beta_j-x_j)}
	{(x_j-\alpha_j)(\beta_j-x_{j+1})}\right)^{\!\frac{1}{2\sqrt{1-z_j+z_j^2}}}.
\]

Substituting into \eqref{eq:meridianintegral} and using \eqref{eq:vol}, we obtain
\begin{equation}\label{eq:pq-volume}
	\begin{aligned}
		&(N^2+1)^2\Vol(M_{p,q},g_{N,\omega})\\
		&\quad\longrightarrow
		\frac{16\pi^4 A_\omega\,a_1a_{p+1}}
		{9\big[(8-3a_1)(8-3a_{p+1})\big]^{5/6}}\\
		&\qquad\quad{}\times\prod_{j=1}^{p}
		\left(\frac{(x_{j+1}-\alpha_j)(\beta_j-x_j)}
		{(x_j-\alpha_j)(\beta_j-x_{j+1})}\right)^{\!\frac{1}{2\sqrt{1-z_j+z_j^2}}}.
	\end{aligned}
\end{equation}
For \(p=0\) we have \(a_1=1\), the integral in \eqref{eq:meridianintegral} vanishes and the empty product is one.
Changing the signs of the Kerr parameters leaves the weights unchanged.
Thus \eqref{eq:pq-volume} also holds for \(\#_k(S^2\times S^2)\) with \(p=q=k\).

\begin{proof}[Proof of Corollary~\ref{cor:volume}]
	Up to orientation, \(M_{0,1}\) is \(\CP^2\).
	The only filling is Chen--Teo.
	We have \(a_1=1\), \(x_1=1/2\), \(t_1=L/2\) and \(A_\omega=(1+\sqrt2)^2\).
	Consequently \eqref{eq:meridianintegral} reduces to
	\begin{equation}\label{eq:cp-volume}
		C(\CC)=\frac{16\pi^4(1+\sqrt2)^2}{9(5\cdot5)^{5/6}}
		=\frac{16(3+2\sqrt2)\pi^4}{9\cdot5^{5/3}} .
	\end{equation}

	The same value follows from \eqref{eq:criticalvalue}.
	In fact \(\Fpart(1)=-\log\CC+\Jpart(1)\).
	The only division points are \(0\) and \(1\), so the distance to the nearest one is \(\min(x,1-x)\).
	Using reflection about \(1/2\) in \eqref{eq:functional}, we obtain
	\begin{equation}\label{eq:oneintegral}
		\Jpart(1)=2\int_0^{1/2}\log\frac{4-3x}{4(1-x)}\,dx
		=4\log 2-\frac53\log 5 .
	\end{equation}
	Indeed, with \(P_0(t)=t\log t-t\), the integral including its factor two is
	\[
		\frac23\big(P_0(4)-P_0(5/2)\big)
		-\frac12\big(P_0(4)-P_0(2)\big).
	\]
	Substituting \(\CC=2/(1+\sqrt2)^2\) into \eqref{eq:criticalvalue} gives \eqref{eq:cp-volume}.

	The normalization can be checked directly from the two meridians.
	On the first interval \(\cD=x(4-3x)\).
	Setting \(x=\frac43\sin^2\theta\) in \eqref{eq:lengths} gives
	\[
		L=2\int_0^{1/2}\frac{dx}{\sqrt{3x(4-3x)}}
		=\frac43\arcsin\sqrt{\frac38}.
	\]

	Reflection interchanges \(l_-\) and \(l_+\), so by \eqref{eq:firstmeridian} their common value at the level is
	\[
		l_0=\frac{2\pi}{\sqrt6}\left(\frac85\right)^{1/6}.
	\]
	As \(\cD(1/2,0)=5/4\), \eqref{eq:diag} gives \(\rho_1=\Mass\sqrt{5/12}\).
	On the other hand \(\rho_1=s l_0^2\ell_1\) and \(\Mass=\CC\ell_1^2\).
	Cancelling one factor of \(\ell_1\) gives
	\[
		\ell_1=\frac{s l_0^2}{\CC}\sqrt{\frac{12}{5}},
		\qquad
		\mu_1=\sqrt{\frac{12}{5}},
		\qquad
		\Mass_0=\frac{12 l_0^4}{5\CC}.
	\]
	Substitution of \(l_0^4=(4\pi^4/9)(8/5)^{2/3}\) gives the same value of \(\Mass_0/6\) as in \eqref{eq:cp-volume}.

	Suppose next that there are two fillings of the same type.
	Write \(r_1=r_2=r_0\).
	Reflection and uniqueness give \(a_1=a_2=1/2\).
	Thus \(x_1=1/4,\ x_2=3/4\).
	The two roots on the middle interval are \(1/2\pm1/\sqrt3\), since \(z_1=1/2\).
	The product consists of one factor.
	Its base and exponent are
	\[
		\frac{(x_2-\alpha_1)(\beta_1-x_1)}{(x_1-\alpha_1)(\beta_1-x_2)}
		=\left(\frac{4+\sqrt3}{4-\sqrt3}\right)^2,\qquad
		\frac1{2\sqrt{1-z_1+z_1^2}}=\frac1{\sqrt3}.
	\]
	Since \(A_\omega=2/r_0\), the prefactor in \eqref{eq:meridianintegral} is
	\[
		\frac{16\pi^4}{9}\frac{2}{r_0}\frac14
		\left(\frac{2}{13}\right)^{5/3}
		=\frac{\pi^4}{36r_0}\left(\frac{16}{13}\right)^{5/3}.
	\]
	It follows that
	\begin{equation}\label{eq:twoequal}
		C(r_0,r_0)=\frac{\pi^4}{36r_0}
		\left(\frac{16}{13}\right)^{5/3}
		\left(\frac{4+\sqrt3}{4-\sqrt3}\right)^{2/\sqrt3}.
	\end{equation}
	For the two \(S^2\)-bundles \(S^2\times S^2\) and \(\CP^2\#\ocp\), both fillings are Kerr and \(r_0^{-1}=\KK^{-1}=2+\sqrt3\).
	For \(M_{1,3}=\CP^2\#3\ocp\), both are Chen--Teo and \(r_0^{-1}=\CC^{-1}=(3+2\sqrt2)/2\).
	Substitution in \eqref{eq:twoequal}, together with \eqref{eq:cp-volume}, proves the corollary.
\end{proof}

\subsection{Dependence on the fillings}\label{sec:additional}
For two identical fillings, reflection forces the two masses to be equal.
This conclusion need not hold for more than two fillings.
Consider the five Chen--Teo fillings of \(M_{4,9}\).
By \eqref{eq:models}, the five constants \(r_i\) are all \(1/(\sqrt2 c_{\rm C})=2/(1+\sqrt2)^2\).
The equations \eqref{eq:system} therefore have zero right hand sides.
Replacing \((x,z)\) by \((1-x,1-z)\) leaves \(\cD\) unchanged and changes the sign of \(f\).
It follows that the partition in reverse order is also a solution.
By uniqueness,
\[
	a_1=a_5,\qquad a_2=a_4,\qquad x_3=\frac12,\qquad t_3=L/2 .
\]

We claim that \(a_1<a_2<a_3\).
Fix \(i=1\) or \(2\), so \(z_i<1/2\).
If \(a_i\geq a_{i+1}\), the integration interval
\[
	[x_i,x_{i+1}]=[z_i-a_i/2,z_i+a_{i+1}/2]
\]
extends at least as far to the left of \(z_i\) as to its right.
Compare points at equal distances \(h\) from \(z_i\).
For \(0<h\leq a_{i+1}/2\), the terms \(h^2\) in the two denominators cancel, giving
\[
	\begin{aligned}
		\cD(z_i+h,z_i)-\cD(z_i-h,z_i)&=8h(1-2z_i)>0,\\
		f(z_i-h,z_i)+f(z_i+h,z_i)&=\frac{h}{\cD(z_i-h,z_i)}-\frac{h}{\cD(z_i+h,z_i)}>0 .
	\end{aligned}
\]
Any remaining part of the interval lies to the left of \(z_i\), where \(f>0\).
Thus the integral in \(\Phi_i\) is positive and the logarithm is nonnegative, contradicting \(\Phi_i=0\).
This proves the claim.
Since \(a_i\Mass=r_i\ell_{*i}^2s_i^2\) and \(r_i\ell_{*i}^2\) is independent of \(i\), we obtain
\[
	s_1=s_5<s_2=s_4<s_3 .
\]

On \(M_{1,2}\) the fillings have different weights, so symmetry no longer determines the partition.
Using Lemma~\ref{lem:diffeo} of Section~\ref{sec:masses}, we estimate \(C(\mathbf r)\) for arbitrary weights with a relative error bound independent of \(m\).

Put \(\Rsum=\sum_{i=1}^m r_i\) and \(b_i=r_i/\Rsum\).
For two positive partitions \(a,b\) of unity define
\[
	\KL a b=\sum_{i=1}^m a_i\log\frac{a_i}{b_i}.
\]
The inequality \(-\log t\geq 1-t\), applied to \(b_i/a_i\), gives \(\KL a b\geq0\), with equality precisely when \(a=b\).
In particular, the function in \eqref{eq:functional} can be written as
\[
	\Fpart(a)=\KL a b-\log\Rsum+\Jpart(a).
\]
Let \(a^*\) minimize \(\Fpart\) as in Proposition~\ref{prop:volcoef}.
Take \(a^{(0)}=b\).
For each partition \(a\), use its levels \eqref{eq:mid} to define
\begin{equation}\label{eq:rec}
	\lambda_i=\big(a_i b_i^2 u_a(x_i)^4\big)^{1/3},\qquad
	T(a)_i=\frac{\lambda_i}{\sum_k\lambda_k},\qquad a^{(j+1)}=T(a^{(j)}) .
\end{equation}

\begin{proposition}\label{prop:series}
	With \(H_j=\Fpart(a^{(j)})\), we have
	\begin{equation}\label{eq:series}
		\Fpart(a^*)=H_0-\sum_{j=0}^\infty(H_j-H_{j+1}),
		\qquad H_j-H_{j+1}\geq0 .
	\end{equation}
	For \(j\geq1\) the remainder satisfies
	\begin{equation}\label{eq:bound}
		0\leq H_j-\Fpart(a^*)\leq
		\frac{\log(16/5^{5/3})}{2\cdot3^{j-1}} .
	\end{equation}
\end{proposition}

\begin{proof}
	For any two positive partitions \(a,c\), Taylor's formula for \(\KL a b\) along the segment \(a_t=(1-t)a+tc\) gives
	\[
		\int_0^1(1-t)\sum_i\frac{(c_i-a_i)^2}{(a_t)_i}\,dt
		=\KL c b-\KL a b-\sum_i(c_i-a_i)\log\frac{a_i}{b_i}
		=\KL c a .
	\]
	Apply the same formula to \(\Fpart\).
	The division points depend linearly on the partition.
	Put \(E(t)=\sum_i(c_i-a_i)^2/(a_t)_i\).
	By \eqref{eq:gradientpart} and \eqref{eq:partitionbound}, the second derivative of \(\Fpart(a_t)\) lies between \(E(t)\) and \(3E(t)/2\).
	Integrating with weight \(1-t\) gives
	\begin{equation}\label{eq:two}
		\KL c a\leq\Fpart(c)-\Fpart(a)-d\Fpart(a)[c-a]
		\leq\frac32\KL c a .
	\end{equation}

	Let \(y=T(a)\) and set
	\[
		L_a(c)=\Fpart(a)+d\Fpart(a)[c-a]+\frac32\KL c a .
	\]
	The coefficient \(3/2\) in \eqref{eq:two} explains the cube root in \eqref{eq:rec}.
	Indeed,
	\begin{equation}\label{eq:aff}
		L_a(c)-L_a(y)=\frac32\KL c y .
	\end{equation}
	To check this, subtract the right hand side and use \eqref{eq:firstpart}.
	Since \(\sum_i(c_i-y_i)=0\), replacing \(r_i\) by \(b_i\) adds the same constant \(\log\Rsum\) to each logarithm and leaves the sum unchanged.
	The difference becomes
	\[
		\sum_i(c_i-y_i)
		\left(\log\frac{a_i}{b_i}-2\log u_a(x_i)+\frac32\log\frac{y_i}{a_i}\right).
	\]
	By \eqref{eq:rec} the expression in parentheses is \(-\tfrac32\log\sum_k\lambda_k\), independent of \(i\).
	The sum vanishes.

	Now \eqref{eq:two} gives \(\Fpart(y)\leq L_a(y)\) and \(L_a(c)\leq\Fpart(c)+\tfrac12\KL c a\).
	By \eqref{eq:aff},
	\[
		\Fpart(y)+\frac32\KL c y\leq\Fpart(c)+\frac12\KL c a .
	\]
	Taking \(c=a\) proves monotonicity.
	Taking \(c=a^*\) and using minimality gives both
	\[
		\KL{a^*}y\leq\frac13\KL{a^*}a,\qquad
		0\leq\Fpart(y)-\Fpart(a^*)\leq\frac12\KL{a^*}a .
	\]
	Thus the error after \(j\) steps is bounded by \(\KL{a^*}b/(2\cdot3^{j-1})\).

	Finally, \(\Jpart\geq0\), and a nearest division point is at distance at most \(\min(x,1-x)\).
	Hence the single interval in \eqref{eq:oneintegral} gives an upper bound for every partition.
	By minimality,
	\[
		\KL{a^*}b\leq\Fpart(a^*)+\log\Rsum
		\leq\Fpart(b)+\log\Rsum=\Jpart(b)
		\leq\Jpart(1)=\log\frac{16}{5^{5/3}} .
	\]
	This proves \eqref{eq:bound}.
	The partial sums in \eqref{eq:series} telescope, proving the formula.
\end{proof}

We make the terms of \eqref{eq:series} explicit.
For an arbitrary positive partition use the same roots as in \eqref{eq:pq-volume}, including the two end intervals,
\[
	\cD(x,z)=3(x-\alpha(z))(\beta(z)-x),\qquad
	\alpha_i=\alpha(z_i),\quad\beta_i=\beta(z_i).
\]
With \(P(t)=t^t\) for \(t>0\) and \(P(0)=1\), integration of the two logarithms gives
\begin{equation}\label{eq:product}
	e^{\Jpart(a)}
	=\frac34\prod_{i=0}^m
	\frac{P(x_{i+1}-\alpha_i)\,P(\beta_i-x_i)}
	{P(x_i-\alpha_i)\,P(\beta_i-x_{i+1})}.
\end{equation}
In fact \(\int_0^1\log\cD_0\,dx=\log4-2\), while the linear terms in the two primitives for \(\log\cD_a\) sum to \(-2\).

Only the ratios of the \(u_a(x_i)\) enter the formula for \(T(a)\).
Put \(h_i=2\log(u_a(x_i)/u_a(x_1))\).
Differentiating the factorization at fixed \(x\) gives
\[
	2 f(x,z)=\partial_z\log\cD(x,z)
	=-\frac{\alpha'(z)}{x-\alpha(z)}+\frac{\beta'(z)}{\beta(z)-x}.
\]
Hence \(h_1=0\) and, for \(1\leq i<m\),
\begin{equation}\label{eq:elementary}
	h_{i+1}-h_i
	=-\alpha'(z_i)\log\frac{x_{i+1}-\alpha_i}{x_i-\alpha_i}
	+\beta'(z_i)\log\frac{\beta_i-x_i}{\beta_i-x_{i+1}} .
\end{equation}
Here \(3\alpha'(z)=-1-(2z-1)/\sqrt{1-z+z^2}\) and \(3\beta'(z)=-1+(2z-1)/\sqrt{1-z+z^2}\).
Replacing \(u_a(x_i)^4\) in \eqref{eq:rec} by \(e^{2h_i}\) multiplies all the \(\lambda_i\) by the same factor.
Thus \eqref{eq:product} and \eqref{eq:elementary} give every term of \eqref{eq:series} without any unknown matching parameter.

To apply Proposition~\ref{prop:series}, put \(C_j=2\pi^4 e^{H_j}/9\).
Exponentiating \eqref{eq:bound} gives two explicit bounds for the same coefficient,
\[
	C_j\left(\frac{5^{5/3}}{16}\right)^{1/(2\cdot3^{j-1})}
	\leq C(\mathbf r)\leq C_j,\qquad j\geq1 .
\]
For example, after three steps the ratio of these bounds is \((16/5^{5/3})^{1/18}\).
On \(M_{1,2}\) we start with \(b=(\KK,\CC)/(\KK+\CC)\), up to reversal.

It remains to see whether the order itself can affect the leading coefficient.
Reversing the order preserves the volume coefficient.
Indeed, write \(a^{\rm rev}\) and \(b^{\rm rev}\) for the partitions read in reverse order.
Then \(x\mapsto1-x\) reflects their division points, giving \(\Jpart(a^{\rm rev})=\Jpart(a)\).
The entropy is also unchanged on reversing both partitions.
It follows from \eqref{eq:criticalvalue} that \(C(\mathbf r^{\rm rev})=C(\mathbf r)\).
Other permutations may change the minimum.
On \(M_{2,3}\) we claim that
\begin{equation}\label{eq:order}
	C(\KK,\CC,\KK)<C(\KK,\KK,\CC).
\end{equation}
By the reflection just proved, it suffices to compare the middle placement of the Chen--Teo filling with its placement at the left end.

First suppose \(u>v>0\), \(w>0\) and \(u+v+w=1\).
We show that
\begin{equation}\label{eq:swap}
	\Jpart(u,v,w)>\Jpart(v,u,w).
\end{equation}
Put \(l=u+v\).
Only the interval \([0,l]\) is affected.
There the two sets of division points are \(\{0,u,l\}\) and \(\{0,v,l\}\), interchanged by reflection in \(l/2\).
For \(0<x<l/2\), let \(d_1,d_2\) be the distances from \(x\) to these two sets, respectively.
Then \(d_1\geq d_2\), since \(u=l-v\) and \(|x-u|\geq|x-v|\).
The inequality is strict near \(x=v\).
Also \(\cD_0(l-x)-\cD_0(x)=4(l-2x)(1-l)>0\).
Pairing \(x\) with \(l-x\), the difference of the two integrands after summation is
\[
	\log\frac{\cD_0(x)+d_1^2}{\cD_0(x)+d_2^2}
	-\log\frac{\cD_0(l-x)+d_1^2}{\cD_0(l-x)+d_2^2}\geq0 .
\]
It is positive near \(v\), proving \eqref{eq:swap}.

Now let \((u,v,w)\) minimize the functional for the order \((\CC,\KK,\KK)\).
Move \(\CC\) to the middle by interchanging the first two weights.
Notice that \(\CC/\KK=2(2+\sqrt3)/(3+2\sqrt2)>1\).
If \(u>v\), also interchange the first two masses.
The entropy is unchanged and \(\Jpart\) decreases by \eqref{eq:swap}.
If \(u<v\), keep the masses fixed.
Then \(\Jpart\) is unchanged and the change in the entropy is \((u-v)\log(\CC/\KK)<0\).
If \(u=v\), the value at this partition is unchanged, but the derivative in direction \((1,-1,0)\) changes by \(2\log(\CC/\KK)>0\).
The old minimum is therefore not stationary for the new order.
In all three cases the minimum strictly decreases.
As \(\Rsum\) is unchanged, this proves \eqref{eq:order}.

\subsection{Collapse and curvature concentration}\label{sec:collapse}
We prove convergence to the interval of length \(L\) given by \eqref{eq:lengths}.
Let \(J_N\) be the union of the \(m\) intervals in the \(t\)-coordinate corresponding to \(|\tau|<2b_s\) at the respective levels.
Its length is \(O(b_s)\).
On the exterior define \(P_N(t)=\int_0^t\mathbf{1}_{[0,L]\setminus J_N}(u)\,du\) and extend it constantly across each replaced region.
This gives a continuous surjection onto \([0,L_N]\), where \(L_N=L-|J_N|\).
By \eqref{eq:rate}, \(P_N\) is \((1+C b_s^{1-\theta})\)-Lipschitz for \(g_N\), since \(|dt|_{g_0}=1\) outside \(J_N\).

The diameter of each exterior cross section is \(O(r)\), uniformly up to the two ends.
Indeed the periods in \((u_1,u_2,u_3)\) have lengths \(r,r,s\) in the Euclidean coordinate metric and the functions \(l_\pm,k\) are bounded.
Each replaced region has diameter \(O(b_s)\) in its intrinsic metric.
The fixed truncation \(q\leq Q_0\) has diameter \(O(s)\).
Outside it the metric is uniformly comparable with the flat metric in the physical coordinates.
On the double cover a point in this outer part can be joined to one of the two boundary tori by increasing \(|\tau|\) at fixed \(Z,y_i\).
The two tori can be joined along a line with \(Z\) at distance comparable to \(r\) from the pole, avoiding the truncation.
Projecting these paths to the quotient gives the claimed diameter bound.

For the upper bound, lift the interval between \(P_N(x)\) and \(P_N(y)\) by keeping the torus coordinates fixed on each exterior segment, joining the successive lifts inside the replaced regions.
Including the two endpoint connections, we obtain
\[
	d_{g_N}(x,y)\leq (1+C b_s^{1-\theta})|P_N(x)-P_N(y)|+C(b_s+r).
\]
The reverse estimate follows from the Lipschitz bound on \(P_N\),
\[
	d_{g_N}(x,y)\geq (1+C b_s^{1-\theta})^{-1}|P_N(x)-P_N(y)|.
\]
Since \(L_N\leq L\) and \(m\) is fixed, the distortion is \(O(b_s^{1-\theta}+b_s+r)\).
Thus \(P_N\) is surjective with distortion tending to zero.
Since \(L_N\to L>0\), the manifolds \((M,g_N)\) converge in the Gromov--Hausdorff sense to the interval \([0,L]\).

Even on a fixed manifold the length of the limiting interval can depend on the choice of fillings.
For \(M_{2,2}\) the two lists in Section~\ref{sec:top} have different numbers of levels.
Within each list the weights are equal.
Reflection and uniqueness show that the two sets of division points are
\[
	Z_2=\{0,1/2,1\},\qquad Z_3=\{0,a,1-a,1\},\quad 0<a<1/2 .
\]
The first equation of \eqref{eq:system} for the latter gives
\[
	\log\frac{1-2a}{a}=2\int_{a/2}^{1/2} f(x,a)\,dx
	\leq\frac12<\log 2 .
\]
Here \(|f|\leq1/2\) as in Lemma~\ref{lem:diffeo}, and \(\log 2=\int_1^2dt/t>1/2\).
Thus \(a>1/4\).
Write \(d_j(x)\) for the distance from \(x\) to \(Z_j\).
By \eqref{eq:lengths} the corresponding lengths are
\[
	L_j=\frac2{\sqrt3}\int_0^{1/2}\frac{dx}{\sqrt{\cD_0(x)+d_j(x)^2}} .
\]
We claim that \(L_3>L_2\).
On \([0,a]\), \(d_3\leq d_2\), with strict inequality near \(a\).
On \([a,1/2]\) we have \(d_2(x)=1/2-x\) and \(d_3(x)=x-a\).
The two distances are interchanged at points \(y<x\) with \(x+y=a+1/2\).
Put \(u=d_3(y)=d_2(x)\) and \(v=d_2(y)=d_3(x)\), so \(u<v\).
For \(B>0\) the function
\[
	(B+u^2)^{-1/2}-(B+v^2)^{-1/2}
\]
is strictly decreasing, as is seen by differentiation.
Since \(\cD_0(y)<\cD_0(x)\), the gain at \(y\) is larger than the loss at \(x\).
This proves the claim.

We conclude by describing how the Weyl curvature concentrates as the volume tends to zero.
The Chern--Gauss--Bonnet and signature formulas, together with the topological data in Section~\ref{sec:top}, determine the limits of the integrals of \(|W^+|^2\) and \(|W^-|^2\).
We shall determine the contribution of each filling to these limits.
Use the Hilbert--Schmidt norms of the curvature endomorphisms of two-forms and put
\[
	I_\pm(g)=\int |W^\pm(g)|^2\,dV_g .
\]
Orient each model by its inclusion in the closed manifold.
With the notation of Section~\ref{sec:top} we have
\begin{equation}\label{eq:energylimit}
	\lim_{N\to\infty} I_\pm(g_N)
	=\sum_{j=1}^m I_\pm(g_{*j})
	=\pi^2\big(8a_{\rm K}+18c_\pm+6c_\mp\big).
\end{equation}

On each \(\neck_i\), \eqref{eq:precision} and \eqref{eq:refined} give \(R^2|\curv(g_N)|\leq Cw^{-1}\), since \(G_{i,N}\) is constant.
On \(T\leq R<2T\) in \(\Omega_i(Q,t_0/2)\), \eqref{eq:dyadic} yields
\[
	\int |\curv(g_N)|^2\,dV_{g_N}
	\leq C s^2 T^{-4}(T+s/T)^2\min(T^3/s,T)
	\leq C'\begin{cases}
		(s/T)^3 & (T\leq r),\\
		s^2/T & (T\geq r).
	\end{cases}
\]
Summing from \(T\asymp Qs\) gives a bound \(C(Q^{-3}+s^{3/2})\).
The remaining fixed exterior regions contribute \(O(s^2)\), by bounded curvature there and \eqref{eq:vol}.
On each fixed truncation \(q\leq Q\) the rescaled metrics converge smoothly.
Curvature energy in dimension four is unchanged by constant rescaling.
Letting \(N\to\infty\) and then \(Q\to\infty\) proves the first equality in \eqref{eq:energylimit}.

For the individual contributions we use the closed formulas \cite[(2.6)--(2.7)]{CaoTran} with \(\Ric(g)=3g\),
\[
	\begin{aligned}
		I_+(g)+I_-(g)+6\Vol(M,g)&=8\pi^2\chi(M),\\
		I_+(g)-I_-(g)&=12\pi^2\sign(M).
	\end{aligned}
\]
Solving the two equations gives
\begin{equation}\label{eq:weylint}
	I_\pm(g)=\pi^2\big(4\chi(M)\pm6\sign(M)\big)-3\Vol(M,g) .
\end{equation}

Take two Kerr fillings with the same parameter and the same oriented marking.
By Section~\ref{sec:top} the manifold is \(S^2\times S^2\), with \(\chi=4\) and \(\sign=0\).
Equations \eqref{eq:vol} and \eqref{eq:weylint} give \(I_\pm(g_N)\to16\pi^2\).
The two limiting integrals for each sign are equal, since the two oriented complete models are isometric and their curvature integrals are invariant under rescaling.
Thus a Kerr filling contributes \(8\pi^2\) for each sign.
Replacing \(a\) by \(-a\) and \(\phi\) by \(-\phi\) in \eqref{eq:kerr} gives an isometry of the two Kerr models.
An orientation reversal merely interchanges the two equal numbers.

For a single Chen--Teo filling in the complex orientation the manifold is \(M_{0,1}\), with \(\chi=3\) and \(\sign=-1\).
The same argument gives \(I_+=6\pi^2\) and \(I_-=18\pi^2\) on the complete model.
Reflection of the marking interchanges the two numbers.
Adding the contributions proves the second equality in \eqref{eq:energylimit}.

The argument also locates the curvature on the limiting interval.
Regard \(P_N\) as taking values in \([0,L]\) by inclusion of \([0,L_N]\).
For every continuous function \(\varphi\) on \([0,L]\),
\[
	\lim_{N\to\infty}\int_{M_N}\varphi(P_N)|W^\pm(g_N)|^2\,dV_{g_N}
	=\sum_{i=1}^m\varphi(t_i)I_\pm(g_{*i}).
\]
Indeed, on each fixed rescaled truncation \(P_N\) is constant with value \(t_i+O(b_s)\).
Off these truncations the preceding estimate is multiplied by at most \(\|\varphi\|_\infty\).

\begin{figure}[htbp]
\centering
\begin{tikzpicture}[ht diagram]
  \begin{scope}[shift={(0,1.80)}]
    \node[anchor=east] at (-.58,0) {Chen--Teo};
    \draw[line width=.66pt] (0,0) -- (10.55,0);
    \draw (0,-.125) -- (0,.125);
    \draw (10.55,-.125) -- (10.55,.125);
    \node[below=4pt] at (0,0) {$0$};
    \node[below=4pt] at (10.55,0) {$L_2$};
    \foreach \x/\j/\pair in {3.48/1/{(18,6)},7.07/2/{(6,18)}}{
      \node[ht point,minimum size=4.45pt] at (\x,0) {};
      \node[above=4pt] at (\x,0) {$\pair$};
      \node[below=4pt] at (\x,0) {$t_{\j}$};
    }
  \end{scope}
  \node[anchor=east] at (-.58,0) {Kerr};
  \draw[line width=.66pt] (0,0) -- (11.72,0);
  \draw (0,-.125) -- (0,.125);
  \draw (11.72,-.125) -- (11.72,.125);
  \node[below=4pt] at (0,0) {$0$};
  \node[below=4pt] at (11.72,0) {$L_3$};
  \foreach \x/\j in {3.09/1,5.86/2,8.63/3}{
    \node[ht point,minimum size=4.45pt] at (\x,0) {};
    \node[above=4pt] at (\x,0) {$(8,8)$};
    \node[below=4pt] at (\x,0) {$t_{\j}$};
  }
\end{tikzpicture}
\caption{Contributions to \((I_+,I_-)/\pi^2\) on \(M_{2,2}\) (schematic).}
\label{fig:concentration}
\end{figure}
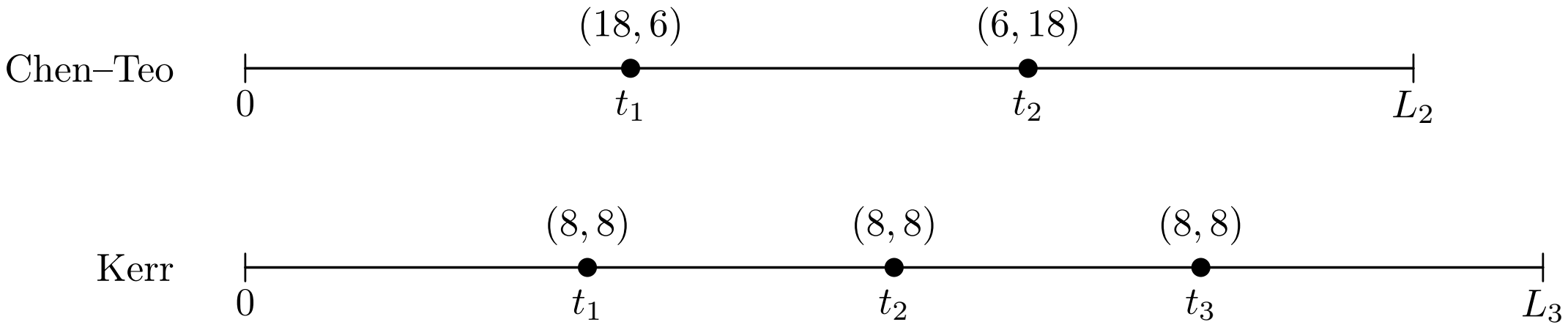

For \(M_{2,2}\) we have seen that the two limiting intervals have different lengths.
On the shorter interval the two pairs of weights are \((18,6)\) and \((6,18)\), in units of \(\pi^2\).
On the longer interval there are three pairs \((8,8)\) (see Figure~\ref{fig:concentration}).
More generally every level carries positive curvature energy, so \eqref{eq:alternative} gives at least \(1+\lfloor(2p+1-q)/3\rfloor\) different numbers of concentration points on \(M_{p,q}\).

Finally, let \(g\) be any Einstein metric with \(\Ric(g)=3g\) on one of the manifolds in Theorem~\ref{thm:main}.
If its volume is sufficiently small, then both \(\det W^+\) and \(\det W^-\) change sign on \(M\).
In fact \(\chi\geq3|\sign|\) and \(\chi>0\), so \eqref{eq:weylint} gives \(I_\pm>0\) when the volume is small.
The volume bound in the proof of Theorem~\ref{thm:main} excludes Hermitian metrics in either orientation.
Since \(M\) is simply connected, Wu's theorem \cite[Theorem~1.3]{Wu}, applied in either orientation, rules out \(\det W^\pm\geq0\) everywhere.
Indeed it would imply \(W^\pm\equiv0\) or that the metric is conformally K\"ahler.
On the other hand, the integrated Weitzenb\"ock formula of Derdzi\'nski \cite[Remark~1.2]{Wu} gives
\[
	36\int_M\det W^\pm\,dV_g
	=\int_M\big(2|\nabla W^\pm|^2+12|W^\pm|^2\big)\,dV_g>0 .
\]
Thus each determinant also takes a positive value.

\medskip
\noindent\textbf{Disclosure of AI assistance.}
In this paper, we used Codex (OpenAI) to discuss and check parts of the mathematical arguments, in particular those concerning the gluing construction, the matching equations and the volume asymptotics.
We also used it for language editing of the manuscript.
The authors take full responsibility for this paper.

\end{document}